\newif\ifejor
\ejortrue
\ifejor
  \documentclass[11pt,onecolumn,a4paper]{article}
\else
  \documentclass[10pt,twocolumn,a4paper]{article}
\fi

\ifejor
  \usepackage[a4paper,margin=1in]{geometry}
  \usepackage{setspace}
\else
  \usepackage[a4paper,top=0.85in,bottom=0.9in,left=0.7in,right=0.7in]{geometry}
\fi

\usepackage{mathptmx}
\usepackage[scaled=0.92]{helvet}
\usepackage[T1]{fontenc}
\usepackage{microtype}

\usepackage{amsmath, amssymb}
\usepackage{mathrsfs}
\usepackage{amsthm}
\usepackage{thmtools}
\usepackage{enumitem}

\newtheorem{lemma}{Lemma}
\newtheorem{proposition}{Proposition}
\newtheorem{corollary}{Corollary}
\theoremstyle{definition}
\newtheorem{definition}{Definition}
\newtheorem{assumption}{Assumption}
\theoremstyle{remark}
\newtheorem{remark}{Remark}
\theoremstyle{plain}
\IfFileExists{bbm.sty}{\usepackage{bbm}}{}
\providecommand{\mathbbm}[1]{\mathbf{#1}}
\DeclareMathOperator*{\argmax}{arg\,max}
\DeclareMathOperator*{\argmin}{arg\,min}
\allowdisplaybreaks

\usepackage{algorithm}
\usepackage{algpseudocode}

\usepackage{graphicx}
\graphicspath{{figures/}}
\usepackage{float}
\usepackage{subcaption}
\usepackage{booktabs}
\usepackage{placeins}
\usepackage{morefloats}
\usepackage{stfloats}

\makeatletter
\if@twocolumn
  \renewcommand{\FloatBarrier}{\relax}
\fi
\makeatother
\usepackage[font=small,labelfont=bf,skip=6pt]{caption}

\usepackage{xcolor}
\definecolor{revcolor}{RGB}{217,95,2}

\usepackage[normalem]{ulem}
\DeclareRobustCommand{\askdel}{\bgroup\markoverwith{\textcolor{red}{\rule[0.5ex]{2pt}{0.5pt}}}\ULon}

\usepackage[small,compact]{titlesec}
\titleformat{\section}{\normalfont\large\bfseries}{\thesection.}{0.6em}{}
\titleformat{\subsection}{\normalfont\normalsize\bfseries}{\thesubsection.}{0.6em}{}
\titleformat{\subsubsection}{\normalfont\normalsize\itshape}{\thesubsubsection.}{0.6em}{}

\usepackage{natbib}
\usepackage{hyperref}
\hypersetup{
  colorlinks=true,
  citecolor={blue!60!black},
  linkcolor={red!55!black},
  urlcolor={green!40!black},
  pdftitle={Earning While Learning the Demand Curve},
  pdfauthor={Khosroparviz Naderivarandi, Juergen Branke}
}
\usepackage[nameinlink]{cleveref}
\IfFileExists{xurl.sty}{\usepackage{xurl}}{}

\usepackage{endnotes}
\let\footnote=\endnote

\makeatletter
\renewcommand\@makeenmark{\hbox{\@textsuperscript{\normalfont\hyperlink{endnote.\@theenmark}{\@theenmark}}}}
\renewcommand\enoteformat{\rightskip\z@ \leftskip\z@ \parindent=1.8em
  \leavevmode\llap{\hbox{\@textsuperscript{\normalfont\hypertarget{endnote.\@theenmark}{\@theenmark}}}}}
\makeatother

\title{\vspace{-1.5em}\Large\bfseries Earning While Learning the Demand Curve:\\[0.15em]
Thompson Sampling for Dynamic Online Pricing\\[0.15em]
under Incomplete Customer Information}

\author{%
\begin{tabular}{c@{\hspace{3em}}c}
Khosroparviz Naderivarandi & Juergen Branke\textsuperscript{*}\\
\normalsize\texttt{Khosroparviz.Naderivarandi@warwick.ac.uk} & \normalsize\texttt{Juergen.Branke@wbs.ac.uk}
\end{tabular}\\[0.5em]
\normalsize Warwick Business School, University of Warwick, Coventry CV4 7AL, United Kingdom\\[0.2em]
\normalsize\textsuperscript{*}Corresponding author}

\date{}

\newcommand{\abstracttext}{%
We consider a firm seeking the single price that maximizes expected profit when its customers belong to latent segments with different willingness to pay. As demand is unknown, the firm must learn it through experimentation: it posts a price, observes whether customers buy, and adjusts the price accordingly, losing profit whenever the price is poor. This can be formulated as a multi-armed bandit problem with prices as arms, but treating the arms independently ignores that demand is monotonic.

We propose a Bayesian framework that jointly models the size and willingness to pay of each segment and embeds this demand model in Thompson Sampling, using Hamiltonian Monte Carlo for posterior sampling. Each posterior sample is a complete demand curve, and a single purchase decision updates the firm's beliefs about every price. The framework covers three settings: after each purchase decision, the firm observes either the customer's segment, a classifier's belief over segments, or nothing further. 

We prove that the algorithm converges to the optimal price when the customer's segment is observed. In simulations across nine demand environments, the framework outperforms five established benchmarks in all three settings, with few exceptions, in terms of both profit and regret.}

\newcommand{\keywordstext}{Pricing; Revenue management; demand learning; Thompson Sampling; Multiarmed bandits}

\begin{document}

\makeatletter
\if@twocolumn
  \twocolumn[%
    \begin{@twocolumnfalse}
      \maketitle
      \begin{abstract}
        \noindent\abstracttext
      \end{abstract}
      \vspace{2.2em}
    \end{@twocolumnfalse}
  ]
\else
  \maketitle
  \begin{abstract}
    \noindent\abstracttext
  \end{abstract}
  \bigskip
\fi
\makeatother

\section{Introduction}
\subsection{Overview}

Revenue management (RM) is the practice of managing demand to maximize profit, using data to decide what to offer, to whom, and at what price \citep{talluri2006theory}. It has long been used in airlines, hotels, and energy, and increasingly in retail \citep{elmaghraby2003dynamic}. Retail and e-commerce, though, differ from the settings where RM first took hold. Capacity is not fixed the way an aircraft's seats are; instead, firms manage enormous product assortments \citep{brynjolfsson2003consumer} and demand that shifts quickly \citep{fildes2022retail}. Price is the lever that most directly turns what a firm knows about demand into profit, so setting it well is a strategic matter.

The difficulty is that this knowledge is usually incomplete. With assortments running to millions of products,
a manager rarely knows the demand curve for any single item, and often has no credible parametric model for it either, so prices must be set by an automated policy \citep{baker2014using}. The natural way to do that is to experiment with prices. The most familiar design is a balanced experiment, often called learn-then-earn: the firm shows each candidate price to roughly the same number of customers, estimates demand and profit at each, and then commits to the price that looks best \citep{besbes2009dynamic}. The approach is simple and common in practice, but it is expensive, because it deliberately offers many prices it already suspects are poor, only to measure their impact precisely. Sequential experimentation avoids this by earning while learning: the firm updates its beliefs after every sale and chooses the next price to balance the profit earned now against what can still be learned. Multi-armed bandit (MAB) methods formalize this idea \citep{gittins2011multi, schwartz2017customer}: each price is an arm with an unknown payoff, and the firm pulls arms over time to maximize total profit. Exploration is interleaved with earning and becomes rarer as the firm learns, rather than being scheduled into a separate up-front phase as in learn-then-earn.

\begin{figure*}[t]
    \centering
    \includegraphics[width=\linewidth]{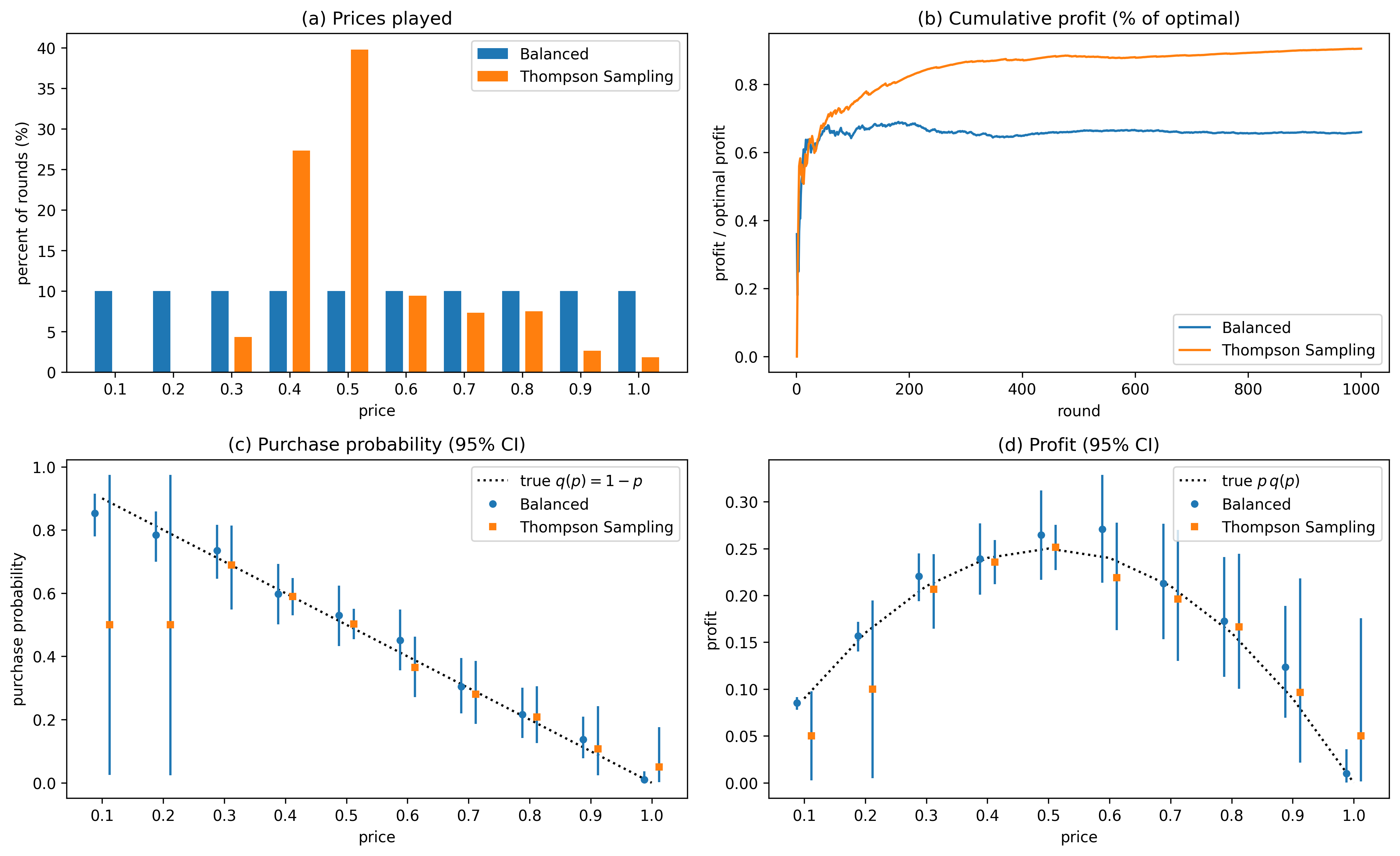}
    \caption{Balanced experiment versus Thompson Sampling on a toy market with purchase probability $q(p)=1-p$ (ten prices, $1{,}000$ rounds). (a) How often each price is played. (b) Cumulative profit as a percentage of the optimum over time. (c) Estimated purchase probability and (d) profit at each price, with $95\%$ credible intervals; dotted lines show the truth.}
    \label{fig:motivation}
\end{figure*}

To see what this buys the firm, consider a simple illustration following \citet{misra2019dynamic}. Suppose each arriving customer buys with probability $q(p)=1-p$, so expected profit $p\,q(p)$ is largest at $p=\$0.5$, and the firm may post any of ten prices from \$0.1 to \$1.0. Each round it posts a price and observes a single purchase, $0$ or $1$. We run two policies for $1{,}000$ rounds: a balanced experiment that shows every price equally often, and Thompson Sampling \citep{thompson1933likelihood}, which keeps a Beta posterior over the purchase probability at each price, draws a sample from it, and posts the price with the highest sampled profit. Figure~\ref{fig:motivation} shows the result. By construction the balanced design plays every price the same number of times, whereas Thompson Sampling quickly settles on the prices near the optimum and posts them far more often (Panel~(a)). The gap in payoff is large: over the horizon, Thompson Sampling earns about $90\%$ of the best possible profit against $66\%$ for the balanced design, and its profit keeps climbing as it learns, while the balanced design stays flat (Panel~(b)).
The two policies also differ in what they learn. The balanced experiment spreads its observations evenly, so it spends as much effort measuring clearly poor prices as good ones (Panels~(c) and~(d)). Thompson Sampling's estimates, by contrast, are sharp around the optimum, where it spends most of its rounds, and deliberately vague at prices that are clearly too high or too low, where it barely experiments. This is the idea of relevant learning \citep{aghion1991optimal}: effort spent measuring the demand and profit curves where they bear on the decision, not everywhere at once. 

Pricing is not a generic bandit problem, though. First, the arms are not independent. A standard bandit learns each price in isolation, but a single downward-sloping demand curve links the prices, so what happens at one price is informative about the others. This rests on microeconomic choice theory: under the weak axiom of revealed preference, a customer who buys at a given price would also buy at any lower one, and one who declines would also decline at any higher one \citep[Prop.~3.D.3]{mas1995microeconomic}. Building this structure into a bandit is what lets the firm learn a whole demand curve rather than a set of disconnected arms. Second, customers are not interchangeable. They fall into segments that share a willingness to pay, and the demand curve is really the aggregate of these segments. \citet{misra2019dynamic} build on both features, adding microeconomic choice theory to an upper-confidence-bound (UCB) bandit through a partial-identification scheme that learns segment-level valuations from observed purchases and refusals, and prove the resulting policy asymptotically optimal for any weakly downward-sloping demand. Their method, however, requires the firm to observe each customer's segment in the transaction record; it uses that label to learn demand.

That assumption does not always hold. Sometimes the firm does observe a clean segment label, from account data or prior purchases. Often it does not: privacy rules may forbid using customer attributes, a new product or market may have no validated segmentation yet, a third-party seller may see sales but not buyers, and anonymous checkouts may reveal nothing at all. Between these extremes, the firm may hold a classifier that returns not a label but a probability over segments. How a firm should learn demand, then, depends on how much it knows about who is buying. In every setting the firm posts one price to all customers; what changes is how much its segment information can sharpen what it learns. This paper takes that question as its starting point and develops a single pricing approach that adapts to each of these information settings.

\subsection{Contributions}
\paragraph{Methodological.} We propose TS-NUTS, Thompson Sampling with the No-U-Turn Sampler (NUTS) framework built on one Bayesian latent-segment demand model. Ordered willingness-to-pay thresholds make demand a step function, which we smooth with a logistic kernel of estimated scale; an unconstrained reparameterization with closed-form gradients and Jacobians then lets NUTS sample the posterior. Three variants are derived, all three post one price to all customers and use customer information only to learn demand: TS-NUTS-Obs uses segment labels, as in \citet{misra2019dynamic} but with point-mass rather than banded valuations; TS-NUTS-Soft uses a classifier's calibrated belief over segments, observed after each purchase decision; and TS-NUTS-Full uses no covariates, learning the valuations, scale, weights, and number of segments from purchases alone.

\paragraph{Theoretical.} For observed segment membership, we prove that TS-NUTS-Obs, with its smoothed likelihood and estimated scale, has regret $O(\log T)$ against the best price on its price grid, so its total regret is the per-round loss that any grid policy incurs plus $O(\log T)$ (Theorem~\ref{thm:obs}). 

\paragraph{Empirical.} We evaluate the three algorithms in simulations across symmetric, right-skewed, and left-skewed valuation distributions with one to three segments, against five benchmarks: three general-purpose bandits, the partial-identification policy of \citet{misra2019dynamic}, which observes segment labels, and the binary-search policy of \citet{cesa2019dynamic}, which, like TS-NUTS-Full, observes only purchases. With two or three segments TS-NUTS-Obs earns more profit than every benchmark, with cumulative regret 64 to 87\% below that of the best benchmark; with one segment only \citet{cesa2019dynamic}, with its confidence input tuned after the fact, does better, under left-skewed demand. TS-NUTS-Soft stays within about a point of TS-NUTS-Obs and, with two or three segments, also beats every benchmark. Even with no covariates and two or three segments, TS-NUTS-Full earns more profit and less regret than every benchmark, though under left-skewed demand with two segments UCB-PI tuned, which sees the labels, comes level with it. After the first few hundred rounds the regret of all three grows only slowly, while that of the benchmarks keeps growing faster.

The remainder of this paper is organized as follows. Section~\ref{sec:litreview} reviews the related literature. Section~\ref{sec:model} sets out the latent-segment demand model, and Sections~\ref{sec:reparam} to~\ref{sec:computational} develop its estimation: the reparameterization, the MAP estimate, and the posterior sampler. Section~\ref{sec:algorithm_obs} describes the algorithm for observed segment membership, and Sections~\ref{sec:soft} and~\ref{sec:extension} extend it to probabilistic and to unobserved membership. Section~\ref{sec:numerical} reports the numerical experiments, and Section~\ref{sec:conclusion} concludes.

\section{Related Literature}
\label{sec:litreview}

Two literatures bear on this paper, and they answer different questions. The first concerns what the firm assumes about demand: how much structure is imposed on the demand curve, and how prices are set once that structure is fixed. The second concerns how the firm learns while it prices: the sequential-experimentation methods, chiefly multi-armed bandits, that trade off earning now against learning for later. We review each in turn, then set out the gap our framework addresses.

\subsection{Pricing under incomplete demand information}
Research on pricing under uncertainty can be organized by how much the firm is assumed to know about demand. At one end, a large body of work assumes the demand curve is effectively known, or works within a fully specified demand structure, and concentrates on deriving optimal pricing policies \citep{oren1982nonlinear, rao1985competition, wernerfelt1986special, rajan1992dynamic, acquisti2005conditioning, akccay2010joint, briceno2017optimal}. These results are analytically sharp, but the assumption is hard to sustain for a large online retailer that cannot know the demand curve for each of millions of products.

A second stream relaxes this by treating demand as known up to a finite set of parameters, which the firm learns sequentially from observed demand \citep{hitsch2006empirical, bonatti2011menu, biyalogorsky2014design, besbes2015surprising, elreedy2021novel, chen2022dynamic, wang2025dynamic}, typically by positing a functional form for the price--demand relationship and estimating its parameters by least squares \citep{bertsimas2006dynamic, den2022dynamic}, maximum likelihood \citep{den2014simultaneously}, or Bayesian updating \citep{araman2009dynamic, farias2010dynamic, huh2022bayesian}.

Learning in this stream can stall. A firm that prices optimally against its current estimate may settle on a price that generates no information to separate the models still in contention, so the estimate never sharpens \citep{harrison2012bayesian,keskin2014dynamic}.  The consequence is incomplete learning, under which the seller forfeits a constant fraction of revenue in every period and regret grows linearly in the horizon. As a remedy, exploration is imposed on the policy from outside. \citet{keskin2014dynamic} modify greedy iterated least squares either by constraining prices away from the myopic choice or by inserting deterministic test prices on a fixed schedule, both governed by a threshold parameter. \citet{den2014simultaneously} forbid a taboo interval around the running average price, with a width that shrinks at a prescribed rate. \citet{huh2022bayesian} add a random perturbation around the myopic Bayesian price, and \citet{elreedy2021novel} append an explicit exploration term to the objective. These devices work, but each requires the analyst to set how much exploration takes place, through an interval width, a testing schedule, or a perturbation scale, rather than letting it follow from what the firm still does not know. Multi-step look-ahead rules avoid stalling from within the policy instead: \citet{elreedy2021multi} update a demand model recursively and choose prices by trading off immediate against future profit.

A third stream prices under weak structural assumptions, trading precision for credibility, in the spirit of Manski's law of decreasing credibility, when the firm cannot claim detailed knowledge of demand \citep{manski2020social}. This includes the robust pricing literature, where the firm knows only a set of demand curves it cannot rule out and prices against the worst case within that set \citep{bergemann2008pricing, bergemann2011robust, handel2013robust}. \citet{bergemann2008pricing} show that when only the support of buyer valuations is known, no single price is safe, so the regret-minimizing policy randomizes over a range of prices. The same approach has been used at product launch, where reliable demand information is scarce \citep{handel2015robust}.

Nonparametric approaches also belong to this stream: they learn demand without committing to a functional form (see \citet{den2015dynamic} and \citet{boer2022dynamic} for reviews). \citet{besbes2009dynamic} derive near-optimal policies but split the horizon into an exploration phase and an exploitation phase, a balanced learn-then-earn design; later work closes the gap between their upper and lower regret bounds, either keeping that separation \citep{lei2014near} or interleaving learning with pricing \citep{wang2014close}, or handles frictions that limit experimentation such as a cap on price changes \citep{cheung2017dynamic}. Others push nonparametric learning toward the complications of real retail: multiproduct demand with shared resources \citep{chen2019nonparametric}, finite price sets \citep{avramidis2021dynamic}, multimodal profit curves \citep{wang2021multimodal}, tree-based demand estimation for price optimization \citep{ferreira2016analytics, ikeda2023prescriptive}, and high-dimensional multiproduct learning \citep{yang2024nonparametric}. 

Our framework is parametric, built on a mixture of latent segments, and we choose it because its structure pays off: the segment thresholds are ordered, and the model yields a coherent posterior over the entire demand curve, which lets Thompson Sampling draw whole demand curves rather than per-price payoffs. Committing to a parametric form is also less costly than it may appear: \citet{besbes2015surprising} show that a semimyopic policy on a misspecified linear demand model still converges to the true optimal price and earns at nearly the well-specified rate. The parameters are learned rather than assumed known, and the mixture is flexible enough to produce the kind of discontinuous demand curves \citep{den2020discontinuous} and multimodal profit curves \citep{wang2021multimodal} studied in recent work, while staying tractable for Hamiltonian Monte Carlo (HMC).

\subsection{Learning while pricing: multi-armed bandits}
Multi-armed bandit (MAB) methods offer a principled way to experiment while earning, with a long history across computer science, statistics, operations research, and marketing \citep{sutton1998reinforcement, gittins2011multi, schwartz2017customer}. A policy chooses among arms, here prices, and observes a noisy profit each round; performance is measured by regret, the shortfall against always playing the best arm \citep{auer2002finite}. Two families dominate. Upper-confidence-bound (UCB) methods add an exploration bonus to each arm's estimated mean and play the highest sum \citep{auer2002finite}; Thompson Sampling keeps a posterior over each arm's payoff, draws from it, and plays the best draw \citep{thompson1933likelihood}; it has also been applied to pricing \citep{ferreira2018online}.

The link between pricing and bandits is old. \citet{rothschild1974two} casts a firm's pricing as a two-armed bandit and shows that a seller who maximizes expected discounted profit over an infinite horizon may, with positive probability, settle forever on the wrong price. \citet{kleinberg2003value} later sharpened this view for posted prices, and \citet{babaioff2015dynamic} extended it to richer settings such as limited supply and mechanism-style posted pricing, where converging to the price with the highest per-round revenue is no longer optimal but bandit reasoning still helps. \citet{cesa2019dynamic} study the case closest to ours within this line: buyers belong to an unknown number of latent types, each with a single private valuation, so demand is a step function, and they show that this makes pricing strictly harder than a standard multi-armed bandit.

What makes pricing distinctive is that the arms are not independent: purchase probability falls with price, so an outcome at one price is informative about others. How that coupling is encoded varies. \citet{trovo2015multi} use monotonicity to tighten UCB confidence bounds. A Gaussian-process prior ties nearby prices together through statistical smoothness, without imposing economic structure on the curve \citep{ringbeck2019dynamic}; \citet{weaver2025nonparametric} add that structure, constraining the Gaussian process to a monotone demand curve and price by Thompson sampling from it. The partial-identification approach uses the economic restriction directly, turning each purchase or refusal into bounds on demand at other prices \citep{misra2019dynamic}. Pricing also sits within the broader literature on adaptive experimentation and A/B testing in marketing \citep{hauser2009website, urban2014morphing, schwartz2017customer}.

\subsection{Closest related work and gap}
The closest point of comparison is \citet{misra2019dynamic}, whose UCB-PI policy continues a line of work that prices under partially identified demand \citep{handel2013robust, handel2015robust}. In their setting a monopolist posts one price to all customers and observes a customer's segment, but uses that information only to learn demand, not to price discriminate. Our first algorithm adopts this information structure, with the number of segments and their sizes known, and differs in the demand primitive: they let each segment's valuations spread over a band, while we take the point-mass limit, a hard threshold at each segment valuation. UCB-PI builds distribution-free bounds on segment valuations from observed purchases and refusals. For the untuned form of the index they prove a logarithmic regret upper bound that holds for any feasible, weakly downward-sloping demand curve, which makes it asymptotically optimal in the multi-armed-bandit sense; their tuned version, which they recommend and we benchmark against, is defined by analogy and carries no such guarantee. The main difference is how much segment information each method needs. UCB-PI draws its strength from attributing each outcome to a known segment. Without segment information it pools all customers into one, where by their own account it only matches standard bandits \citep[online appendix A5.3]{misra2019dynamic}. Our approach carries over when the segment information is only a probability, which is the setting of our second algorithm, or is absent altogether.

Two papers share our demand primitive most closely. \citet{cesa2019dynamic} study posted pricing when buyers are indistinguishable, each belongs to one of an unknown number of latent types with a single valuation, and the seller sees only whether a sale occurs, which is our unobserved-membership setting. Their algorithm first locates the valuations by bisection, repeatedly splitting intervals and posting each midpoint as a price, then runs UCB1 over the located valuations as separate arms. We include their algorithm as a benchmark for our unobserved-membership setting, with its confidence input tuned to our horizon (Section~\ref{sec:sim_setting}). \citet{den2020discontinuous} study estimation and pricing when the demand function is discontinuous, the stepwise curve our segment model produces, and give concrete reasons such discontinuities arise, such as point masses in the valuation distribution; in their model demand arrives as a Poisson count rather than a single purchase, and the horizon is split into separate exploration and exploitation phases.

In summary, a price-experimentation policy should do three things: learn the demand curve rather than assume it; treat prices as linked by demand rather than as independent arms; and earn while it learns. Existing work delivers some of these but rarely all: balanced designs separate learning from earning \citep{besbes2009dynamic}; generic bandits treat prices as independent arms \citep{auer2002finite}; and policies for finitely many valuations or discontinuous demand locate them first, in a separate phase \citep{cesa2019dynamic, den2020discontinuous}. Policies that do all three still need a parameter that determines how much to explore, such as a threshold, an interval width, or a perturbation scale \citep{keskin2014dynamic, den2014simultaneously, huh2022bayesian}, or the width of a confidence bound, and UCB-PI also needs segment labels \citep{misra2019dynamic}. This paper does all three in one posterior-sampling framework on a latent-segment demand model, with no separate exploration parameter, across observed, probabilistic, and unobserved segment membership, using segment information only to learn.

\section{Model}
\label{sec:model}

\subsection{Setting and assumptions}
\label{sec:setting}

A monopolist sells a single product to customers who arrive one at a time over a selling horizon $t=1,2,\dots,T$. In each round the firm posts a price $p_t$ from the unit interval $\mathcal{P}=[0,1]$, the arriving customer observes the price and either buys or does not, and the firm records the binary outcome
\[
Y_t\in\{0,1\},\qquad Y_t=1 \text{ iff the customer purchases at } p_t,
\]
which is Bernoulli with success probability $q(p_t)$, where $q:\mathcal{P}\to[0,1]$ is the unknown demand function. The per-round profit is $p_t Y_t$; we take marginal cost to be zero without loss of generality, so revenue and profit coincide, and we refer throughout to profit. Supply is unconstrained, as in \citet{kleinberg2003value}, so no inventory state links the rounds and the firm's only decision is the posted price. Knowing $q$ would yield a single optimal price, but the firm does not know it and must learn it by experimenting with prices while it sells.

Treating pricing as experimentation is realistic in online retail precisely because changing a price is cheap and quick. Unlike a brick-and-mortar setting, where menu costs make price changes costly \citep{anderson2015price}, online sellers can revise prices almost continuously, large platforms such as Amazon within minutes \citep{furman2015economics}, and online grocers adjust prices frequently \citep{aparicio2024pricing}. The firm can therefore change its posted price after each customer, or each small batch, and let the accumulated purchase outcomes guide the next price.

\paragraph{Assumptions.} Our assumptions follow \citet{misra2019dynamic}: (A2) and (A3) restate theirs, and (A1) combines their stable preferences with the stationarity of the customer population that their setting presupposes. The one assumption of theirs we specialize is the bound on within-segment heterogeneity, which we take to its point-mass limit (Section~\ref{sec:problem_definition}).
\begin{enumerate}
\item[(A1)] \textbf{Stable, stationary demand.} Each customer belongs to a segment, and all customers of the same segment have a stable preference, i.e. their valuation is fixed, and their purchase decision depends only on that valuation and the price they face. This rules out intertemporal phenomena such as stockpiling \citep{hendel2006measuring}, reference-price effects \citep{den2022dynamic}, and strategic waiting \citep{briceno2017optimal}. Across customers, the demand primitives do not change over the horizon: the segment of each arriving customer is drawn independently from a fixed distribution over segments, independently of past prices and purchases (Section~\ref{sec:problem_definition}).
\item[(A2)] \textbf{Rational choice.} Each customer's choice satisfies the weak axiom of revealed preference (WARP) \citep[Prop.~3.D.3]{mas1995microeconomic}. A customer with valuation $v$ then purchases exactly when $v\ge p$, so at the individual level demand is a hard threshold.
\item[(A3)] \textbf{Monopoly, uniform within-round pricing.} The firm is a monopolist, or faces non-strategic competition, and posts a single price each round, not price-discriminating within a round.
\end{enumerate}
None of these is restrictive relative to the dynamic-pricing literature \citep{misra2019dynamic, besbes2009dynamic}.

The three settings studied in the paper differ only in what the transaction record reveals about the customer's segment (Table~\ref{tab:info_structures}). We begin with the case in which the firm can attribute each customer to a segment, the observed-membership setting; later we relax this to probabilistic (Section~\ref{sec:soft}) and to absent (Section~\ref{sec:algorithm_full}) membership.

\begin{table*}[t]
\centering
\small
\caption{Information structures. In every setting the firm posts one price per round before anything about the customer is seen; the settings differ only in what is attached to the transaction record afterwards.}
\label{tab:info_structures}
\begin{tabular}{llll}
\toprule
Setting & Segment information after the transaction & Attribution & Algorithm \\
\midrule
Observed      & the label $z_t$                            & exact   & TS-NUTS-Obs (Section~\ref{sec:algorithm_obs}) \\
Probabilistic & a belief vector $\gamma_t$                & partial & TS-NUTS-Soft (Section~\ref{sec:soft}) \\
Unobserved    & nothing                                    & none    & TS-NUTS-Full (Section~\ref{sec:extension}) \\
\bottomrule
\end{tabular}
\end{table*}

\subsection{Segment demand}
\label{sec:problem_definition}

In the observed-membership setting the firm records, for each customer, demand-relevant covariates $Z_t$, demographics, geography, prior purchases, or account characteristics, and its segmentation scheme maps these covariates to a segment $z_t\in\{1,\dots,S\}$, the structure of \citet{misra2019dynamic}. The label is attached to the transaction record, so it becomes available only after the customer has faced the posted price and decided whether to buy, for buyers and non-buyers alike. It therefore informs estimation rather than the pricing decision: consistent with (A3), the firm posts one price per round and does not condition it on $z_t$. The firm observes transactional data
\[
\begin{gathered}
\mathcal{D}=\{(p_t,y_t,z_t)\}_{t=1}^T,\qquad y_t\in\{0,1\},\\[2pt]
p_t\in\mathcal{P},\qquad z_t\in\{1,\dots,S\},
\end{gathered}
\]
where $z_t$ is the observed segment label. The number of segments $S$ and the segment weights $\psi_s := \mathbb{P}(z=s)$, with $\psi_s>0$ and $\sum_{s=1}^S\psi_s=1$, are assumed to be known to the firm before pricing begins. In practice, if the firm builds the segmentation scheme, it knows $S$, and it can estimate $\psi$ sufficiently accurately from the shares of each segment in its historical customer records.

We model each segment $s$ as a point mass at a single valuation $v_s\in(0,1)$, that is, we set the within-segment heterogeneity to zero, and order the segments so that
\[
0 < v_1 < v_2 < \cdots < v_S < 1.
\]
The purchase probability conditional on segment is thus
\begin{equation}\label{eq:step_obs}
\mathbb{P}(Y_t=1\mid p_t, z_t=s) = \mathbbm{1}(v_s \ge p_t),
\end{equation}
and the unknown parameters are the valuations $v=(v_1,\dots,v_S)$.

The deterministic threshold in~\eqref{eq:step_obs} is sometimes seen as a strong assumption. At the individual level it is the WARP primitive of Section~\ref{sec:setting}: every customer buys exactly when $v\ge p$. What we add is the segment structure, which gives every customer in a segment the same valuation. \citet{misra2019dynamic} keep this individual threshold and add within-segment spread, so that valuations vary in a band $[v_s-d,v_s+d]$; we take the clean limiting case $d=0$, in which each segment is a point mass.
This point-mass model is also studied in its own right. Pricing models commonly describe customers by a small number of discrete willingness-to-pay types \citep{acquisti2005conditioning, briceno2017optimal}, and it is the finitely-many-valuations model of \citet{cesa2019dynamic}, motivated by posted-price and second-price auctions, and it yields a \emph{discontinuous} demand function in the sense of \citet{den2020discontinuous}, who document that such discontinuities arise in practice, for instance from point masses in the valuation distribution. Aggregating over segments, the population demand
\begin{equation}\label{eq:pop_demand_obs}
q(p) = \sum_{s=1}^S \psi_s\,\mathbbm{1}(v_s \ge p)
\end{equation}
is a step function that drops by $\psi_s$ at each valuation $v_s$. The corresponding profit curve $p\,q(p)$ is multimodal, with a local maximum at every valuation. Demand of this kind is, if anything, harder to learn than smooth demand \citep{cesa2019dynamic}, and it cannot be smoothed over: \citet{den2020discontinuous} show that a policy which ignores the discontinuities incurs regret growing linearly in the horizon, against the $\sqrt{T}$ attainable when they are accounted for. Our model smooths the step only for estimation, through a scale $\tau$ that is learned from the data and shrinks towards zero (Section~\ref{sec:smoothed}); the posted price is chosen at one of the sampled valuations (Section~\ref{sec:algorithm_obs}).

\paragraph{Structure we exploit.} First, the valuations are \emph{ordered}, which encodes the basic economics of demand; second, they are \emph{discrete}: demand is constant between consecutive valuations, so any price strictly between two valuations can be raised to the next one without losing a sale, and the candidate profit-maximizing prices are the valuations themselves (Lemma~\ref{lem:opt_valuation}); and third, demand is \emph{decomposable}, a weighted sum of segment thresholds. We return to all three when we design the pricing rule.

\subsection{Smoothed Bernoulli model}
\label{sec:smoothed}

The indicator in~\eqref{eq:step_obs} is not differentiable in $v_s$, which rules out the gradient-based optimization and Hamiltonian dynamics our estimation relies on. We therefore replace it with a logistic approximation: conditional on segment $z_t=s$,
\begin{equation}\label{eq:smoothed}
\begin{gathered}
\mathbb{P}(Y_t=1\mid p_t,z_t=s) = \sigma\!\left(\frac{v_s-p_t}{\tau}\right),\\[3pt]
\sigma(x):=\frac{1}{1+e^{-x}},\quad \tau>0,
\end{gathered}
\end{equation}
and write the shorthand
\begin{equation}\label{eq:sigma_shorthand}
\sigma_{t,s} := \sigma\!\left(\frac{v_s-p_t}{\tau}\right).
\end{equation}
The scale $\tau$ controls the sharpness of the transition and is estimated along with the other parameters. As $\tau\to 0^+$, $\sigma_{t,s}\to\mathbbm{1}(v_s\ge p_t)$ and the deterministic threshold of~\eqref{eq:step_obs} is recovered, while a moderate $\tau$ lets the purchase probability fall smoothly around $v_s$. A population whose within-segment valuations are spread over a band rather than concentrated at a point produces a segment-conditional purchase probability that declines smoothly rather than jumping; in this sense $\tau$ is a smooth, estimated counterpart to the within-segment spread $d$ of \citet{misra2019dynamic} (Section~\ref{sec:problem_definition}).
The unknown parameters of the smoothed model are therefore $v=(v_1,\dots,v_S)$ and $\tau$.

\subsection{Likelihood and log-likelihood}
\label{sec:likelihood_obs}

\paragraph{Single observation.}
Given the posted price $p_t$ and the observed segment $z_t$, the outcome is Bernoulli with success probability $\sigma_{t,z_t}$,
\[
Y_t\mid p_t,z_t \;\sim\; \mathrm{Bernoulli}(\sigma_{t,z_t}),
\]
with probability mass function
\begin{equation}\label{eq:bernoulli_pmf_obs}
\mathbb{P}(Y_t=y_t\mid p_t,z_t) = \sigma_{t,z_t}^{\,y_t}\,(1-\sigma_{t,z_t})^{1-y_t},\qquad y_t\in\{0,1\}.
\end{equation}

Since each customer's purchasing decision only depends on the current price and not the price history, the likelihood is
\begin{equation}\label{eq:joint_likelihood_obs}
L(v,\tau) = \prod_{t=1}^T \sigma_{t,z_t}^{\,y_t}\,(1-\sigma_{t,z_t})^{1-y_t}.
\end{equation}
We write the likelihood over the full horizon for notational simplicity; in the algorithm of Section~\ref{sec:algorithm_obs} it is evaluated at each round on the data accumulated up to that point.

\paragraph{Log-likelihood.}
Taking logarithms,
\begin{align}
\ell(v,\tau)
&= \log L(v,\tau)
= \sum_{t=1}^T \log\!\Bigl[\,\sigma_{t,z_t}^{\,y_t}\,(1-\sigma_{t,z_t})^{1-y_t}\,\Bigr] \nonumber\\
&= \sum_{t=1}^T\Bigl[\,y_t\log \sigma_{t,z_t} + (1-y_t)\log(1-\sigma_{t,z_t})\,\Bigr].
\label{eq:log_likelihood_obs}
\end{align}
Grouping observations by their observed segment gives the equivalent form
\begin{equation}\label{eq:log_likelihood_obs_factored}
\ell(v,\tau) = \sum_{s=1}^S\;\sum_{t:\,z_t=s}\Bigl[\,y_t\log \sigma_{t,s} + (1-y_t)\log(1-\sigma_{t,s})\,\Bigr],
\end{equation}
which makes the structure of observed membership explicit: each valuation $v_s$ is informed only by the customers known to belong to segment $s$, with no possibility of attributing a purchase to the wrong segment. The only quantity shared across segments is the scale $\tau$, so it alone couples their estimation.

\subsection{Policies, regret, and objective}
\label{sec:objective}

A pricing policy $\Psi$ is a (possibly randomized) rule that maps the history $\mathcal{H}_{t-1}$ of past prices and observations to the next posted price,
\[
p_t = \Psi(\mathcal{H}_{t-1}).
\]
The firm's aim is to earn as much as possible over the horizon, which we measure against the best it could do if it knew demand.

Let $q(p;v,\psi)=\sum_{s=1}^S\psi_s\,\mathbbm{1}(v_s\ge p)$ be the population demand of~\eqref{eq:pop_demand_obs}, and let
\begin{equation}\label{eq:opt_price}
p^\star \in \argmax_{p\in\mathcal{P}} p\,q(p;v,\psi),
\qquad
\pi^\star := \max_{p\in\mathcal{P}} p\,q(p;v,\psi)
\end{equation}
be the profit-maximizing price and the optimal expected per-round profit under the true, unknown parameters.

\begin{lemma}[The optimal price is a valuation]\label{lem:opt_valuation}
For any $v\in\mathcal V:=\{v\in\mathbb{R}^S: 0<v_1<\cdots<v_S<1\}$ and weights $\psi$ with $\psi_s>0$ and $\sum_s\psi_s=1$, the profit $p\,q(p;v,\psi)$ attains its maximum over $\mathcal P$ at a valuation. Hence $p^\star\in\{v_1,\dots,v_S\}$ and $\pi^\star=\max_{s}\,v_s\sum_{j\ge s}\psi_j$.
\end{lemma}

\begin{proof}
Set $v_0:=0$. On each interval $(v_{s-1},v_s]$ the demand $q(p;v,\psi)=\sum_{j\ge s}\psi_j$ is constant, so $p\,q(p;v,\psi)$ increases in $p$ and is maximized at $v_s$. On $(v_S,1]$ demand is zero, and at $p=0$ profit is zero. The maximum over $\mathcal P$ is therefore the largest of the $S$ values $v_s\sum_{j\ge s}\psi_j$.
\end{proof}

\noindent The search over the price interval thus reduces to a search over the $S$ segment valuations, the discreteness noted in Section~\ref{sec:problem_definition}, and the pricing rule exploits this by posting a sampled valuation. The expected cumulative regret of a policy $\Psi$ over a horizon of $T$ rounds is
\begin{equation}\label{eq:regret}
\begin{aligned}
\mathrm{Regret}(\Psi,\{v,\psi\},T)
&= \mathbb{E}_\Psi\!\left[\sum_{t=1}^T\bigl(\pi^\star - p_t\,q(p_t;v,\psi)\bigr)\right]\\
&= T\pi^\star - \mathbb{E}_\Psi\!\left[\sum_{t=1}^T p_t\,q(p_t;v,\psi)\right].
\end{aligned}
\end{equation}
Maximizing expected cumulative profit is thus equivalent to minimizing expected cumulative regret. This is the standard regret criterion \citep{lai1985asymptotically, agrawal1995sample}, here specialized to the segment demand $q(p;v,\psi)$ as in \citet{misra2019dynamic}.

Two derived quantities are useful in evaluation: the \emph{mean profit} relative to $\pi^\star$, a normalization of cumulative profit, and the \emph{immediate regret} $\pi^\star - p_t\,q(p_t;v,\psi)$, whose decline toward zero shows the policy posting the optimal price in a growing share of rounds.

\section{Reparameterization}
\label{sec:reparam}

The parameters obey the constraints $0<v_1<\cdots<v_S<1$ and $\tau>0$. To let both the optimizer and the Hamiltonian sampler move freely, we map each constrained block to an unconstrained space, so that every point of $\mathbb{R}^{S+1}$ corresponds to a valid $(v,\tau)$ and conversely (Lemma~\ref{lem:reparam}).

\subsection{Valuations: $a\to u\to v$}
We use a two-stage map: $a\to u$ to impose the ordering, then $u\to v$ to impose the bounds.

\paragraph{Stage A: $a\to u$ (ordering).}
Let $a=(a_1,\dots,a_S)\in\mathbb{R}^S$ be unconstrained and set
\begin{equation}\label{eq:a_to_u}
u_1=a_1,\qquad u_s = u_{s-1}+\log(1+e^{a_s}),\quad s=2,\dots,S.
\end{equation}
Since the softplus increment $\log(1+e^{a_s})>0$ for every $a_s\in\mathbb{R}$, this yields $u_1<u_2<\cdots<u_S$ automatically.

\paragraph{Stage B: $u\to v$ (bounds).}
On the unit interval the logistic map sends $u$ into $(0,1)$,
\begin{equation}\label{eq:u_to_v}
v_s = \sigma(u_s),\qquad s=1,\dots,S,
\end{equation}
and since $\sigma$ is strictly increasing with range $(0,1)$, the ordering carries over to $0<v_1<v_2<\cdots<v_S<1$ by construction.

The derivatives of both stages, which carry gradients from $v$ to $a$, are in Online Appendix~\ref{app:grad_obs}.

\subsection{Scale: $\beta\to\tau$}
To impose positivity we set
\begin{equation}\label{eq:beta_to_tau}
\tau=\exp(\beta),\qquad \beta\in\mathbb{R},
\end{equation}
so that $\tfrac{\partial\tau}{\partial\beta}=e^{\beta}=\tau$.

\subsection{Unconstrained parameter vector}
Since $\psi$ is known and only $v$ and $\tau$ are estimated, the unconstrained parameter vector is
\[
\theta=(a_1,\dots,a_S,\beta)\in\mathbb{R}^{S+1},
\]
with $S+1$ free parameters.

\begin{lemma}[Reparameterization]\label{lem:reparam}
The map $\theta=(a,\beta)\mapsto(v,\tau)$ defined by~\eqref{eq:a_to_u}, \eqref{eq:u_to_v}, and~\eqref{eq:beta_to_tau} is a smooth bijection from $\mathbb{R}^{S+1}$ onto $\mathcal V\times(0,\infty)$, with smooth inverse
\begin{equation}\label{eq:start_inverse}
\begin{gathered}
u_s = \log\frac{v_s}{1-v_s},\qquad a_1=u_1,\\[3pt]
a_s = \log\bigl(e^{u_s-u_{s-1}}-1\bigr)\ \ (s\ge 2),\qquad \beta=\log\tau.
\end{gathered}
\end{equation}
\end{lemma}

\begin{proof}
The softplus $x\mapsto\log(1+e^x)$ is a smooth bijection from $\mathbb{R}$ onto $(0,\infty)$ with smooth inverse $y\mapsto\log(e^y-1)$. Hence $a\mapsto u$ is a bijection onto the set of strictly increasing $u\in\mathbb{R}^S$: $u_1=a_1$ is free, and each increment $u_s-u_{s-1}$ ranges over $(0,\infty)$. The logistic function is a smooth, strictly increasing bijection from $\mathbb{R}$ onto $(0,1)$, so $u\mapsto v$ maps increasing vectors onto $\mathcal V$. Finally, $\beta\mapsto e^\beta$ is a smooth bijection from $\mathbb{R}$ onto $(0,\infty)$. Composing the three maps gives the claim, and reversing each step gives the inverse.
\end{proof}

\noindent Every $\theta\in\mathbb{R}^{S+1}$ therefore decodes to a valid $(v,\tau)$, and the optimizer and the sampler operate without constraints.

\section{MAP estimation}
\label{sec:MAP}

We augment the log-likelihood with a prior to obtain a maximum-a-posteriori (MAP) estimator. This regularizes the estimates and provides a high-density point at which to initialize the posterior sampler. By Bayes' rule, with likelihood $L(v,\tau)$ of \eqref{eq:joint_likelihood_obs},
\begin{equation}\label{eq:bayes_rule}
\pi(v,\tau\mid\mathcal{D})\propto L(v,\tau)\,\pi(v,\tau).
\end{equation}

\subsection{Priors}
\paragraph{Valuations.}
We place a uniform prior on the ordered region $\mathcal V$ of Lemma~\ref{lem:opt_valuation}, whose volume is $\tfrac{1}{S!}$, so that
\begin{equation}\label{eq:prior_v}
\begin{gathered}
\pi(v) = S!\,\mathbf{1}\{v\in\mathcal{V}\},\\[3pt]
\log\pi(v) = \log S! + \log\mathbf{1}\{v\in\mathcal{V}\}.
\end{gathered}
\end{equation}
This prior is flat over the ordered region: it is the law of $S$ sorted uniform draws, so each $v_s$ has marginal $\mathrm{Beta}(s,S+1-s)$.\footnote{On the unit interval the region $\mathcal V$ is the ordered sub-simplex of $(0,1)^S$, with volume $\tfrac{1}{S!}$; for a general interval the volume would be $\tfrac{(\bar p-\underline p)^S}{S!}$, and the extra factor would cancel against the matching term in the Jacobian below.}

\paragraph{Scale.}
We place a Gaussian prior on $\beta=\log\tau$, equivalently a log-normal prior on $\tau$:
\begin{equation}\label{eq:beta_prior}
\log\pi(\beta) = -\tfrac{1}{2}\log(2\pi\sigma_0^2) - \frac{(\beta-\mu_0)^2}{2\sigma_0^2}.
\end{equation}
The hyperparameters encode beliefs about the scale: $\mu_0=\log\tau_0$ centers the prior at $\tau_0$, and $\sigma_0$ controls its spread.

\subsection{Log-posterior in the unconstrained space}
\label{sec:log_post_unconstrained}
The prior on $\beta$ is stated directly in the unconstrained coordinate~\eqref{eq:beta_prior}, so only the map $a\to u\to v$ needs a Jacobian. By the change-of-variables formula, the induced prior in the unconstrained parameterization is
\begin{equation}\label{eq:induced_prior}
\pi_\Theta(a,\beta) = \pi\bigl(v(a)\bigr)\,\left|\det\frac{\partial v}{\partial a}\right|\,\pi(\beta).
\end{equation}
Taking logarithms, combining the prior on $v$~\eqref{eq:prior_v}, the prior on $\beta$~\eqref{eq:beta_prior}, and the log-Jacobian of the map $a\to u\to v$ (Online Appendix~\ref{app:grad_obs}), and absorbing the terms $\log S!$ and $-\tfrac12\log(2\pi\sigma_0^2)$, which do not depend on $(a,\beta)$, into an additive constant, the log-posterior is the sum of the log-likelihood~\eqref{eq:log_likelihood_obs} and the induced log-prior:
\begin{equation}\label{eq:log_posterior_obs}
\begin{aligned}
\mathcal{L}_{\mathrm{MAP}}(a,\beta) &= \ell\bigl(v(a),\,e^{\beta}\bigr)\\
&\quad - \frac{(\beta-\mu_0)^2}{2\sigma_0^2}\\
&\quad + \sum_{s=1}^S\log\sigma(u_s)\\
&\quad + \sum_{s=1}^S\log\bigl(1-\sigma(u_s)\bigr) + \sum_{s=2}^S\log\sigma(a_s),
\end{aligned}
\end{equation}
where the first line is the observed-membership log-likelihood~\eqref{eq:log_likelihood_obs}, the second is the Gaussian prior on $\beta$, and the last two hold the Jacobian corrections from the $a\to u\to v$ map.\footnote{The terms $\sum_s\log\sigma(u_s)+\sum_s\log(1-\sigma(u_s))$ are the logit Jacobian: they make $\exp(\mathcal{L}_{\mathrm{MAP}})$ the correct posterior density in $\theta$, so that decoded draws are draws from the posterior over $(v,\tau)$. The mode of this density is the mode in the unconstrained coordinates, which in general differs from the mode in $(v,\tau)$; this does not matter here, since the estimate serves to initialize the sampler.}

\begin{proposition}[Proper posterior]\label{prop:proper_obs}
For any data $\mathcal D$, $\int_{\mathbb{R}^{S+1}}\exp\bigl(\mathcal{L}_{\mathrm{MAP}}(\theta)\bigr)\,d\theta<\infty$, so $\pi(\theta\mid\mathcal D)\propto\exp\bigl(\mathcal{L}_{\mathrm{MAP}}(\theta)\bigr)$ is a proper density.
\end{proposition}

\begin{proof}
Each factor of $L(v,\tau)$ in~\eqref{eq:joint_likelihood_obs} is a probability, so $0<L\le 1$. The remaining terms of~\eqref{eq:log_posterior_obs} separate into a part in $a$ and a part in $\beta$. By Lemma~\ref{lem:reparam} and the change of variables, the exponential of the $a$-part is the Jacobian $\bigl|\det\partial v/\partial a\bigr|$, which integrates to the volume of $\mathcal V$, namely $1/S!$. The exponential of the $\beta$-part is the Gaussian kernel $\exp\{-(\beta-\mu_0)^2/(2\sigma_0^2)\}$, which is integrable. Hence the integral is finite.
\end{proof}

\subsection{MAP estimator}
\label{sec:map_estimator}
The MAP estimator is
\begin{equation}\label{eq:map_unconstrained}
\hat\theta_{\mathrm{MAP}} = \argmax_{\theta\in\mathbb{R}^{S+1}}\;\mathcal{L}_{\mathrm{MAP}}(\theta),
\end{equation}
decoded as $v(\hat a)$ and $\hat\tau=e^{\hat\beta}$: the posterior mode in $\theta$ mapped back, not the mode in $(v,\tau)$. Since $\theta$ is unconstrained, this is solved with standard optimizers, using the closed-form gradients of $\mathcal{L}_{\mathrm{MAP}}$ (Online Appendix~\ref{app:grad_obs}), and the same $\mathcal{L}_{\mathrm{MAP}}$ serves directly as the target for the posterior sampler of the next section.

\section{Computational methods}
\label{sec:computational}

\subsection{Multi-start L-BFGS}
\label{sec:multistart}
The log-posterior $\mathcal{L}_{\mathrm{MAP}}$ is generally non-concave in $\theta$, so a gradient optimizer converges to a local optimum. We therefore run the limited-memory Broyden--Fletcher--Goldfarb--Shanno algorithm with bounds (L-BFGS-B), with the scale bounded to $\beta\in[\log\tau_{\min},\log\tau_{\max}]$, $\tau_{\min}=10^{-9}$, $\tau_{\max}=10^{-1}$, and all other coordinates unbounded, from $n_{\mathrm{start}}$ distinct initializations $\theta_0^{(r)}$, obtaining a local optimum $\theta_\star^{(r)}$ from each, and keep the best,
\begin{equation}\label{eq:multistart}
\begin{gathered}
\theta_\star^{(r)} = \text{L-BFGS-B}\bigl(\theta_0^{(r)}\bigr),\quad r=1,\dots,n_{\mathrm{start}},\\[3pt]
\hat\theta = \argmin_{r=1,\dots,n_{\mathrm{start}}}\bigl(-\mathcal{L}_{\mathrm{MAP}}(\theta_\star^{(r)})\bigr).
\end{gathered}
\end{equation}

\paragraph{Generating starts.}
Each start is built by drawing candidate $(v,\tau)$ values and mapping them to the unconstrained space with the inverse~\eqref{eq:start_inverse} of Lemma~\ref{lem:reparam}. For the valuations we draw candidates from three families built on the base grid $x_s=\frac{s}{S+1}$, $s=1,\dots,S$: \emph{mid} ($x_s$), \emph{low} ($x_s^2$), and \emph{high} ($1-(1-x_s)^2$), which place candidates in the middle, lower, and upper parts of the unit interval. A Gaussian jitter with standard deviation $0.01$ is added, the vector is clipped to $[10^{-4},1-10^{-4}]$ and sorted to preserve the ordering (with this jitter two values cannot in practice reach the same bound, and exact ties, which would send $a_s$ in~\eqref{eq:start_inverse} to $-\infty$, have probability zero), and the $n_{\mathrm{start}}$ starts are divided equally among the three families. For the scale, $\log\tau^{(0)}$ is drawn uniformly on $[\log\tau_{\min},\log\tau_{\max}]$.

\paragraph{Warm starting.}
In the sequential procedure the previous estimate $\hat\theta^{(k-1)}$ is added as an extra candidate alongside the random starts, combining local refinement with dispersed global search.

\subsection{Posterior sampling via NUTS}
\label{sec:NUTS}
The MAP estimate is a point, with no measure of uncertainty; Thompson Sampling instead needs draws from the full posterior
\begin{equation}\label{eq:posterior_target}
\pi(\theta\mid\mathcal{D})\propto \exp\bigl(\mathcal{L}_{\mathrm{MAP}}(\theta)\bigr),
\end{equation}
which has no closed form, so we sample by Markov chain Monte Carlo. The No-U-Turn Sampler (NUTS) \citep{hoffman2014no} is an adaptive form of Hamiltonian Monte Carlo that removes the need to tune the trajectory length. It augments $\theta$ with a momentum $\xi$ and simulates the dynamics of
\[
H(\theta,\xi) = -\mathcal{L}_{\mathrm{MAP}}(\theta) + \tfrac12\, \xi^{\top} \mathcal{M}^{-1} \xi,
\]
with mass matrix $\mathcal{M}$, integrated by leapfrog steps and corrected by a Metropolis acceptance; NUTS builds a binary tree of such steps and stops once the trajectory begins to double back on itself.

Because every coordinate of $\theta$ is unconstrained, the log-posterior~\eqref{eq:log_posterior_obs}, which defines a proper density by Proposition~\ref{prop:proper_obs}, is itself the NUTS target, and the Jacobian corrections it carries guarantee that the draws represent the correct posterior over $(v,\tau)$.\footnote{Sampling in the unconstrained $\theta$ and decoding afterward is the standard way to run Hamiltonian Monte Carlo on a constrained target; sampling $(v,\tau)$ directly would force the ordering and positivity constraints into the sampler itself.} We initialize at $\hat\theta_{\mathrm{MAP}}$, which lies in a high-density region and shortens warm-up; after $T_{\mathrm{tune}}$ tuning iterations, over which the step size and $\mathcal{M}$ are adapted, we draw $M$ samples $\{\theta^{(m)}\}_{m=1}^M$, each of the form $\theta^{(m)}=(a^{(m)},\beta^{(m)})$ as in Section~\ref{sec:reparam}, and decode each as $v^{(m)}=v(a^{(m)})$ and $\tau^{(m)}=e^{\beta^{(m)}}$.

\subsection{Sufficient statistics}
\label{sec:suff_stats}
When the same (segment, price) pair recurs, its likelihood terms can be pooled. Let $n_{s,i}$ be the number of segment-$s$ customers posted price $p_i$, and $n_{s,i}^+$ the number of those who purchased. Grouping~\eqref{eq:log_likelihood_obs_factored} over the $P$ distinct posted prices,
\begin{equation}\label{eq:ll_suff_obs}
\begin{aligned}
\ell(v,\tau) = \sum_{s=1}^S\sum_{i=1}^P\Bigl[\,
  &n_{s,i}^+\log\sigma\!\left(\frac{v_s-p_i}{\tau}\right)\\
  &+ \bigl(n_{s,i}-n_{s,i}^+\bigr)\log\!\left(1-\sigma\!\left(\frac{v_s-p_i}{\tau}\right)\right)\Bigr].
\end{aligned}
\end{equation}
In the sequential setting the same price is posted many times, so this $S\times P$ aggregation is a substantial computational saving and leaves the value of $\ell$ unchanged.

\section{The TS-NUTS-Obs algorithm}
\label{sec:algorithm_obs}

We now combine the estimation and sampling machinery into a sequential pricing algorithm for the observed-membership setting. At each outer round the algorithm re-estimates the MAP from the data collected so far, draws $M$ posterior samples by NUTS, and uses Thompson Sampling \citep{thompson1933likelihood} of the demand curve to post $M$ corresponding prices. Before the first round, an initial design of $T_0$ prices, chosen by Latin hypercube sampling so they cover the price range evenly, seeds the estimation.

\paragraph{Pricing rule.}
The firm posts a single price to each customer and does not price-discriminate (Assumption~(A3)), so the profit-maximizing price aggregates the segment-level purchase probabilities through the known weights $\psi$. With $S$ and $\psi$ in hand under observed membership, the posted price is
\begin{equation}\label{eq:posting_obs}
\hat p^{(m)} \in \argmax_{p\in\{v_1^{(m)},\dots,v_S^{(m)}\}} \; p\,\sum_{s=1}^S \psi_s\,\mathbbm{1}\bigl(v_s^{(m)}\ge p\bigr).
\end{equation}
Restricting the candidates to the sampled valuations is exact by Lemma~\ref{lem:opt_valuation}, applied to the draw $(v^{(m)},\psi)$.\footnote{We use the step posting rule throughout the observed-membership setting. Because $S$ and $\psi$ are known, the sampled valuations and weights pin down the population step demand directly, so there is no need to post through the smoothed surrogate, which serves only to make estimation differentiable.} In practice posted prices lie on a fine grid (step $10^{-4}$ in our experiments, Section~\ref{sec:sim_setting}), and we floor the chosen valuation onto it, which keeps the posted price at or below the targeted valuation, on the purchase side of the threshold.\footnote{Pricing exactly at an estimated discontinuity is hazardous when its location is uncertain, since a small misplacement can flip a large share of demand. \citet{den2020discontinuous} address this by perturbing their estimated discontinuity locations by a fixed step to either side. In our setting the same robustness arises automatically: the posterior draws $v_s^{(m)}$ already spread posted prices around each threshold in proportion to the firm's uncertainty, so no deliberate perturbation is needed, and the grid floor serves only as discretization, with rounding down keeping the price on the purchase side.}

\begin{algorithm*}[t]
\caption{TS-NUTS-Obs: Thompson Sampling with observed segment membership}
\label{alg:ts_nuts_obs}
\begin{algorithmic}[1]
\Require initial design size $T_0$, outer rounds $n_{\mathrm{iter}}$, posterior sample size $M$, NUTS tuning iterations $T_{\mathrm{tune}}$, number of segments $S$, segment weights $\psi$
\State generate an initial design $\mathcal{D}_0=\{(p_t,y_t,z_t)\}_{t=1}^{T_0}$ by posting $T_0$ prices drawn with Latin hypercube sampling over $\mathcal{P}$; set $\mathcal{D}\leftarrow\mathcal{D}_0$ and initialize the sufficient statistics
\For{$k=1,\dots,n_{\mathrm{iter}}$}
    \State obtain the MAP $\hat\theta^{(k)}$ by multi-start L-BFGS on~\eqref{eq:log_posterior_obs}, warm-started at $\hat\theta^{(k-1)}$
    \State draw $M$ posterior samples $\{(v^{(m)},\tau^{(m)})\}_{m=1}^M$ by NUTS initialized at $\hat\theta^{(k)}$
    \For{$m=1,\dots,M$}
        \State post $\hat p^{(m)} \in \argmax_{p\in\{v_1^{(m)},\dots,v_S^{(m)}\}} p\sum_{s=1}^S \psi_s\,\mathbbm{1}(v_s^{(m)}\ge p)$
        \State observe purchase $y$ and segment $z$; update $\mathcal{D}$ and the sufficient statistics
    \EndFor
\EndFor
\State \Return realized profit and regret trajectories
\end{algorithmic}
\end{algorithm*}

The batch structure of Algorithm~\ref{alg:ts_nuts_obs} keeps the cost manageable: NUTS is invoked $n_{\mathrm{iter}}$ times rather than once per transaction. Within a round the posterior is held fixed and $M$ prices are posted (steps 5--8), and it is refreshed only at the start of the next round (steps 3--4).

\begin{restatable}[Logarithmic regret under observed membership]{theorem}{thmobs}\label{thm:obs}
Let prices, including the $T_0$ prices of the initial design, be posted on the grid $\mathcal G=\{0,h,2h,\dots,1\}$, let $g^\star$ be the largest grid price below $p^\star$, and let $\Delta$ be the gap between $\pi^\star$ and the profit at the best other valuation. Suppose that no valuation lies on $\mathcal G$, consecutive valuations are more than $h$ apart, $\Delta>2h$, and the posterior draws are exact and mutually independent given the data. Then TS-NUTS-Obs, with the prior of Section~\ref{sec:MAP}, satisfies
\[
\mathrm{Regret}(\Psi,\{v,\psi\},T)=\delta_h T+O(\log T),\qquad \delta_h:=\pi^\star-g^\star q(g^\star;v,\psi)\in(0,h),
\]
where every policy that posts on $\mathcal G$ has regret at least $\delta_h T$, and the $O(\log T)$ term is at most $\frac{1+o(1)}{h}\sum_{s}\psi_s^{-1}\log_2 T$, with constants depending on the instance $(v,\psi)$, on $h$, on $T_0$ and on the prior. With the posterior refreshed once every $M$ customers, the bound gains an additive term of order $M$, with constants depending on $h$ and $\psi$.
\end{restatable}
\begin{proof}
    See Online Appendix~\ref{app:proof}.
\end{proof}

\section{Extension: probabilistic segment membership}
\label{sec:soft}

In the observed-membership setting the firm learns each customer's segment from the transaction record; in the unobserved setting of the next section it learns nothing. Between these lies the common case in which a classifier, trained on covariates, attaches to each transaction a probability over segments rather than a hard label. We extend the framework to this setting, which nests the other two as boundary cases.

\subsection{Problem definition}
\label{sec:soft_problem}
Each customer $t$ still belongs to exactly one segment $z_t\in\{1,\dots,S\}$ with $\mathbb{P}(z_t=s)=\psi_s$. As under observed membership, the price is posted before anything about the customer is seen, and segment information is attached to the transaction record afterwards, for buyers and non-buyers alike. What arrives is not a label but a belief vector
\begin{equation}\label{eq:gamma_def}
\begin{gathered}
\gamma_t = (\gamma_{t,1},\dots,\gamma_{t,S})\in\Delta^{S-1},\\[3pt]
\gamma_{t,s} := \mathbb{P}(z_t=s\mid \text{covariates of customer } t),
\end{gathered}
\end{equation}
produced by a classifier the firm already operates, where $\Delta^{S-1}=\{x\in\mathbb{R}^S: x_s\ge 0,\ \sum_{s=1}^S x_s=1\}$ is the probability simplex.

We take the classifier to be calibrated,
\begin{equation}\label{eq:calibration}
\mathbb{P}(z_t=s\mid \gamma_t)=\gamma_{t,s},\qquad s=1,\dots,S,
\end{equation}
so that taking expectations gives
\begin{equation}\label{eq:psi_mean}
\mathbb{E}[\gamma_{t,s}]=\mathbb{P}(z_t=s)=\psi_s:
\end{equation}
the population weights are the mean of the belief vectors. The data are $\mathcal{D}=\{(p_t,y_t,\gamma_t)\}_{t=1}^T$. The number of segments $S$ is fixed by the classifier and known, and the unknown parameters are again $v$ and $\tau$. In addition to (A1)--(A3) of Section~\ref{sec:setting}, three assumptions are used throughout.
\begin{enumerate}
\item[(S1)] (A1) extends to the belief vectors: the pairs $(z_t,\gamma_t)$ are independent and identically distributed across customers.
\item[(S2)] The posted price $p_t$ depends only on the history $\mathcal{H}_{t-1}=\{(p_j,y_j,\gamma_j)\}_{j=1}^{t-1}$ and on independent sampling randomness, so it is independent of the current pair $(z_t,\gamma_t)$.
\item[(S3)] Given the segment and the price, the belief vector carries no further information about the purchase. %
\end{enumerate}
Consistent with (A3), the belief is used only to learn demand, never to set customer-specific prices.

\subsection{Smoothed Bernoulli model}
\label{sec:soft_smoothed}
The logistic approximation~\eqref{eq:smoothed} and the shorthand $\sigma_{t,s}$ of~\eqref{eq:sigma_shorthand} carry over unchanged: conditional on segment $s$, a customer buys at $p_t$ with probability $\sigma_{t,s}$. The segment itself is hidden, so the purchase probability given what the firm records marginalizes over it.\footnote{Compared with the unobserved-membership marginal~\eqref{eq:q_logistic_full}, the weights in~\eqref{eq:q_soft} are the customer-specific $\gamma_t$ rather than the population $\psi$; compared with the observed-membership probability $\sigma_{t,z_t}$, the single sigmoid is replaced by a $\gamma_t$-weighted average over all $S$ sigmoids.}

\begin{proposition}[Purchase probability]\label{prop:q_soft}
Under~\eqref{eq:calibration}, (S2), and (S3),
\begin{equation}\label{eq:q_soft}
q_t := \mathbb{P}(Y_t=1\mid p_t,\gamma_t)=\sum_{s=1}^S \gamma_{t,s}\,\sigma_{t,s}.
\end{equation}
\end{proposition}

\begin{proof}
Condition on the latent segment and marginalize. By (S2), conditioning on $p_t$ does not change the distribution of $z_t$ given $\gamma_t$, and by (S3), $\mathbb{P}(Y_t=1\mid p_t,z_t=s,\gamma_t)=\mathbb{P}(Y_t=1\mid p_t,z_t=s)=\sigma_{t,s}$. Hence $q_t=\sum_{s}\mathbb{P}(z_t=s\mid\gamma_t)\,\sigma_{t,s}=\sum_s\gamma_{t,s}\,\sigma_{t,s}$ by~\eqref{eq:calibration}.
\end{proof}

\subsection{Likelihood and log-likelihood}
\label{sec:soft_likelihood}
Given $p_t$ and $\gamma_t$, the outcome is Bernoulli with success probability $q_t$. As in Section~\ref{sec:likelihood_obs}, the likelihood factors over rounds: by (S1)--(S3), each round contributes $\mathbb{P}(\gamma_t)\,\mathbb{P}(p_t\mid\mathcal{H}_{t-1})\,q_t^{\,y_t}(1-q_t)^{1-y_t}$, and the first two factors do not involve $(v,\tau)$. The log-likelihood is therefore
\begin{equation}\label{eq:log_likelihood_soft}
\ell^{\mathrm{soft}}(v,\tau) = \sum_{t=1}^T\Bigl[\,y_t\log q_t + (1-y_t)\log(1-q_t)\,\Bigr],
\end{equation}
with $q_t$ given by~\eqref{eq:q_soft}. Unlike the observed-membership log-likelihood~\eqref{eq:log_likelihood_obs_factored}, it does not factorize across segments: every valuation enters every term through the mixture, so the segments are coupled through the data as well as through the shared scale $\tau$. Unlike the unobserved case~\eqref{eq:log_likelihood_full}, the mixture weights vary from customer to customer.

\begin{proposition}[Two exact limits]\label{prop:limits_soft}
\begin{enumerate}
\item[(i)] If $\gamma_t=e_{z_t}$ for every $t$, where $e_s$ is the $s$-th unit vector, then $q_t=\sigma_{t,z_t}$ and $\ell^{\mathrm{soft}}$ is the observed-membership log-likelihood~\eqref{eq:log_likelihood_obs}.
\item[(ii)] If $\gamma_t=\psi$ for every $t$, then $q_t=\sum_s\psi_s\sigma_{t,s}$ and $\ell^{\mathrm{soft}}$ is the unobserved-membership log-likelihood~\eqref{eq:log_likelihood_full} with known weights.
\end{enumerate}
\end{proposition}

\begin{proof}
Substitute into~\eqref{eq:q_soft}. In (i) the sum collapses to its $z_t$ term; in (ii) the weights no longer depend on $t$.
\end{proof}

\begin{remark}[Why the heterogeneity helps]\label{rem:heterogeneity}
In the unobserved setting every observation carries the same weight vector, and the mixture is identified only slowly when a segment holds little mass or sits close to its neighbour. Here the weights vary across customers: an observation with $\gamma_t$ concentrated on segment $s$ behaves almost like a labelled observation for that segment, and the spread of $\gamma_t$ across customers is what conditions the mixture.
\end{remark}

\subsection{Reparameterization, MAP, and posterior sampling}
\label{sec:soft_reparam_map}
Because $S$ is known and $\gamma_t$ is observed, the only unknown parameters are $v$ and $\tau$, exactly as under observed membership. The reparameterization of Section~\ref{sec:reparam} therefore applies unchanged (Lemma~\ref{lem:reparam}), with $\theta=(a_1,\dots,a_S,\beta)\in\mathbb{R}^{S+1}$.

\paragraph{Log-posterior.}
The priors and Jacobian terms are as in Section~\ref{sec:MAP}, only the likelihood term differs from the observed-membership log-posterior.\footnote{Proposition~\ref{prop:proper_obs} carries over, since its proof uses only $0<L\le 1$, so
posterior again defines a proper density.}

Its gradients have the same form as the observed-membership ones (Online Appendix~\ref{app:grad_soft}); the only change is inside the likelihood contribution, where customer $t$ enters segment $s$ through its belief $\gamma_{t,s}$ rather than the indicator $\mathbbm{1}(z_t=s)$. NUTS then samples from this posterior, initialized at the MAP, as before.

\subsection{Pricing rule and algorithm}
\label{sec:soft_alg}

\paragraph{Estimating the segment weights.}
The posting rule needs $\psi$, which is not a free parameter here: by~\eqref{eq:psi_mean} it is the mean of the belief vectors. We estimate it by the running average
\begin{equation}\label{eq:psihat}
\hat\psi_t=\frac{1}{t}\sum_{i=1}^{t}\gamma_i .
\end{equation}

By (S1) and~\eqref{eq:psi_mean}, the $\gamma_i$ are independent and identically distributed with mean $\psi$, so $\hat\psi_t$ is unbiased and, by the strong law of large numbers, converges to $\psi$ almost surely.

\paragraph{Pricing rule.}
Because the price is posted before anything about the customer is seen, the firm maximizes expected profit over the arriving population.

\begin{proposition}[Expected profit]\label{prop:posting_soft}
Under (S2), the expected profit of posting $p$ is
\begin{equation}\label{eq:expected_profit_soft}
\Pi(p)=p\,\mathbb{E}_{\gamma_t}\Bigl[\textstyle\sum_{s}\gamma_{t,s}\,\sigma\bigl(\tfrac{v_s-p}{\tau}\bigr)\Bigr]
=p\sum_{s}\psi_s\,\sigma\!\left(\frac{v_s-p}{\tau}\right).
\end{equation}
\end{proposition}

\begin{proof}
Take the expectation of~\eqref{eq:q_soft} over the belief vector, which by (S2) is independent of $p$, and use linearity and~\eqref{eq:psi_mean}.
\end{proof}

\noindent In the step limit $\tau\to0^{+}$, $\Pi(p)\to p\,q(p;v,\psi)$ at every price other than a valuation, the population profit of Section~\ref{sec:objective}, whose maximum lies at a valuation by Lemma~\ref{lem:opt_valuation}. A Thompson Sampling step therefore draws $(v^{(m)},\tau^{(m)})$ from the posterior and posts
\begin{equation}\label{eq:posting_soft}
\hat p^{(m)} \in \argmax_{p\in\{v_1^{(m)},\dots,v_S^{(m)}\}} p\,\sum_{s=1}^S \hat\psi_s\,\mathbbm{1}\bigl(v_s^{(m)}\ge p\bigr),
\end{equation}
where $\hat\psi$ is the current estimate~\eqref{eq:psihat}, computed from the belief vectors recorded before the price is posted. This is the observed-membership rule~\eqref{eq:posting_obs} with $\hat\psi$ in place of the known $\psi$, and is exact by Lemma~\ref{lem:opt_valuation} applied to $(v^{(m)},\hat\psi)$.\footnote{As under observed membership, the chosen valuation is floored onto the price grid.}

Algorithm~\ref{alg:ts_nuts_soft} (Online Appendix~\ref{app:grad_soft}) has the structure of TS-NUTS-Obs: the belief vector replaces the label in the data record and hence in the likelihood, and the known weights are replaced by their running estimate in the posting rule. No model-selection step appears, because $S$ is fixed by the classifier.

\section{Extension: unobserved segment membership}
\label{sec:extension}

The observed and probabilistic settings both rely on information about the arriving customer. Such information is not necessarily available in the privacy-constrained, new-market, third-party, and anonymous-checkout cases. The firm then sees only posted prices and purchase outcomes, $\mathcal{D}=\{(p_t,y_t)\}_{t=1}^T$, and must learn the segment structure jointly with the valuations. The number of segments $S$ and the weights $\psi$ are now unknown as well, and we estimate $v$, $\tau$, $\psi$, and select $S$ from the data.

A natural alternative is to abandon the segment structure entirely and reduce the problem to a generic Bernoulli bandit over discrete prices. We retain the mixture model, because the mixture form imposes substantive demand structure: $q(p;v,\tau,\psi)=\sum_{s=1}^S\psi_s\,\sigma\!\left(\frac{v_s-p}{\tau}\right)$ is monotonically non-increasing in $p$ and is a sum of $S$ logistic transitions located at the segment valuations.

We retain all of the machinery of Sections~\ref{sec:reparam}--\ref{sec:computational} and extend it to additionally estimate $\psi$ and select $S$ from the data.

\subsection{Likelihood under unobserved membership}
\label{sec:likelihood_unobs}
With membership unobserved, the purchase probability marginalizes over segments,
\begin{align}
q(p;v,\tau,\psi) &:= \mathbb{P}(Y=1\mid p) \nonumber\\
&= \sum_{s=1}^S \mathbb{P}(Y=1\mid p,z=s)\,\mathbb{P}(z=s) \nonumber\\
&= \sum_{s=1}^S \psi_s\,\sigma\!\left(\frac{v_s-p}{\tau}\right),
\label{eq:q_logistic_full}
\end{align}
and, writing $q_t := q(p_t;v,\tau,\psi)$, the log-likelihood is
\begin{equation}\label{eq:log_likelihood_full}
\ell(v,\tau,\psi) = \sum_{t=1}^T\bigl[\,y_t\log q_t + (1-y_t)\log(1-q_t)\,\bigr].
\end{equation}
Unlike the observed case~\eqref{eq:log_likelihood_obs_factored}, this does not factorize: every observation depends on the entire weighted mixture, coupling all segments through every customer.\footnote{As in Section~\ref{sec:suff_stats}, terms with the same posted price can be pooled, here by price alone, since $q_t$ depends on the customer only through $p_t$: with $n_i$ customers and $n_i^+$ purchases at price $p_i$, $\ell(v,\tau,\psi)=\sum_i\bigl[n_i^+\log q(p_i;v,\tau,\psi)+(n_i-n_i^+)\log\bigl(1-q(p_i;v,\tau,\psi)\bigr)\bigr]$.}

The posterior concentrates on a valuation only where prices near it are posted, and Thompson Sampling posts them mainly while that valuation is plausibly the optimal price. Where they are posted, locating $v_s$ without labels means detecting a drop of $\psi_s$ in the purchase probability, which takes a number of observations roughly proportional to $1/\psi_s^2$, and two valuations closer than the spacing of the posted prices cannot be told apart. A segment with little mass is therefore learned slowly, and one whose valuation is never close to optimal is barely learned at all, at little cost in profit.

\subsection{Reparameterizing the weights: $w\to\psi$}
\label{sec:reparam_w}
Since every $\psi_s>0$, the weights lie in the interior of the simplex $\Delta^{S-1}$ of Section~\ref{sec:soft_problem}. To enable unconstrained optimization and HMC, we map them bijectively onto $\mathbb{R}^{S-1}$. We introduce $w=(w_1,\dots,w_{S-1})\in\mathbb{R}^{S-1}$ and pin the last coordinate at $w_S=0$ as a reference. This pinning is necessary because the softmax map from $\mathbb{R}^S$ to the simplex is not bijective: adding a constant to every $w_j$ leaves $\psi$ unchanged. Fixing $w_S=0$ removes the redundancy and reduces the free parameters from $S$ to $S-1$. The weights are
\begin{equation}\label{eq:softmax}
\psi_s = \frac{\exp(w_s)}{\sum_{j=1}^S\exp(w_j)},\qquad s=1,\dots,S,\quad w_S=0,
\end{equation}
which are strictly positive and sum to one by construction.

\paragraph{Derivative of the softmax.}
By the quotient rule (Online Appendix~\ref{app:grad_full}), for $j=1,\dots,S-1$,
\begin{equation}\label{eq:softmax_deriv}
\frac{\partial\psi_s}{\partial w_j}=\psi_s\bigl(\delta_{sj}-\psi_j\bigr),
\end{equation}
with the Kronecker delta $\delta_{sj}=\mathbbm{1}(s=j)$. Increasing $w_j$ thus shifts probability mass toward segment $j$ and away from every other, weighted by the current probabilities.

\paragraph{Jacobian determinant.}
Only $S-1$ components of $\psi$ are free, since $\psi_S=1-\sum_{s=1}^{S-1}\psi_s$.

\begin{lemma}[Softmax reparameterization]\label{lem:softmax}
The map $w\mapsto(\psi_1,\dots,\psi_{S-1})$ defined by~\eqref{eq:softmax} with $w_S=0$ is a smooth bijection from $\mathbb{R}^{S-1}$ onto the interior of $\Delta^{S-1}$, written in its first $S-1$ coordinates, with smooth inverse $w_j=\log(\psi_j/\psi_S)$, and
\begin{equation}\label{eq:softmax_jac}
\log\left|\det\frac{\partial\psi}{\partial w}\right| = \sum_{s=1}^S\log\psi_s,
\end{equation}
the sum running over all $S$ segments, including the pinned $\psi_S$.
\end{lemma}

\begin{proof}
By~\eqref{eq:softmax}, $\psi_j/\psi_S=e^{w_j}$, so every interior $\psi$ has the unique preimage $w_j=\log(\psi_j/\psi_S)$, and both maps are smooth. By~\eqref{eq:softmax_deriv} the Jacobian is $J=D-\tilde\psi\tilde\psi^{\top}$, with $D=\mathrm{diag}(\psi_1,\dots,\psi_{S-1})$ and $\tilde\psi=(\psi_1,\dots,\psi_{S-1})^{\top}$. By the matrix determinant lemma, $\det J=\det D\,\bigl(1-\tilde\psi^{\top}D^{-1}\tilde\psi\bigr)=\prod_{s=1}^{S-1}\psi_s\bigl(1-\sum_{s=1}^{S-1}\psi_s\bigr)=\prod_{s=1}^{S}\psi_s$.
\end{proof}

The full unconstrained vector is now $\theta=(a_1,\dots,a_S,\beta,w_1,\dots,w_{S-1})\in\mathbb{R}^{2S}$.

\subsection{MAP estimation with unknown $\psi$}
\label{sec:map_full}
We place a Dirichlet prior on the simplex,
\begin{equation}\label{eq:dirichlet}
\begin{gathered}
\pi(\psi) = \mathrm{Dir}(\psi;\alpha_1,\dots,\alpha_S)
= \frac{\Gamma\!\bigl(\sum_s\alpha_s\bigr)}{\prod_s\Gamma(\alpha_s)}\prod_{s=1}^S\psi_s^{\alpha_s-1},\\[3pt]
\log\pi(\psi) = \sum_{s=1}^S(\alpha_s-1)\log\psi_s + C,
\end{gathered}
\end{equation}
with $\alpha_s=1$ giving a uniform prior on the simplex; the priors on $v$ and $\beta$ are as in Section~\ref{sec:MAP}. Combining the mixture log-likelihood~\eqref{eq:log_likelihood_full}, these priors, and the Jacobian terms (including~\eqref{eq:softmax_jac}),
\begin{equation}\label{eq:log_posterior_full}
\begin{aligned}
\mathcal{L}_{\mathrm{MAP}}^{\mathrm{full}}(a,\beta,w) &= \ell\bigl(v(a),e^{\beta},\psi(w)\bigr)\\
&\quad - \frac{(\beta-\mu_0)^2}{2\sigma_0^2}\\
&\quad + \sum_{s=1}^S\log\sigma(u_s)\\
&\quad + \sum_{s=1}^S\log\bigl(1-\sigma(u_s)\bigr) + \sum_{s=2}^S\log\sigma(a_s)\\
&\quad + \sum_{s=1}^S \alpha_s\log\psi_s(w),
\end{aligned}
\end{equation}
where the terms are the mixture log-likelihood, the Gaussian prior on $\beta$, the $a\to u\to v$ Jacobian, and, on the last line, the Dirichlet prior combined with the softmax Jacobian.\footnote{Proposition~\ref{prop:proper_obs} extends to~\eqref{eq:log_posterior_full}: the likelihood is again bounded by one, and the Dirichlet prior on $\psi$ is proper, so the posterior over $(a,\beta,w)$ is a proper density.}

\paragraph{Gradient.}
The gradients with respect to $a$ and $\beta$ follow as under observed membership, and the weights add a block in $w$ (Online Appendix~\ref{app:grad_full}).

\subsection{Model selection for unknown $S$}
\label{sec:model_selection}
When the number of segments is also unknown, we embed estimation within a model-selection step. For each candidate $S\in\{1,\dots,S_{\max}\}$, we estimate $\hat\theta_S$ via multi-start L-BFGS using the full log-posterior~\eqref{eq:log_posterior_full} and evaluate an information criterion.

Let $\hat\ell_S$ denote the log-likelihood~\eqref{eq:log_likelihood_full} at $\hat\theta_S$, for $S$ segments and $n$ observations; the model has $2S$ free parameters, the full $(a,\beta,w)$ vector. We use the corrected Akaike information criterion (AICc) \citep{hurvich1989regression},
\begin{equation}\label{eq:aicc}
\mathrm{AICc}(S) = -2\hat\ell_S + 4S + \frac{4S(2S+1)}{n-2S-1},
\end{equation}
which applies a finite-sample correction (set to $+\infty$ if $n-2S-1\le 0$) that matters most in the early rounds, when few observations are available. Since $\hat\theta_S$ maximizes the log-posterior rather than the likelihood, $\hat\ell_S$ stands in for the maximized log-likelihood; the prior and Jacobian terms do not grow with $n$, so the gap vanishes as data accumulate, and the prior on $\beta$ keeps $\hat\tau$ away from zero, where the likelihood of step demand is approached only in the limit. The selected number of segments is
\begin{equation}\label{eq:s_hat}
\hat S = \argmin_{S\in\{1,\dots,S_{\max}\}}\mathrm{AICc}(S).
\end{equation}
Since the dataset grows over time, the model-selection step is repeated at every outer iteration. Early rounds with little data tend to favour simpler models; later rounds can support richer ones.

\subsection{The TS-NUTS-Full algorithm}
\label{sec:algorithm_full}
The outer loop matches TS-NUTS-Obs, with two additions: a model-selection step for $\hat S$ at the start of each round, and joint posterior draws $\{(v^{(m)},\tau^{(m)},\psi^{(m)})\}$ that now include the weights. Pricing uses the step rule of the other two settings, now with the sampled weights: for a draw $(v^{(m)},\tau^{(m)},\psi^{(m)})$,
\begin{equation}\label{eq:posting_full}
\hat p^{(m)} \in \argmax_{p\in\{v_1^{(m)},\dots,v_{\hat S}^{(m)}\}} p\sum_{s=1}^{\hat S}\psi_s^{(m)}\,\mathbbm{1}\bigl(v_s^{(m)}\ge p\bigr),
\end{equation}
which is exact by Lemma~\ref{lem:opt_valuation} applied to $(v^{(m)},\psi^{(m)})$; as before, the chosen valuation is floored onto the price grid.

TS-NUTS-Full (Algorithm~\ref{alg:ts_nuts_full}, Online Appendix~\ref{app:grad_full}) adapts the valuations, the scale, the segment sizes, and the number of segments entirely from (price, outcome) data. The MAP weights enter only as the NUTS initialization; pricing uses the per-draw $\psi^{(m)}$, which co-varies with $v^{(m)}$ and $\tau^{(m)}$ in a way a single plug-in estimate could not, and which Thompson Sampling requires.

\section{Numerical experiments}
\label{sec:numerical}

We evaluate the three-member TS-NUTS family across nine demand environments against five established benchmarks. All of them post a single price each round. Two of the benchmarks match the information of one of our settings: UCB-PI tuned \citep{misra2019dynamic} observes segment labels with $S$ and $\psi$ known, as TS-NUTS-Obs does, and \citet{cesa2019dynamic} observe only purchases, as TS-NUTS-Full does. Comparing our three algorithms also shows the value of segment information. We write Obs, Soft, and Full for TS-NUTS-Obs, TS-NUTS-Soft, and TS-NUTS-Full.

\subsection{Simulation setting}
\label{sec:sim_setting}

Our simulation design follows the dynamic-pricing-with-learning literature. We take from \citet{misra2019dynamic} the segment-based monopolist setup, the evaluation by regret against the optimal fixed price, and three of the Beta families of their simulation study for the segment valuations. Following \citet{den2020discontinuous}, who study demand with a varying number of discontinuities, we vary the number of segments $S$.

\paragraph{Demand environments.}
We take $S\in\{1,2,3\}$. For each replication we draw the segment weights $\psi$ from the uniform distribution on the probability simplex, following \citet{misra2019dynamic},
and we draw the $S$ segment valuations, in sorted order, from one of three Beta shapes that produce qualitatively distinct demand:
\begin{itemize}
\item \textbf{Symmetric:} $v_s\sim\mathrm{Beta}(2,2)$, valuations concentrated near the centre.
\item \textbf{Right-skewed:} $v_s\sim\mathrm{Beta}(2,9)$, valuations concentrated near the lower end (low optimal prices).
\item \textbf{Left-skewed:} $v_s\sim\mathrm{Beta}(9,2)$, valuations concentrated near the upper end (high optimal prices).
\end{itemize}
The price space is the unit interval $[0,1]$, and posted prices are restricted to a four-decimal grid.

\paragraph{Algorithm parameters.}
All three algorithms share the same settings: an initial design of $T_0=10$ Latin hypercube samples,
$n_{\mathrm{iter}}=249$ outer iterations, $M=10$ posterior samples per iteration, $T_{\mathrm{tune}}=200$ NUTS tuning iterations, $n_{\mathrm{start}}=10$ multi-start L-BFGS initializations, and prior hyperparameters $\mu_0=-7$ and $\sigma_0=3$ (centering the prior on $\tau$ at approximately $10^{-3}$). The total horizon is therefore $T_0+n_{\mathrm{iter}}M=2{,}500$ customers in every run. Across the three, only Full adds a model-selection step, choosing $\hat S$ by AICc~\eqref{eq:aicc} at each outer iteration; this makes it the most expensive per iteration, since each iteration runs the inner loop of multi-start L-BFGS for every candidate $S\in\{1,\dots,S_{\max}\}$, with $S_{\max}=5$.

\paragraph{Benchmarks.}
We compare against five algorithms:
\begin{itemize}
\item \textbf{UCB1 (unscaled):} the standard UCB1 of \citet{auer2002finite} with exploration bonus $\sqrt{\tfrac{2\log t}{n_{kt}}}$, assuming profits in $[0,1]$.
\item \textbf{UCB1 (scaled):} a variant with price-scaled bonus $p_k\sqrt{\tfrac{2\log t}{n_{kt}}}$, accounting for the fact that profits at arm $k$ lie in $[0,p_k]$; this is the bonus of UCB-PI without its partial-identification bounds, so the comparison separates the two, as in \citet[online appendix A5.2]{misra2019dynamic}.
\item \textbf{UCB-PI tuned:} the partial-identification algorithm of \citet{misra2019dynamic} (their Equation~9), which requires observed segment membership with $S$ and $\psi$ known.\footnote{We switch a price off when its upper bound is no better than the largest lower bound among the other prices, as their text defines domination. With the maximum taken over all prices, as in their Equation~(9), a price whose profit is pinned down and is the highest lower bound would switch itself off.}
\item \textbf{Thompson Sampling:} a Beta-Bernoulli variant treating each discrete price as an independent arm, with no pricing structure or segment awareness.
\item \textbf{Cesa-Bianchi et al.:} Algorithm~1 of \citet{cesa2019dynamic}, which, like Full, assumes finitely many unknown valuations and observes only whether each customer buys. 
It runs a binary search for the valuations in blocks of $\lceil 8\sqrt{T/k}\,\ln\delta^{-1}\rceil$ rounds, where $k$ is the number of valuations found so far, and then UCB1 on the prices found.
Its confidence input $\delta$ sets the block length: the smaller $\delta$, the longer each block. 
With the $\delta=T^{-2}$ of their Theorem~3 the first block alone lasts about $6{,}260$ rounds, longer than our horizon of $2{,}500$. 
We therefore try $24$ larger values of $\delta$, which shorten the first block from about $6{,}260$ rounds to a single round, and report each environment at the $\delta$ with the highest profit. Their Theorem~3 does not cover these larger values.\footnote{$\delta\in\{T^{-2},0.1,0.223,0.368,0.5,0.607,0.7,0.8,0.861,0.9,0.928,0.95,0.96,0.97,0.98,0.99\}$ together with $\delta\in\{0.991,0.992,\dots,0.998\}$ in steps of $0.001$.}
\end{itemize}

\paragraph{Note on UCB-PI and within-segment heterogeneity.}
The UCB-PI framework of \citet{misra2019dynamic} accommodates within-segment heterogeneity through a parameter $d$ that bounds the deviation of individual valuations from their segment midpoint. In our data-generating process, valuations are deterministic within each segment ($d^*=0$), and UCB-PI learns this from the data: the bias-corrected estimate $\hat d_t$ shrinks as observations accumulate, and the partial-identification bounds tighten accordingly. Our smoothing scale $\tau$ is learned from the data in much the same way, but it also carries a prior centred near zero, so the specification favours us here: little has to be learned about within-segment spread, while UCB-PI must infer its absence. When valuations are spread over a band, $\hat\tau$ grows with the spread and the fitted curve follows the true purchase probability (Online Appendix~\ref{app:spread}). Their own robustness runs show that UCB-PI also does better without within-segment spread than with their default spread \citep[online appendix A5.3]{misra2019dynamic}, so this setting is a favourable one for UCB-PI as well.

The number of arms sets the granularity of the price set, and it trades off against the difficulty of learning. With too few arms, the best price in the set can sit far from the true optimum, so even a policy that learns perfectly leaves profit on the table. With too many, there are more prices to tell apart, which slows convergence and can push up cumulative regret. We therefore run each bandit baseline except Cesa-Bianchi et al., which finds its own prices, at three arm counts, $K\in\{5,10,100\}$, with the arms spread evenly over $(0,1]$. For a fair comparison, every algorithm is run on the same horizon and evaluated against the same buyer stream within each replication, with seeds aligned across algorithms, so every policy faces the same sequence of true segments. We run $R=50$ replications per environment. 

\paragraph{Performance metrics.}
\begin{itemize}
\item \textbf{Mean profit:} the running average of realized profit, normalized by the optimal expected profit $\pi^\star=\max_p p\,q(p;v,\psi)$ under the true step demand. Values close to one indicate near-optimal performance.
\item \textbf{Mean cumulative regret:} $R_t=\sum_{j=1}^t\bigl(\pi^\star - p_j\,q(p_j;v,\psi)\bigr)$, with $p_j$ the price posted at time $j$. Linear growth indicates failure to identify the optimum; sub-linear growth indicates learning.
\item \textbf{Immediate regret:} the per-round shortfall $\pi^\star - p_t\,q(p_t;v,\psi)$, smoothed with a moving average over 100 rounds. A decline toward zero indicates that the algorithm posts the optimal price in a growing share of rounds.
\end{itemize}
For Full, we additionally report the trajectory of $\hat S$ across outer iterations (Online Appendix~\ref{app:shat}).

\paragraph{Belief generator.}
In the simulations the belief vector $\gamma_t$ of~\eqref{eq:gamma_def} is drawn after the true segment $z_t$, from a separate random stream, so the buyer stream is the same as in the other settings. A confidence level $\lambda_t\sim\mathrm{Uniform}[0,1)$ is drawn independently of $z_t$; the classifier's guess is $c_t=z_t$ with probability $\lambda_t$ and otherwise $c_t\sim\mathrm{Categorical}(\psi)$; and
\begin{equation}\label{eq:gamma_gen}
\gamma_t=(1-\lambda_t)\,\psi+\lambda_t\,e_{c_t}.
\end{equation}
The case $\lambda_t=0$ gives $\gamma_t=\psi$, the unobserved limit, and $\lambda_t=1$ gives $\gamma_t=e_{z_t}$, the observed limit.

\medskip
\noindent\textbf{Claim.} The generator is calibrated, $\mathbb{P}(z_t=s\mid\gamma_t)=\gamma_{t,s}$, so~\eqref{eq:calibration} and~\eqref{eq:psi_mean} hold.

\medskip
\noindent\textit{Proof.} $\mathbb{P}(z_t=s,c_t=j\mid\lambda_t)=\psi_s\bigl[\lambda_t\mathbbm{1}(s=j)+(1-\lambda_t)\psi_j\bigr]$, whose sum over $s$ is $\psi_j$. Hence $\mathbb{P}(z_t=s\mid\lambda_t,c_t=j)=\lambda_t\mathbbm{1}(s=j)+(1-\lambda_t)\psi_s=\gamma_{t,s}$, which depends on $(\lambda_t,c_t)$ only through $\gamma_t$; the tower property gives the claim. \hfill$\square$

\subsection{Profit}
\label{sec:results_profit}

\begin{figure*}[t]
\centering
\includegraphics[width=\linewidth]{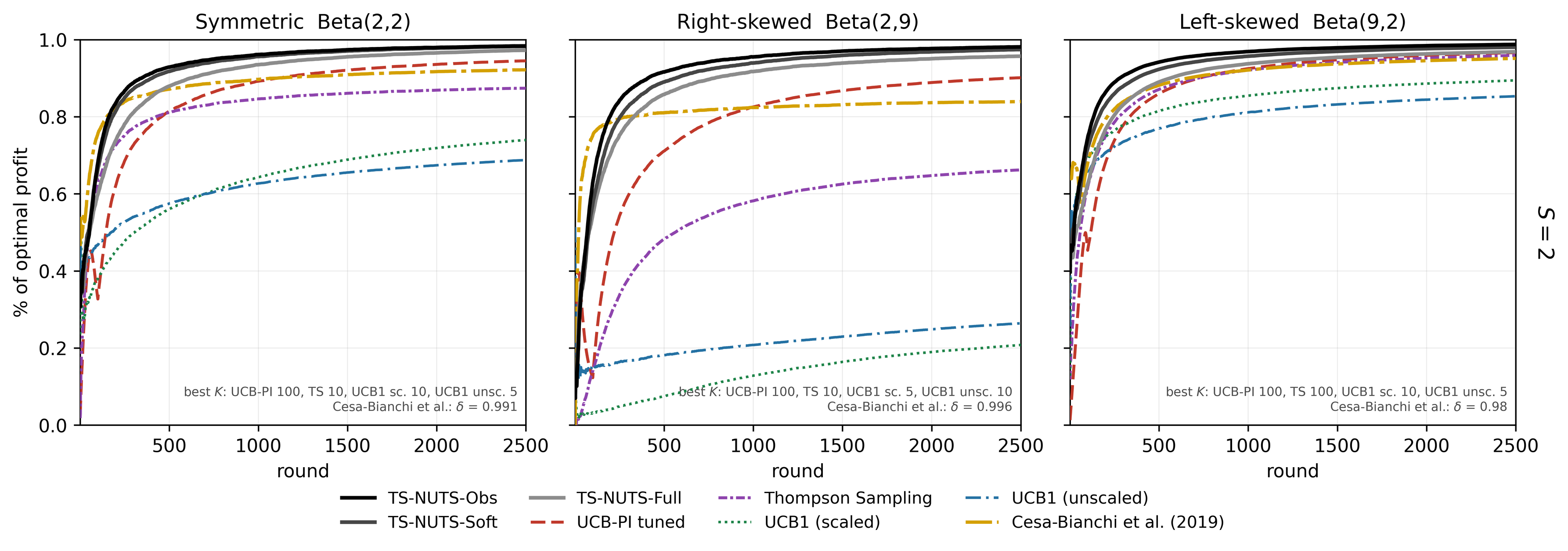}
\caption{Mean profit as a fraction of the optimal $\pi^\star$ with two segments, for TS-NUTS-Obs, TS-NUTS-Soft, and TS-NUTS-Full and the five benchmarks. Columns are the three valuation shapes. Each benchmark is shown at the arm count $K$, and Cesa-Bianchi et al. at the $\delta$, with the highest end-of-horizon mean profit in that environment; the chosen values are given in each panel. Our three algorithms are shown in shades of black (Obs darkest, Full lightest).}
\label{fig:profit_S2}
\end{figure*}

Figure~\ref{fig:profit_S2} and Table~\ref{tab:profit_S2} report the mean profit with two segments, each benchmark at the arm count, and Cesa-Bianchi et al. at the $\delta$ that gives it the highest mean profit in that environment. The full results, for every segment count, every arm count, and every $\delta$, are in Online Appendix Table~\ref{tab:all_profit}, and Figure~\ref{fig:profit_allS} repeats Figure~\ref{fig:profit_S2} for every segment count.

\paragraph{Our three algorithms.} With one segment the three fit the same model on the same buyers and earn $98.4$ to $98.7\%$ of the optimal profit; their small differences there are noise from posterior sampling.
With two or three segments Obs earns $97.9$ to $98.8\%$, Soft $96.8$ to $98.2\%$, and Full $93.9$ to $97.2\%$, and the ranking follows the information. All three are also reliable: the $5$th percentile of profit across replications is at least $93\%$ for Obs and Soft and at least $87\%$ for Full in every environment.

\begin{figure*}[t]
\centering
\includegraphics[width=\linewidth]{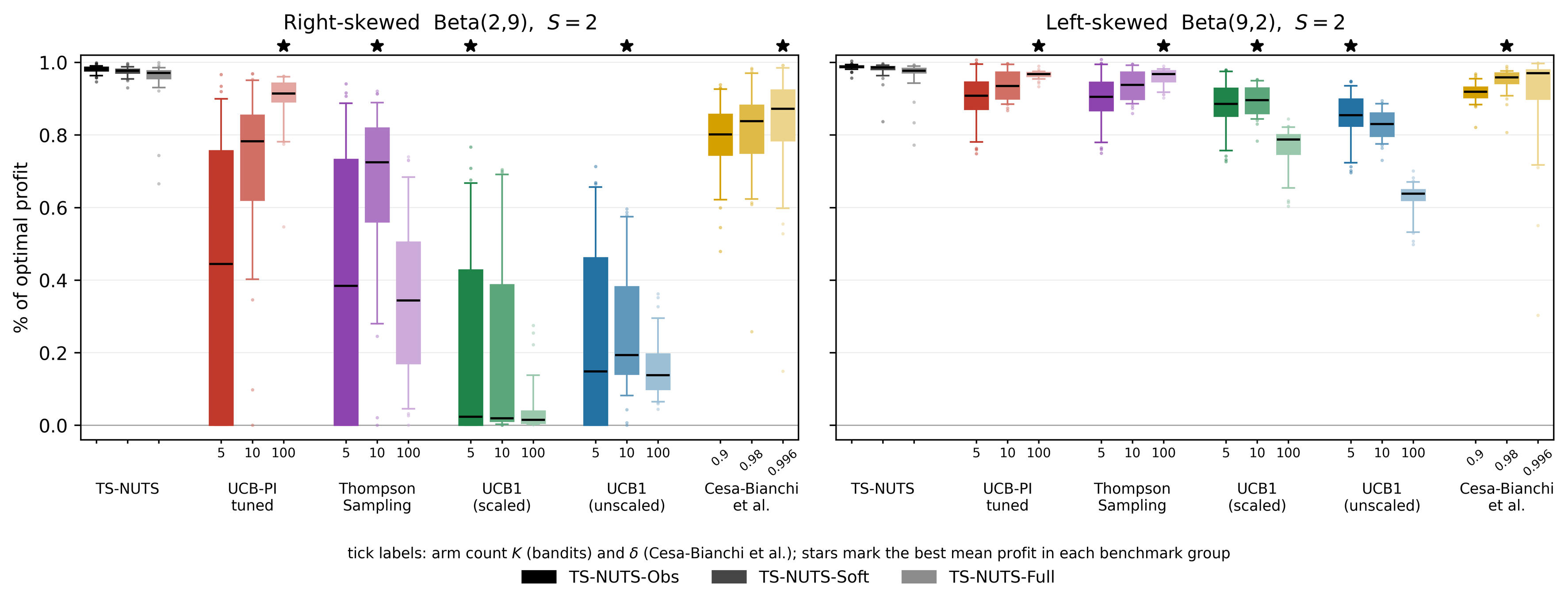}
\caption{Distribution of end-of-horizon profit, as a fraction of $\pi^\star$, across the $50$ replications, in two environments with two segments: right-skewed (left panel) and left-skewed (right panel). Each panel shows TS-NUTS-Obs, -Soft, and -Full, each bandit benchmark at $K\in\{5,10,100\}$, and Cesa-Bianchi et al. at $\delta\in\{0.9,0.98,0.996\}$; a star marks the setting with the highest mean profit in each group. Boxes span the interquartile range with the median marked; whiskers span the $5$th to $95$th percentiles, and points are replications outside them.}
\label{fig:profit_box_two}
\end{figure*}

\paragraph{Against the benchmarks.} With two or three segments each of our algorithms earns more than every benchmark in every environment, even though UCB-PI tuned always observes the segment labels; the narrowest margin is about $0.2$ points, for Full under left-skewed demand with two segments. With one segment Cesa-Bianchi et al., whose binary search finds a single valuation within a few rounds, comes within about a point of ours under symmetric demand, and under left-skewed demand it is ahead by $0.3$ points. That lead rests on tuning its confidence input $\delta$. The value their theory prescribes, $\delta=T^{-2}$, makes the search outlast our horizon and earns $60\%$ there, and profit falls to $95\%$ at $\delta=0.9$ and $90\%$ at $\delta=0.8$; the best value, $\delta=0.998$, was chosen after the fact from $24$ values. A seller cannot know before pricing which $\delta$ will work, and the best value differs across environments, from $0.98$ to $0.998$. With one $\delta$ used in every environment, $0.992$, the value with the highest average profit over the nine, Cesa-Bianchi et al.\ earns $98.7\%$ here, level with ours. Our algorithms have no such parameter and run with the same settings in every environment. The margin depends on the valuation shape. Right-skewed demand puts the optimal price low, where profit differs little between nearby prices, and the benchmarks struggle most: the UCB1 variants reach at most $26\%$, Thompson Sampling at most $66\%$, Cesa-Bianchi et al. $81$ to $89\%$, and UCB-PI tuned $82$ to $91\%$, still $6$ to $16$ points below each of ours. Under symmetric demand the best benchmark with two or three segments is UCB-PI tuned with a hundred arms, and our algorithms lead it by $3$ to $4$ points with two segments and $6$ to $9$ with three. Left-skewed demand puts the optimal price high and is the easy case: with two or three segments the best benchmark, UCB-PI tuned or Thompson Sampling with a hundred arms, reaches $94.9$ to $96.6\%$, and our algorithms lead it by $0.2$ to $3.7$ points. Profit saturates here, and the regret comparison in Online Appendix~\ref{app:regret} separates the methods more clearly. The benchmarks also depend on their tuning. UCB-PI tuned does best with a hundred arms in every environment, but for the others the best setting depends on the shape: five or ten arms for the UCB1 variants, ten or a hundred for Thompson Sampling, and a very short search ($\delta$ between $0.98$ and $0.998$) for Cesa-Bianchi et al. Figure~\ref{fig:profit_box_two} shows this in two environments with two segments, chosen because the best settings differ between them. Thompson Sampling does best with ten arms under right-skewed demand, at $66\%$ against $35\%$ with a hundred, and with a hundred arms under left-skewed demand; Cesa-Bianchi et al. does best with $\delta=0.996$ in the first and $\delta=0.98$ in the second, and each value costs $3$ to $4$ points in the other environment. The figure also shows the spread across replications: under right-skewed demand several benchmarks have runs that earn almost nothing, while the boxes of our three algorithms stay close to the optimum in both. Our algorithms post sampled valuations on the fine price grid and need no such choice.

\paragraph{Early rounds.} With two segments the curves also differ in how fast they rise. Cesa-Bianchi et al. earns the most in the first hundred rounds, because its short search settles on a price almost at once, and under left-skewed demand UCB1 (scaled) is briefly ahead as well. Obs overtakes them by round $200$, Soft by round $300$, and Full by round $500$, and all three stay ahead to the end. None of the policies plans its exploration around the horizon: ours, the UCB1 variants, UCB-PI tuned, and Thompson Sampling never use $T$, and Cesa-Bianchi et al. uses it only to set its block lengths. A policy that knew $T$ could explore more at the start and exploit more at the end, so the ranking at a much shorter horizon can differ from the one at $T=2{,}500$.

\begin{table}[t]
\centering
\caption{End-of-horizon mean profit (\% of optimal) with two segments. Each benchmark at its best arm count $K$ and Cesa-Bianchi et al. at its best $\delta$, given in brackets. Best value in each column in bold.}
\label{tab:profit_S2}
\footnotesize
\setlength{\tabcolsep}{4pt}
\begin{tabular}{lrrr}
\toprule
Method & Symmetric & Right-skewed & Left-skewed \\
\midrule
TS-NUTS-Obs & \textbf{98.4} & \textbf{98.1} & \textbf{98.8} \\
TS-NUTS-Soft & 98.2 & 97.4 & 98.0 \\
TS-NUTS-Full & 97.2 & 95.7 & 96.9 \\
\midrule
UCB-PI tuned & 94.5 ($K{=}100$) & 90.1 ($K{=}100$) & 96.6 ($K{=}100$) \\
Thompson Sampling & 87.4 ($K{=}10$) & 66.2 ($K{=}10$) & 95.9 ($K{=}100$) \\
UCB1 (scaled) & 74.0 ($K{=}10$) & 20.8 ($K{=}5$) & 89.4 ($K{=}10$) \\
UCB1 (unscaled) & 68.7 ($K{=}5$) & 26.4 ($K{=}10$) & 85.3 ($K{=}5$) \\
Cesa-Bianchi et al. & 92.2 ($\delta{=}0.991$) & 83.9 ($\delta{=}0.996$) & 95.1 ($\delta{=}0.98$) \\
\bottomrule
\end{tabular}
\end{table}

\subsection{Immediate regret}
\label{sec:results_imm_regret}

\begin{figure*}[t]
\centering
\includegraphics[width=\linewidth]{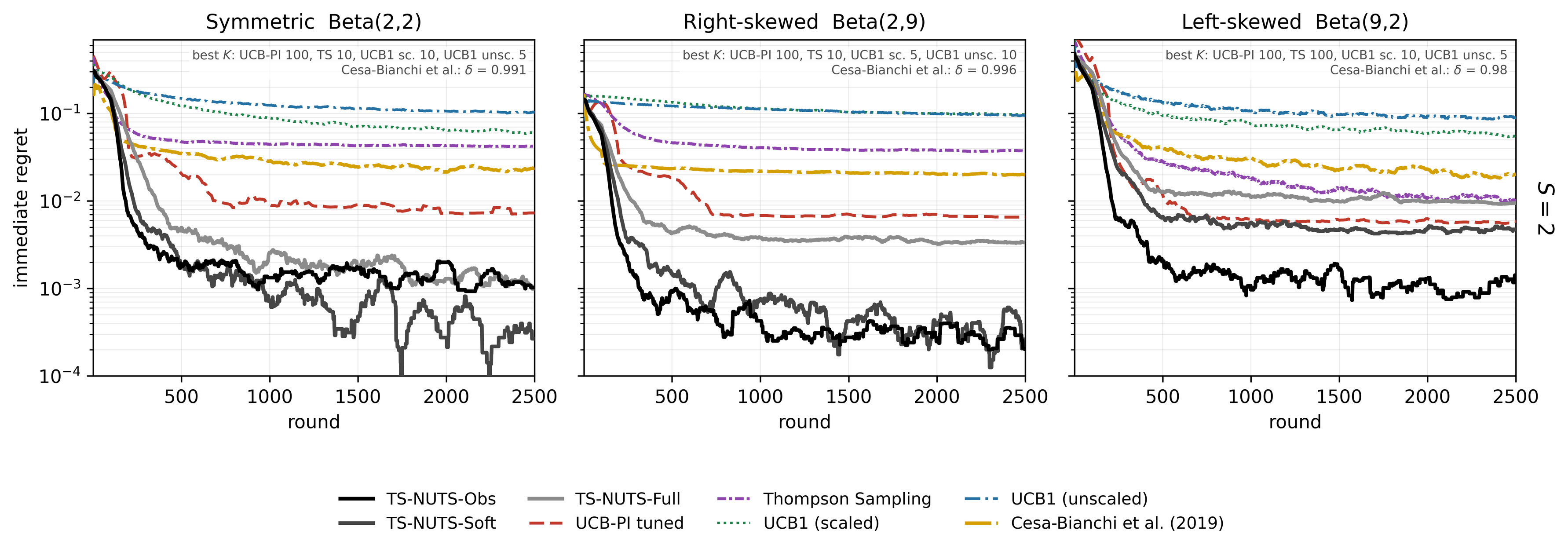}
\caption{Immediate regret, the per-round shortfall $\pi^\star - p_t\,q(p_t;v,\psi)$, with two segments, averaged over the replications, smoothed with a moving average of window $100$, and shown on a logarithmic vertical axis. Columns are the three valuation shapes. Each benchmark is shown at the arm count $K$, and Cesa-Bianchi et al. at the $\delta$, of Figure~\ref{fig:profit_S2}; the chosen values are given in each panel. Our three algorithms are shown in shades of black (Obs darkest, Full lightest).}
\label{fig:imm_regret_S2}
\end{figure*}

Figure~\ref{fig:imm_regret_S2} plots the per-round shortfall with two segments, the slope of cumulative regret (Online Appendix~\ref{app:regret}), with each benchmark at the arm count, and Cesa-Bianchi et al.\ at the $\delta$ resulting in the highest profit; Online Appendix Figure~\ref{fig:all_imm_regret} gives every segment count.

Obs and Soft cut their immediate regret from about $0.3$ to the order of $10^{-3}$ or below within a few hundred rounds. Over the last $500$ rounds it averages at most $0.003$ for Obs and $0.005$ for Soft, against $0.005$ to $0.016$ for the best benchmark, UCB-PI tuned with a hundred arms in every environment. Against it, the immediate regret of Obs is $68$ to $98\%$ lower, and that of Soft $54$ to $96\%$ lower, except under left-skewed demand with two segments, where it is $18\%$ lower. Full, which sees only purchases, levels off $52$ to $97\%$ below Cesa-Bianchi et al., the benchmark with the same information, though under left-skewed demand with two or three segments it ends above UCB-PI tuned, which sees the labels. The immediate regret of our algorithms is not exactly zero, since posterior sampling never stops exploring entirely, but it is small enough that the cumulative regret grows only slowly. The benchmarks fall at first and then decline only slowly, staying above Obs and Soft to the end of the horizon, which is why their cumulative regret grows faster. With one segment UCB-PI tuned with a hundred arms settles after its warm-up on the grid price just below the valuation, in every replication, and its level of about $0.005$ is then the loss from its arm grid alone.

\subsection{Posted prices}
\label{sec:results_prices}

\begin{figure*}[t]
\centering
\includegraphics[width=\linewidth]{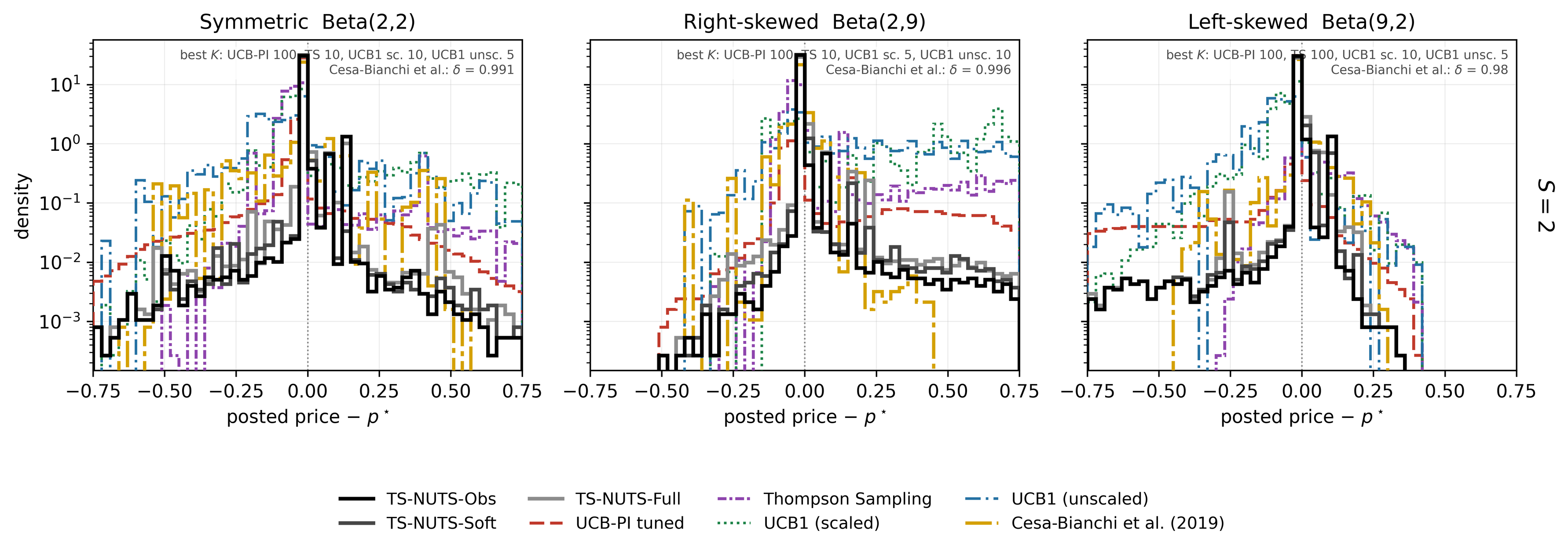}
\caption{Distribution of posted prices relative to the optimal price $p^\star$ with two segments, on a logarithmic density axis. For each replication the posted prices are centred on that replication's own $p^\star$ and pooled over all rounds and replications; the dotted line at $x=0$ is the optimum. Columns are the three valuation shapes. Each benchmark is shown at the arm count $K$, and Cesa-Bianchi et al. at the $\delta$, of Figure~\ref{fig:profit_S2}; the chosen values are given in each panel. Our three algorithms are shown in shades of black (Obs darkest, Full lightest).}
\label{fig:prices_S2}
\end{figure*}

Figure~\ref{fig:prices_S2} shows where the posted prices fall relative to the optimal price $p^\star$, pooled over rounds and replications, with two segments and each benchmark at the arm count, and Cesa-Bianchi et al.\ at the $\delta$ maximizing profit; Online Appendix Figure~\ref{fig:all_prices} gives every segment count. A price above $p^\star$ loses the whole segment whose valuation is $p^\star$, while a price just below it loses little, so we count a round as on target when the posted price lies in $[p^\star-0.01,\,p^\star]$.

By this measure Obs, Soft, and Full are on target in $91$ to $98\%$, $88$ to $98\%$, and $79$ to $98\%$ of rounds, and they price above $p^\star$ in at most $8\%$, $11\%$, and $18\%$ of rounds. UCB-PI tuned with a hundred arms, which sees the labels as Obs does, is on target in $96\%$ of rounds with one segment, where it settles on the grid price just below $p^\star$, but in only $54$ to $86\%$ with two or three. Cesa-Bianchi et al., which sees only purchases as Full does, is on target in $31$ to $74\%$.

The benchmarks spread on both sides of $p^\star$. The UCB1 variants are also biased, in a direction that flips with the shape: they post above $p^\star$ in $69$ to $82\%$ of rounds under right-skewed demand, where the optimum is low, and more than $0.01$ below it in $81$ to $96\%$ under left skew, where it is high. With two or three segments UCB-PI tuned keeps a tight core at $p^\star$ but prices more than $0.01$ too low in $12$ to $36\%$ of rounds, and in $2$ to $13$ of the $50$ replications all of its last $500$ prices lie more than $0.01$ below $p^\star$. Cesa-Bianchi et al.\ prices more than $0.01$ too low in $22$ to $44\%$ of rounds, since its bandit phase posts the left end of each interval it has found, up to $T^{-1/2}=0.02$ below the valuation; with two or three segments it also prices above $p^\star$ in $14$ to $25\%$ of rounds.

\FloatBarrier

\subsection{The cost of knowing less}
\label{sec:cross_setting}

\begin{figure*}[t]
\centering
\includegraphics[width=\linewidth]{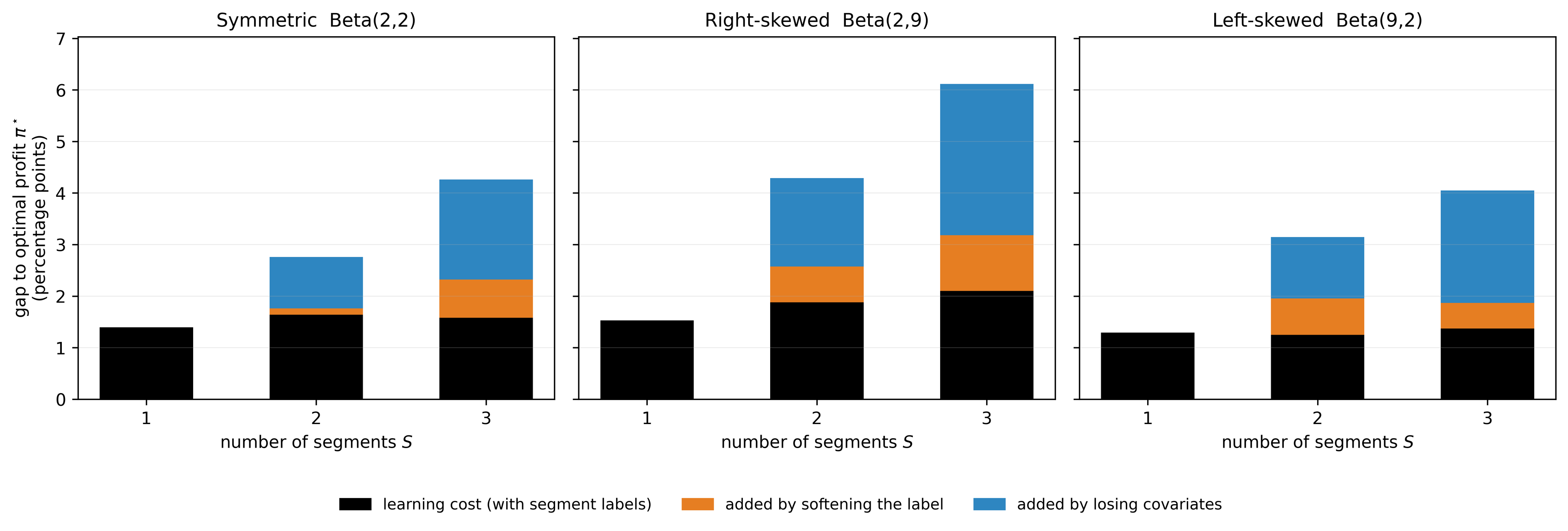}
\caption{The cost of knowing less. End-of-horizon gap between the mean profit of each algorithm and the optimal profit $\pi^\star$, in percentage points, split into the learning cost incurred even with segment labels, the increment added by replacing those labels with a classifier's beliefs, and the increment added by removing customer information altogether. With one segment the three coincide up to posterior-sampling noise, so only their common gap is shown.}
\label{fig:cross_setting_decomp}
\end{figure*}

Figure~\ref{fig:cross_setting_decomp} sets the three algorithms side by side: the top of each bar is the gap of Full, and the layers beneath it show how much of that gap remains with beliefs and with labels; the profit levels themselves are in Table~\ref{tab:profit_S2} and Online Appendix Table~\ref{tab:all_profit}. All three post one price on the same instances and buyers, so the gap to $\pi^\star$ measures only what is lost as the firm sees less of its customers.

With one segment the three coincide, within $1.3$ to $1.6$ points of $\pi^\star$: Obs and Soft are told there is a single segment, and Full, which must still learn the number of segments, selects $\hat S=1$ in every replication from the first round (Online Appendix~\ref{app:shat}). With two or three segments the ordering is monotone. A learning cost of $1.2$ to $2.1$ points remains even with segment labels, the price of discovering the demand curve. Replacing the labels with classifier beliefs adds only $0.2$ to $1.1$ points, and removing customer information altogether adds a further $1.0$ to $2.9$, so that even with no customer signal the firm stays within $6.1$ points of $\pi^\star$.

The same ordering holds for speed and reliability with two or three segments (Table~\ref{tab:cross_setting_costs}): the mean profit curve reaches $95\%$ of its final value after about $550$ to $570$ rounds with labels, $670$ to $720$ with beliefs, and $830$ to $1{,}040$ with no covariates, and the $5$--$95$ percentile band of final profit stays within $4.4$ points with labels or beliefs and widens to $6$ to $9.5$ points with no covariates. With one segment the three coincide here too. Less information therefore costs mostly time: a firm that sees nothing about its customers ends within a few points of the others, but takes longer to get there.

\begin{table}[!tb]
\centering
\caption{Three dimensions of the cost of knowing less, averaged over the three valuation shapes: the gap to $\pi^\star$ in percentage points (pp), the rounds needed to reach $95\%$ of its own end-of-horizon profit, and the width of the $5$--$95$ percentile band at the horizon, also in pp.}
\label{tab:cross_setting_costs}
\footnotesize
\setlength{\tabcolsep}{3pt}
\begin{tabular}{lrrrrrrrrr}
\toprule
 & \multicolumn{3}{c}{gap to $\pi^\star$ (pp)} & \multicolumn{3}{c}{rounds to $95\%$} & \multicolumn{3}{c}{$5$--$95$ band (pp)} \\
\cmidrule(lr){2-4}\cmidrule(lr){5-7}\cmidrule(lr){8-10}
$S$ & Obs & Soft & Full & Obs & Soft & Full & Obs & Soft & Full \\
\midrule
1 & 1.4 & 1.4 & 1.4 & 515 & 531 & 524 & 0.9 & 1.0 & 0.9 \\
2 & 1.6 & 2.1 & 3.4 & 554 & 666 & 825 & 2.8 & 3.4 & 6.0 \\
3 & 1.7 & 2.5 & 4.8 & 568 & 720 & 1{,}038 & 3.5 & 4.4 & 9.5 \\
\bottomrule
\end{tabular}
\end{table}
\FloatBarrier

\subsection{Summary}
\label{sec:results_summary}

Four points stand out. First, Obs and Soft reach at least $96.8\%$ of the optimal profit in all nine environments, and with two or three segments they earn more, and have lower cumulative regret, than every benchmark; with one segment only and left-skewed demand, Cesa-Bianchi et al., at a $\delta$ chosen after the fact, does better. Our algorithms need no arm grid or tuning input, whereas every benchmark depends on the valuation shape and on its arm count or $\delta$.

Second, the benchmarks fall short for two reasons. They depend on a setting chosen in advance, a price grid for the UCB methods and Thompson Sampling and the confidence input $\delta$ for Cesa-Bianchi et al., and the best setting changes with the environment (Section~\ref{sec:results_profit}). Thompson Sampling also learns each price separately, so it concentrates slowly. Our posterior is over a whole demand curve: a purchase at one price informs every other price, and exploration, which never stops, becomes rarer as the posterior concentrates.

Third, less information costs little: with classifier beliefs the method stays within about a point of Obs, and even with no covariates Full stays within about four points and, with two or three segments, earns more than every benchmark, including UCB-PI tuned, which observes the labels. When it errs, it merges faint segments rather than adding spurious ones.

Fourth, under left-skewed demand profit saturates and understates the differences between methods, while regret (Online Appendix~\ref{app:regret}) still separates Obs and Soft from every benchmark with two or three segments.

\section{Conclusion}
\label{sec:conclusion}

This paper asked how a firm should price when it does not know demand and knows only part of what it would like to know about its customers. The answer we develop is a single Bayesian framework rather than three separate methods. Demand comes from latent segments with distinct willingness to pay, the firm carries a posterior over that demand curve, and it prices by sampling from the posterior. Each draw is a coherent demand curve rather than a set of unconnected arms, one purchase informs beliefs about every price at once, and exploration concentrates where the curve is still in doubt. Only the likelihood and which parameters must be learned change as the firm's information changes, which is what allows the same machinery to run when segment labels are observed, when a classifier returns a belief over segments, and when nothing about the customer is seen at all.

The experiments test this across nine demand environments. With observed labels, TS-NUTS-Obs earns the highest profit and the lowest cumulative regret against all benchmarks in every environment but one, a single-segment market in which Cesa-Bianchi et al., at a $\delta$ chosen after the fact, is ahead by $0.3$ points. With classifier beliefs, observed after each purchase decision and used only for learning, TS-NUTS-Soft posts one price like the others and stays within about a point of TS-NUTS-Obs, with the lowest regret alongside it. With no covariates and two or three segments, TS-NUTS-Full still earns more profit and less regret than every benchmark while inferring the number of segments, their weights, and their valuations from purchase data alone; only under left-skewed demand with two segments does UCB-PI tuned, which sees the labels, come level with it.

Setting the three side by side gives the result we find most useful for a manager. Measured against the same optimal fixed price, the shortfall separates into three parts: a learning cost of one to two points that no amount of customer information removes, an increment of $0.2$ to $1.1$ points for replacing clean labels with a noisy classifier, and a further $1$ to $3$ points for losing customer information altogether. Even with no customer signal the firm stays within $6.1$ points of the best single price; what it loses most is time, as learning the segment structure from purchases alone takes longer.

Several directions follow naturally. Varying classifier accuracy would strengthen the qualitative claim that a soft label suffices, identifying how accurate a classifier must be, and how heterogeneous the market must be, before it is worth building. Comparing information criteria would show whether the underestimation at three segments is a property of complexity penalization in general or of the corrected criterion in particular. A misspecification study, fitting the segment model to smooth or heavy-tailed demand, would test whether the structure degrades gracefully when the world is not a step function.

\section*{Declaration of competing interest}
The authors declare that they have no known competing financial interests or personal relationships that could have appeared to influence the work reported in this paper.

\section*{Data availability}
Data will be made available on request.

\section*{Declaration of generative AI}
During the preparation of this work the authors used Claude (Anthropic) to improve the language and readability of the manuscript and to check its internal consistency. After using this tool, the authors reviewed and edited the content as needed and take full responsibility for the content of the published article.

\FloatBarrier
{\small\theendnotes}

\renewcommand{\bibname}{References}
\bibliographystyle{apalike-ejor}
{\small\bibliography{references}}

\clearpage
\appendix
\begin{center}{\Large\bfseries Online Appendix}\end{center}
\addcontentsline{toc}{section}{Online Appendix}
\renewcommand{\thesection}{\Alph{section}}
\counterwithin{equation}{section}
\counterwithin{figure}{section}
\counterwithin{table}{section}
\counterwithin{algorithm}{section}
\counterwithin{lemma}{section}
\counterwithin{proposition}{section}
\counterwithin{corollary}{section}
\counterwithin{theorem}{section}
\counterwithin{definition}{section}
\counterwithin{assumption}{section}
\counterwithin{remark}{section}
\section{Gradients}
\label{app:gradients}

This appendix gives the derivations behind Sections~\ref{sec:model} to~\ref{sec:MAP}, \ref{sec:soft}, and~\ref{sec:extension}: the gradients that L-BFGS and NUTS use, the Jacobians and log-priors they rest on, and the full statements of TS-NUTS-Soft and TS-NUTS-Full.

\subsection{Observed membership}
\label{app:grad_obs}

\paragraph{Log-likelihood.}
The gradients follow a chain rule that recurs throughout. Differentiating a single term of~\eqref{eq:log_likelihood_obs} in its sigmoid argument gives the residual
\begin{align}
\frac{\partial \ell}{\partial \sigma_{t,z_t}}
&= \frac{\partial}{\partial \sigma_{t,z_t}}\Bigl[\,y_t\log \sigma_{t,z_t} + (1-y_t)\log(1-\sigma_{t,z_t})\,\Bigr] \nonumber\\
&= \frac{y_t}{\sigma_{t,z_t}} - \frac{1-y_t}{1-\sigma_{t,z_t}}
= \frac{y_t - \sigma_{t,z_t}}{\sigma_{t,z_t}(1-\sigma_{t,z_t})}.
\label{eq:dl_dsigma_obs}
\end{align}
We also use the sigmoid identity
\begin{equation}\label{eq:sigmoid_deriv}
\sigma'(x)=\sigma(x)\bigl(1-\sigma(x)\bigr).
\end{equation}
Only customers in segment $s$ depend on $v_s$, and by~\eqref{eq:sigmoid_deriv},
\begin{equation}\label{eq:dsts_dvs_obs}
\frac{\partial \sigma_{t,s}}{\partial v_s} = \sigma'\!\left(\frac{v_s-p_t}{\tau}\right)\frac{1}{\tau} = \frac{1}{\tau}\,\sigma_{t,s}(1-\sigma_{t,s}).
\end{equation}
Combining~\eqref{eq:dl_dsigma_obs} and~\eqref{eq:dsts_dvs_obs}, the factors $\sigma_{t,s}(1-\sigma_{t,s})$ cancel and leave a sum of raw residuals,
\begin{align}
\frac{\partial \ell}{\partial v_s}
&= \sum_{t:\,z_t=s}\frac{y_t-\sigma_{t,s}}{\sigma_{t,s}(1-\sigma_{t,s})}\cdot\frac{1}{\tau}\,\sigma_{t,s}(1-\sigma_{t,s}) \nonumber\\
&= \frac{1}{\tau}\sum_{t:\,z_t=s}\bigl(y_t-\sigma_{t,s}\bigr),\qquad s=1,\dots,S.\label{eq:gradient_vs_obs}
\end{align}
This compactness, a difference between observed and fitted purchases, is the analytical advantage of observed membership over the mixture forms of Appendices~\ref{app:grad_soft} and~\ref{app:grad_full}. It is exactly the score of a logistic regression in the valuations: a sum of observed-minus-fitted purchases, scaled by $\tfrac{1}{\tau}$. Under unobserved membership the per-segment $\sigma_{t,s}$ is replaced by the population mixture, and this clean residual structure is lost.

For the scale, the argument $\tfrac{v_s-p_t}{\tau}$ has $\tau$-derivative $-\tfrac{v_s-p_t}{\tau^2}$, so
\begin{equation}\label{eq:dsts_dtau_obs}
\begin{aligned}
\frac{\partial \sigma_{t,s}}{\partial \tau}
&= \sigma'\!\left(\frac{v_s-p_t}{\tau}\right)\left(-\frac{v_s-p_t}{\tau^2}\right)\\
&= -\frac{v_s-p_t}{\tau^2}\,\sigma_{t,s}(1-\sigma_{t,s}).
\end{aligned}
\end{equation}
Applying~\eqref{eq:dl_dsigma_obs} and~\eqref{eq:dsts_dtau_obs} and using the same cancellation,
\begin{align}
\frac{\partial \ell}{\partial \tau}
&= \sum_{t=1}^T\frac{y_t-\sigma_{t,z_t}}{\sigma_{t,z_t}(1-\sigma_{t,z_t})}\cdot\left(-\frac{v_{z_t}-p_t}{\tau^2}\right)\sigma_{t,z_t}(1-\sigma_{t,z_t})\nonumber\\
&= -\frac{1}{\tau^2}\sum_{t=1}^T\bigl(y_t-\sigma_{t,z_t}\bigr)\bigl(v_{z_t}-p_t\bigr).\label{eq:gradient_tau_obs}
\end{align}

\paragraph{Reparameterization.}
From~\eqref{eq:u_to_v} and the sigmoid identity~\eqref{eq:sigmoid_deriv},
\begin{equation}\label{eq:dv_du}
\frac{\partial v_s}{\partial u_s} = \sigma(u_s)\bigl(1-\sigma(u_s)\bigr),\qquad \frac{\partial v_s}{\partial u_j}=0\ \ (j\ne s).
\end{equation}
From~\eqref{eq:a_to_u} and the softplus identity $\tfrac{d}{dx}\log(1+e^{x})=\sigma(x)$,
\begin{equation}\label{eq:du_da}
\frac{\partial u_s}{\partial a_k}=
\begin{cases}
1 & k=1,\\
\sigma(a_k) & 2\le k\le s,\\
0 & k>s.
\end{cases}
\end{equation}
By the chain rule $\tfrac{\partial\ell}{\partial a_k}=\sum_s \tfrac{\partial\ell}{\partial v_s}\,\tfrac{\partial v_s}{\partial u_s}\,\tfrac{\partial u_s}{\partial a_k}$. Writing
\begin{equation}\label{eq:h_s}
h_s := \frac{\partial\ell}{\partial u_s} = \frac{\partial\ell}{\partial v_s}\,\sigma(u_s)\bigl(1-\sigma(u_s)\bigr),
\end{equation}
and substituting~\eqref{eq:du_da},
\begin{align}
\frac{\partial\ell}{\partial a_1} &= \sum_{s=1}^S h_s,\label{eq:grad_a1_ll}\\
\frac{\partial\ell}{\partial a_k} &= \sigma(a_k)\sum_{s=k}^S h_s,\qquad k=2,\dots,S.\label{eq:grad_ak_ll}
\end{align}
For the scale, $\tfrac{\partial\tau}{\partial\beta}=e^{\beta}=\tau$ by~\eqref{eq:beta_to_tau}, so by the chain rule
\begin{equation}\label{eq:grad_beta_ll}
\frac{\partial\ell}{\partial\beta} = \tau\,\frac{\partial\ell}{\partial\tau}.
\end{equation}

\paragraph{Jacobian.}
From~\eqref{eq:du_da} the matrix $\partial u/\partial a$ is lower triangular with diagonal $(1,\sigma(a_2),\dots,\sigma(a_S))$, so
\begin{equation}\label{eq:jac_a_to_u}
\left|\det\frac{\partial u}{\partial a}\right| = \prod_{s=2}^S\sigma(a_s).
\end{equation}
From~\eqref{eq:dv_du} the matrix $\partial v/\partial u$ is diagonal, so
\begin{equation}\label{eq:jac_u_to_v}
\left|\det\frac{\partial v}{\partial u}\right| = \prod_{s=1}^S\sigma(u_s)\bigl(1-\sigma(u_s)\bigr).
\end{equation}
Taking logarithms of the product of the two factors,
\begin{equation}\label{eq:log_full_jacobian}
\begin{aligned}
\log\left|\det\frac{\partial v}{\partial a}\right|
&= \sum_{s=1}^S\log\sigma(u_s)\\
&\quad + \sum_{s=1}^S\log\bigl(1-\sigma(u_s)\bigr) + \sum_{s=2}^S\log\sigma(a_s).
\end{aligned}
\end{equation}

\paragraph{Log-prior.}
Taking logarithms of~\eqref{eq:induced_prior} and combining the prior on $v$~\eqref{eq:prior_v}, the prior on $\beta$~\eqref{eq:beta_prior}, and the Jacobian~\eqref{eq:log_full_jacobian},
\begin{align}
\log\pi_\Theta(a,\beta)
&= \underbrace{\log S!}_{\text{from }\pi(v)}
 + \underbrace{\Bigl(-\tfrac12\log(2\pi\sigma_0^2) - \tfrac{(\beta-\mu_0)^2}{2\sigma_0^2}\Bigr)}_{\text{from }\pi(\beta)} \nonumber\\
&\quad + \underbrace{\begin{aligned}[t]
   &\sum_{s=1}^S\log\sigma(u_s)\\
   &+ \sum_{s=1}^S\log\bigl(1-\sigma(u_s)\bigr)\\
   &+ \sum_{s=2}^S\log\sigma(a_s)
   \end{aligned}}_{\text{from the Jacobian}}.
\label{eq:log_induced_prior_full}
\end{align}
The terms $\log S!$ and $-\tfrac12\log(2\pi\sigma_0^2)$ do not depend on $(a,\beta)$ and are absorbed into an additive constant, leaving
\begin{equation}\label{eq:log_induced_prior}
\begin{aligned}
\log\pi_\Theta(a,\beta)
&= -\frac{(\beta-\mu_0)^2}{2\sigma_0^2} + \sum_{s=1}^S\log\sigma(u_s)\\
&\quad + \sum_{s=1}^S\log\bigl(1-\sigma(u_s)\bigr) + \sum_{s=2}^S\log\sigma(a_s)\\
&\quad + \text{const}.
\end{aligned}
\end{equation}
which, added to the log-likelihood~\eqref{eq:log_likelihood_obs}, gives~\eqref{eq:log_posterior_obs}.

\paragraph{Log-posterior.}
Differentiating the log-sigmoid terms uses
\begin{equation}\label{eq:log_sigmoid_sum_deriv}
\begin{gathered}
\frac{d}{du}\log\sigma(u) = 1-\sigma(u),\\[3pt]
\frac{d}{du}\log\bigl(1-\sigma(u)\bigr) = -\sigma(u),\\[3pt]
\text{so their sum is } 1-2\sigma(u).
\end{gathered}
\end{equation}
With respect to $u$, adding the prior contribution from~\eqref{eq:log_sigmoid_sum_deriv} to the likelihood contribution $h_s$ of~\eqref{eq:h_s},
\begin{equation}\label{eq:h_tilde}
\frac{\partial\mathcal{L}_{\mathrm{MAP}}}{\partial u_s} = h_s + 1 - 2\sigma(u_s) =: \tilde h_s,\qquad s=1,\dots,S.
\end{equation}
With respect to $a$, using $\tfrac{\partial u_s}{\partial a_1}=1$ for all $s$, and $\tfrac{\partial u_s}{\partial a_k}=\sigma(a_k)$ for $s\ge k$ together with $\tfrac{d}{da_k}\log\sigma(a_k)=1-\sigma(a_k)$,
\begin{align}
\frac{\partial\mathcal{L}_{\mathrm{MAP}}}{\partial a_1} &= \sum_{s=1}^S \tilde h_s,\label{eq:dL_da1}\\
\frac{\partial\mathcal{L}_{\mathrm{MAP}}}{\partial a_k} &= \sigma(a_k)\sum_{s=k}^S \tilde h_s + 1 - \sigma(a_k),\qquad k=2,\dots,S.\label{eq:dL_dak}
\end{align}
With respect to $\beta$, using $\tfrac{\partial\tau}{\partial\beta}=\tau$ for the likelihood term and differentiating the prior term,
\begin{equation}\label{eq:dL_dbeta}
\frac{\partial\mathcal{L}_{\mathrm{MAP}}}{\partial\beta} = \tau\,\frac{\partial\ell}{\partial\tau} - \frac{\beta-\mu_0}{\sigma_0^2}.
\end{equation}

\subsection{Probabilistic membership}
\label{app:grad_soft}

\paragraph{Log-likelihood.}
Differentiating a term of~\eqref{eq:log_likelihood_soft} in $q_t$ gives
\begin{equation}\label{eq:dl_dqt_soft}
\frac{\partial\ell^{\mathrm{soft}}}{\partial q_t} = \frac{y_t-q_t}{q_t(1-q_t)}.
\end{equation}
Only the $s$-th term of~\eqref{eq:q_soft} depends on $v_s$, so by~\eqref{eq:sigmoid_deriv} $\partial q_t/\partial v_s=\gamma_{t,s}\,\sigma_{t,s}(1-\sigma_{t,s})/\tau$. Multiplying by~\eqref{eq:dl_dqt_soft} and defining the weight
\begin{equation}\label{eq:w_soft}
\omega_{t,s}:=\frac{\gamma_{t,s}\,\sigma_{t,s}\bigl(1-\sigma_{t,s}\bigr)}{q_t\,(1-q_t)},
\end{equation}
gives
\begin{equation}\label{eq:gradient_vs_soft}
\frac{\partial\ell^{\mathrm{soft}}}{\partial v_s}
=\frac{1}{\tau}\sum_{t=1}^{T} \omega_{t,s}\,\bigl(y_t-q_t\bigr),
\qquad s=1,\dots,S.
\end{equation}
By~\eqref{eq:dsts_dtau_obs}, $\partial\sigma_{t,s}/\partial\tau=-\sigma_{t,s}(1-\sigma_{t,s})(v_s-p_t)/\tau^2$, so $\partial q_t/\partial\tau=-\tfrac{1}{\tau^2}\sum_s\gamma_{t,s}\,\sigma_{t,s}(1-\sigma_{t,s})(v_s-p_t)$, and multiplying by~\eqref{eq:dl_dqt_soft} gives
\begin{equation}\label{eq:gradient_tau_soft}
\frac{\partial\ell^{\mathrm{soft}}}{\partial\tau}
=-\frac{1}{\tau^{2}}\sum_{t=1}^{T}\bigl(y_t-q_t\bigr)\sum_{s=1}^{S} \omega_{t,s}\,\bigl(v_s-p_t\bigr).
\end{equation}
Under observed membership the factors $\sigma_{t,s}(1-\sigma_{t,s})$ cancel and the gradient reduces to a sum of raw residuals~\eqref{eq:gradient_vs_obs}. Here they do not cancel, because the denominator involves the mixture $q_t$ rather than the component $\sigma_{t,s}$. Setting $\gamma_t=e_{z_t}$ gives $q_t=\sigma_{t,z_t}$ and $\omega_{t,s}=\mathbbm{1}(z_t=s)$, which recovers the observed-membership gradients exactly, as Proposition~\ref{prop:limits_soft} requires.

\paragraph{Log-posterior.}
By~\eqref{eq:grad_beta_ll}, $\partial\ell^{\mathrm{soft}}/\partial\beta=\tau\,\partial\ell^{\mathrm{soft}}/\partial\tau=-\tfrac{1}{\tau}\sum_{t}(y_t-q_t)\sum_{s}\omega_{t,s}(v_s-p_t)$. For the valuations, define, analogously to~\eqref{eq:h_s} and~\eqref{eq:h_tilde},
\begin{equation}\label{eq:h_s_soft}
\begin{gathered}
h_s^{\mathrm{soft}} := \frac{\partial\ell^{\mathrm{soft}}}{\partial u_s} = \frac{\partial\ell^{\mathrm{soft}}}{\partial v_s}\,\frac{\partial v_s}{\partial u_s},\\[3pt]
\tilde h_s^{\mathrm{soft}} := h_s^{\mathrm{soft}} + 1 - 2\sigma(u_s),
\end{gathered}
\end{equation}
with $\tfrac{\partial\ell^{\mathrm{soft}}}{\partial v_s}$ from~\eqref{eq:gradient_vs_soft} and $\tfrac{\partial v_s}{\partial u_s}$ from~\eqref{eq:dv_du}. Then
\begin{align}
\frac{\partial\mathcal{L}_{\mathrm{MAP}}^{\mathrm{soft}}}{\partial a_1} &= \sum_{s=1}^S \tilde h_s^{\mathrm{soft}},\label{eq:dL_da1_soft}\\
\frac{\partial\mathcal{L}_{\mathrm{MAP}}^{\mathrm{soft}}}{\partial a_k} &= \sigma(a_k)\sum_{s=k}^S \tilde h_s^{\mathrm{soft}} + 1 - \sigma(a_k),\qquad k=2,\dots,S,\label{eq:dL_dak_soft}\\
\frac{\partial\mathcal{L}_{\mathrm{MAP}}^{\mathrm{soft}}}{\partial\beta} &= \tau\,\frac{\partial\ell^{\mathrm{soft}}}{\partial\tau} - \frac{\beta-\mu_0}{\sigma_0^2}.\label{eq:dL_dbeta_soft}
\end{align}
These have the same form as the observed-membership gradients~\eqref{eq:dL_da1}--\eqref{eq:dL_dbeta}.

Algorithm~\ref{alg:ts_nuts_soft} states TS-NUTS-Soft in full.

\begin{algorithm*}[!htb]
\caption{TS-NUTS-Soft: Thompson Sampling with probabilistic segment membership}
\label{alg:ts_nuts_soft}
\begin{algorithmic}[1]
\Require initial design size $T_0$, outer rounds $n_{\mathrm{iter}}$, posterior sample size $M$, NUTS tuning iterations $T_{\mathrm{tune}}$, number of segments $S$, classifier producing $\gamma_t$
\State generate an initial design $\mathcal{D}_0=\{(p_t,y_t,\gamma_t)\}_{t=1}^{T_0}$ by posting $T_0$ prices drawn with Latin hypercube sampling over $\mathcal{P}$; set $\mathcal{D}\leftarrow\mathcal{D}_0$ and $\hat\psi$ to the mean of the recorded belief vectors, as in~\eqref{eq:psihat}
\For{$k=1,\dots,n_{\mathrm{iter}}$}
    \State obtain the MAP $\hat\theta^{(k)}$ by multi-start L-BFGS on the log-posterior, warm-started at $\hat\theta^{(k-1)}$
    \State draw $M$ posterior samples $\{(v^{(m)},\tau^{(m)})\}_{m=1}^M$ by NUTS initialized at $\hat\theta^{(k)}$
    \For{$m=1,\dots,M$}
        \State post $\hat p^{(m)}$ from~\eqref{eq:posting_soft} using the current $\hat\psi$
        \State observe the purchase $y$, then the belief vector $\gamma$ from the transaction record
        \State update $\mathcal{D}\leftarrow\mathcal{D}\cup\{(\hat p^{(m)},y,\gamma)\}$ and $\hat\psi$ by~\eqref{eq:psihat}
    \EndFor
\EndFor
\State \Return realized profit and regret trajectories
\end{algorithmic}
\end{algorithm*}

\subsection{Unobserved membership}
\label{app:grad_full}

\paragraph{Log-likelihood.}
The chain rule still applies, but the residual now involves the mixture $q_t$ rather than an individual sigmoid:
\begin{equation}\label{eq:dl_dqt_full}
\frac{\partial\ell}{\partial q_t} = \frac{y_t}{q_t} - \frac{1-y_t}{1-q_t} = \frac{y_t-q_t}{q_t(1-q_t)}.
\end{equation}
Since only the $s$-th term of~\eqref{eq:q_logistic_full} depends on $v_s$, by~\eqref{eq:sigmoid_deriv}
\begin{equation}\label{eq:dqt_dvs_full}
\frac{\partial q_t}{\partial v_s} = \psi_s\,\frac{1}{\tau}\,\sigma_{t,s}(1-\sigma_{t,s}),
\end{equation}
and multiplying by~\eqref{eq:dl_dqt_full} gives
\begin{equation}\label{eq:gradient_vs_full}
\frac{\partial\ell}{\partial v_s} = \sum_{t=1}^T \frac{y_t-q_t}{q_t(1-q_t)}\,\psi_s\,\frac{1}{\tau}\,\sigma_{t,s}(1-\sigma_{t,s}),\qquad s=1,\dots,S.
\end{equation}
The clean cancellation of the observed case~\eqref{eq:gradient_vs_obs} does not occur here, because the denominator $q_t(1-q_t)$ refers to the mixture purchase probability, not the segment-specific sigmoid. Using~\eqref{eq:dsts_dtau_obs},
\begin{equation}\label{eq:dqt_dtau_full}
\frac{\partial q_t}{\partial\tau} = -\frac{1}{\tau^2}\sum_{s=1}^S \psi_s(v_s-p_t)\,\sigma_{t,s}(1-\sigma_{t,s}),
\end{equation}
and multiplying by~\eqref{eq:dl_dqt_full} gives
\begin{equation}\label{eq:gradient_tau_full}
\frac{\partial\ell}{\partial\tau} = -\sum_{t=1}^T \frac{y_t-q_t}{q_t(1-q_t)}\,\frac{1}{\tau^2}\sum_{s=1}^S \psi_s(v_s-p_t)\,\sigma_{t,s}(1-\sigma_{t,s}).
\end{equation}
Since $q_t$ is linear in $\psi$ with $\tfrac{\partial q_t}{\partial\psi_s}=\sigma_{t,s}$,
\begin{equation}\label{eq:gradient_psi_full}
\frac{\partial\ell}{\partial\psi_s} = \sum_{t=1}^T \frac{y_t-q_t}{q_t(1-q_t)}\,\sigma_{t,s}.
\end{equation}

\paragraph{Softmax derivative.}
Let $\kappa:=\sum_{j=1}^S\exp(w_j)$, so $\psi_s=\tfrac{\exp(w_s)}{\kappa}$. Differentiating with respect to $w_j$ for $j=1,\dots,S-1$ (the case $j=S$ is excluded because $w_S=0$ is fixed) by the quotient rule,
\begin{equation}\label{eq:softmax_deriv_quotient}
\frac{\partial\psi_s}{\partial w_j} = \frac{\dfrac{\partial\exp(w_s)}{\partial w_j}\,\kappa - \exp(w_s)\,\dfrac{\partial \kappa}{\partial w_j}}{\kappa^2}.
\end{equation}
With the Kronecker delta $\delta_{sj}=\mathbbm{1}(s=j)$, the two derivatives in the numerator are $\tfrac{\partial\exp(w_s)}{\partial w_j}=\delta_{sj}\exp(w_s)$ and $\tfrac{\partial \kappa}{\partial w_j}=\exp(w_j)$. Substituting,
\begin{align*}
\frac{\partial\psi_s}{\partial w_j}
&= \frac{\delta_{sj}\exp(w_s)\,\kappa - \exp(w_s)\exp(w_j)}{\kappa^2}\\
&= \frac{\exp(w_s)}{\kappa}\left(\delta_{sj} - \frac{\exp(w_j)}{\kappa}\right)
= \psi_s\bigl(\delta_{sj}-\psi_j\bigr),
\end{align*}
recognizing $\tfrac{\exp(w_s)}{\kappa}=\psi_s$ and $\tfrac{\exp(w_j)}{\kappa}=\psi_j$, which is~\eqref{eq:softmax_deriv}.

\paragraph{Gradient of $\ell$ with respect to $w$.}
By the chain rule,
\begin{equation}\label{eq:chain_w}
\frac{\partial\ell}{\partial w_j} = \sum_{s=1}^S \frac{\partial\ell}{\partial\psi_s}\,\frac{\partial\psi_s}{\partial w_j}.
\end{equation}
Substituting the likelihood gradient~\eqref{eq:gradient_psi_full} and the softmax derivative~\eqref{eq:softmax_deriv} and exchanging the order of summation,
\begin{equation}\label{eq:dl_dw}
\frac{\partial\ell}{\partial w_j} = \sum_{t=1}^T \frac{y_t-q_t}{q_t(1-q_t)}\sum_{s=1}^S \sigma_{t,s}\,\psi_s\bigl(\delta_{sj}-\psi_j\bigr).
\end{equation}
The inner sum simplifies by the sifting property of $\delta_{sj}$ and $\sum_s\psi_s \sigma_{t,s}=q_t$,
\[
\begin{aligned}
\sum_{s=1}^S \sigma_{t,s}\,\psi_s\bigl(\delta_{sj}-\psi_j\bigr)
&= \sigma_{t,j}\psi_j - \psi_j\sum_{s=1}^S \sigma_{t,s}\psi_s\\
&= \psi_j\bigl(\sigma_{t,j}-q_t\bigr),
\end{aligned}
\]
giving the compact form
\begin{equation}\label{eq:dl_dw_compact}
\frac{\partial\ell}{\partial w_j} = \psi_j\sum_{t=1}^T \frac{y_t-q_t}{q_t(1-q_t)}\bigl(\sigma_{t,j}-q_t\bigr),\qquad j=1,\dots,S-1.
\end{equation}

\paragraph{Log-posterior.}
The gradients with respect to $a$ and $\beta$ are obtained by chaining~\eqref{eq:gradient_vs_full} and~\eqref{eq:gradient_tau_full} through the reparameterization, exactly as in~\eqref{eq:dL_da1}--\eqref{eq:dL_dbeta}. The new block is the gradient in $w$. Differentiating the Dirichlet-plus-Jacobian term with~\eqref{eq:softmax_deriv},
\begin{equation}\label{eq:dprior_dw}
\begin{aligned}
\frac{\partial}{\partial w_j}\sum_{s=1}^S\alpha_s\log\psi_s
&= \sum_{s=1}^S\alpha_s\,\frac{1}{\psi_s}\,\psi_s(\delta_{sj}-\psi_j)\\
&= \alpha_j - \psi_j\sum_{s=1}^S\alpha_s,
\end{aligned}
\end{equation}
and combining with the likelihood gradient~\eqref{eq:dl_dw_compact},
\begin{equation}\label{eq:grad_w_full}
\frac{\partial\mathcal{L}_{\mathrm{MAP}}^{\mathrm{full}}}{\partial w_j} = \frac{\partial\ell}{\partial w_j} + \alpha_j - \psi_j\sum_{s=1}^S\alpha_s,\qquad j=1,\dots,S-1,
\end{equation}
which for the uniform prior ($\alpha_s=1$) simplifies to $\tfrac{\partial\ell}{\partial w_j}+1-S\psi_j$.

Algorithm~\ref{alg:ts_nuts_full} states TS-NUTS-Full in full.

\begin{algorithm*}[!htb]
\caption{TS-NUTS-Full: Thompson Sampling with unobserved membership, unknown $S$ and $\psi$}
\label{alg:ts_nuts_full}
\begin{algorithmic}[1]
\Require initial design size $T_0$, outer rounds $n_{\mathrm{iter}}$, posterior sample size $M$, NUTS tuning iterations $T_{\mathrm{tune}}$, maximum segments $S_{\max}$
\State generate an initial design $\mathcal{D}_0=\{(p_t,y_t)\}_{t=1}^{T_0}$ by posting $T_0$ prices drawn with Latin hypercube sampling over $\mathcal{P}$; set $\mathcal{D}\leftarrow\mathcal{D}_0$ and initialize the sufficient statistics
\For{$k=1,\dots,n_{\mathrm{iter}}$}
    \For{$S=1,\dots,S_{\max}$}
        \State fit $\hat\theta_S$ by multi-start L-BFGS on~\eqref{eq:log_posterior_full} (warm-started if $S=\hat S^{(k-1)}$); evaluate $\mathrm{AICc}(S)$ by~\eqref{eq:aicc}
    \EndFor
    \State select $\hat S^{(k)}=\argmin_S \mathrm{AICc}(S)$ by~\eqref{eq:s_hat} and set $\hat\theta^{(k)}=\hat\theta_{\hat S^{(k)}}$
    \State draw $M$ samples $\{(v^{(m)},\tau^{(m)},\psi^{(m)})\}_{m=1}^M$ by NUTS initialized at $\hat\theta^{(k)}$
    \For{$m=1,\dots,M$}
        \State post $\hat p^{(m)}$ from~\eqref{eq:posting_full}
        \State observe purchase $y$; update $\mathcal{D}$ and the sufficient statistics
    \EndFor
\EndFor
\State \Return realized profit and regret trajectories, and $\{\hat S^{(k)}\}_{k=1}^{n_{\mathrm{iter}}}$
\end{algorithmic}
\end{algorithm*}

\section{Logarithmic Learning Regret for Posterior-Sampling Pricing under Observed Segment Membership - Proof of Theorem~\ref{thm:obs}}
\label{app:proof}

We restate the theorem for convenience.

\thmobs*

\subsection{Scope and outline}

This appendix bounds the regret of the policy of Section~\ref{sec:algorithm_obs} against the best price on the grid. The result is
\[
\mathbb{E}[R(T)] \;=\; \delta_h T + O(\log T),
\]
where $h$ is the difference between two adjacent prices on the grid, $\delta_h\in(0,h)$ is the loss that every policy posting on the grid incurs in every round
(Section~\ref{sec:grid}), and the $O(\log T)$ term is the cost of learning (Proposition~\ref{prop:main}). Section~\ref{sec:proof_thm_obs} combines these into the proof of Theorem~\ref{thm:obs}.

Throughout this appendix, $v$ denotes the true valuations, which generate the data, and $\zeta=(\zeta_1,\dots,\zeta_S)\in\mathcal V$ a generic value of the valuation parameter of the fitted model; the posterior draw that sets the price in round $t$ is written $\tilde \zeta_t$, the $v^{(m)}$ of Section~\ref{sec:algorithm_obs}. The argument uses only two properties of the fitted posterior (Section~\ref{sec:posterior}).
\begin{enumerate}[label=(\alph*)]
\item \emph{Halving.} Under the logistic likelihood, each purchase refusal observed at price $p$ from segment
$s$ contributes a factor of at most $\sigma(0)=\tfrac12$ to the unnormalized posterior mass of
$\{\zeta_s\ge p\}$, whatever the value of the smoothing scale. Symmetrically, each purchase at $p$ contributes a
factor of at most $\tfrac12$ to the unnormalized mass of $\{\zeta_s<p\}$. 
\item \emph{Evidence.} Because the prior puts enough mass near $\tau=0$, the normalizing constant of the
posterior decays only subpolynomially in $t$. Normalization therefore inflates the bounds in (a) by at most a
factor $\Lambda_t=t^{o(1)}$, and the posterior keeps a $t^{-o(1)}$ probability of posting the best grid price.
\end{enumerate}

Every round in which the policy misses the best grid price is of one of two kinds
(Lemma~\ref{lem:classify}).
\begin{itemize}
\item \emph{Overshoot.} The selected segment is priced above its own valuation cell. The resulting refusal
halves the bound on the probability of the same overshoot recurring. A potential-function argument then bounds the expected
number of such rounds by $O(\log T)$ (Lemma~\ref{lem:overshoot}).
\item \emph{Undershoot.} The optimal segment is drawn below its cell. The purchases accumulated at the best grid
price make these rounds summable (Lemma~\ref{lem:undershoot}).
\end{itemize}

All constants depend on $h$, which is fixed throughout; none depends on $T$.

\subsection{Setting, policy and assumptions}\label{app:pf_setting}

A monopolist faces customers $t=1,2,\dots$. There are $S$ segments with valuations
$0<v_1<\dots<v_S<1$ and weights $\psi$, both $S$ and $\psi$ known to the firm. The segment of customer $t$ is
$z_t\sim\psi$, drawn i.i.d. and observed after the transaction, and the purchase indicator is
\begin{equation}\label{eq:dgp}
y_t=\mathbbm{1}\{v_{z_t}\ge p_t\}.
\end{equation}
With tail weights $\bar\psi_s:=\sum_{r\ge s}\psi_r$ and $\iota(p):=\min\{s: v_s\ge p\}$, demand and profit are
$q(p)=\bar\psi_{\iota(p)}$ and $\pi(p)=p\,q(p)$, with $q(p)=0$ for $p>v_S$. Then
\[
\pi^\star=\max_{p\in[0,1]}\pi(p)=\max_{s}v_s\bar\psi_s,\qquad
s^\star:=\arg\max_s v_s\bar\psi_s,\qquad
\Delta:=\pi^\star-\max_{s\ne s^\star}v_s\bar\psi_s,
\]
with $\Delta:=+\infty$ when $S=1$, and the regret is $R(T):=\sum_{t\le T}(\pi^\star-\pi(p_t))$.

Prices are posted on the grid $\mathcal{G}:=\{0,h,2h,\dots,1\}$ with $1/h\in\mathbb N$. We write
$\lfloor x\rfloor_h:=\max\{g\in\mathcal{G}:g\le x\}$ for the grid floor and $g_s:=\lfloor v_s\rfloor_h$ for the grid point just below $v_s$. In particular $g^\star:=g_{s^\star}$ is the largest grid price below $p^\star=v_{s^\star}$, as in Theorem~\ref{thm:obs}.

\begin{assumption}[Instance]\label{as:instance}
$\psi_s>0$ for every $s$. The segments $z_t$ are i.i.d.\ and independent of the firm's randomization.
\end{assumption}

\begin{assumption}[Genericity]\label{as:generic}
(i) $v_s\notin\mathcal{G}$ for every $s$. (ii) The maximizer $s^\star$ is unique, so $\Delta>0$.
(iii) $v_{s+1}-v_s>h$ for every $s<S$.
\end{assumption}

\begin{assumption}[Grid fine relative to the margin]\label{as:fine}
$\Delta>h\big(\bar\psi_{s^\star}+\max_{s\ne s^\star}\bar\psi_s\big)$. Since $\bar\psi_s\le1$, this is implied by $\Delta>2h$.
\end{assumption}

\begin{assumption} [Exact sampling]\label{as:exact}
    The implementation samples by NUTS after a multi-start MAP initialization. The
analysis assumes exact draws from $\mathbb{Q}_t$, as do \citet{misra2019dynamic} and \citet{weaver2025nonparametric}, and, for the batched policy of Section~\ref{sec:batch}, that the $M$ draws of a round are mutually independent given the data. Draws taken from a single Markov chain are autocorrelated, so this is an idealization of the implementation.
\end{assumption}

Assumption~\ref{as:generic} excludes a Lebesgue-null set of valuation vectors. Assumption~\ref{as:fine} is the
only substantive restriction.

\paragraph{Fitted model.}
Let $\sigma(x):=(1+e^{-x})^{-1}$. The firm's working likelihood for an observation $(p,y,s)$ is
\[
f(\zeta,\tau;p,y,s):=
\begin{cases}\sigma\big((\zeta_s-p)/\tau\big), & y=1,\\[2pt] \sigma\big((p-\zeta_s)/\tau\big), & y=0,\end{cases}
\]
that is, $\mathbb{P}(y=1\mid \zeta,\tau,p,s)=\sigma((\zeta_s-p)/\tau)$. The data are generated by the hard threshold
\eqref{eq:dgp}.

The prior $\mathbb{Q}_0$ makes $\zeta\sim\mathrm{Unif}(\mathcal{V})$, with $\mathcal{V}:=\{0<\zeta_1<\dots<\zeta_S<1\}$ and Lebesgue density $S!$ on
$\mathcal{V}$, independent of $\tau$. Write $F_0(x):=\mathbb{Q}_0(\tau\le x)$.

Given data $\mathcal{D}_t=\{(p_j,y_j,z_j)\}_{j\le t}$, set
\[
L_t(\zeta,\tau):=\prod_{j\le t}f(\zeta,\tau;p_j,y_j,z_j),\qquad
Z_t:=\int L_t\,d\mathbb{Q}_0,\qquad
\mathbb{Q}_t(d \zeta,d\tau):=\frac{L_t\,d\mathbb{Q}_0}{Z_t}.
\]
The policy kernel and the segment arrivals do not depend on $(\zeta,\tau)$, so they cancel in Bayes' rule, and
$\mathbb{Q}_t$ is the posterior.

\begin{assumption}[Prior on the scale]\label{as:prior}
For every $c>0$, $\log\big(1/F_0(c/\log s)\big)=o(\log s)$ as $s\to\infty$.
\end{assumption}

A log-normal prior $\log\tau\sim N(\mu_0,\sigma_0^2)$ satisfies Assumption~\ref{as:prior}, since
$\log(1/F_0(c/\log s))\sim(\log\log s)^2/(2\sigma_0^2)$.
A prior with $F_0(x)=e^{-1/x}$ does not.
The prior of Section~\ref{sec:MAP} is of the required form: it is uniform on $\mathcal{V}$ for the valuations, log-normal for $\tau$, and the two are independent, so it is $\mathbb{Q}_0$ above and satisfies Assumption~\ref{as:prior}.

\begin{definition}[Policy]\label{def:policy}
Let $\hat s(\zeta):=\min\arg\max_s \zeta_s\bar\psi_s$ and $p(\zeta):=\lfloor \zeta_{\hat s(\zeta)}\rfloor_h$. At each $t\ge1$ the policy draws
$(\tilde \zeta_t,\tilde\tau_t)\sim\mathbb{Q}_{t-1}$, independently of everything else given the past, and posts
$p_t:=p(\tilde \zeta_t)$. We write $\hat s_t:=\hat s(\tilde \zeta_t)$.

Let $\mathcal{F}_t$ be generated by $\mathcal{D}_t$ and $\tilde \zeta_1,\dots,\tilde \zeta_t$. Then
$\mathbb{P}(\tilde \zeta_t\in E\mid\mathcal{F}_{t-1})=\mathbb{Q}_{t-1}(E\times(0,\infty))$, and $z_t$ is independent of
$(\mathcal{F}_{t-1},\tilde \zeta_t)$.
\end{definition}

As in the main text, draws are treated as exact posterior samples.

\paragraph{Constants.}
Define
\[
d:=\tfrac14\min_s\min\{v_s-g_s,\;g_s+h-v_s\},\qquad
\bar\tau_t:=\frac{d}{\log(2t+2)},\qquad
\rho_0:=\min\{3d,\;\Delta/3\}.
\]
By Assumption~\ref{as:generic}(i), $d>0$; moreover $d\le h/8$. Set
\[
\Lambda_t:=\frac{2}{S!\,(h-2d)^S\,F_0(\bar\tau_t)},\qquad
c_t:=\tfrac12\,S!\,(2\rho_0)^S\,F_0(\bar\tau_t).
\]

Since $\bar\tau_t$ is decreasing and $F_0$ is nondecreasing, $F_0(\bar\tau_t)$ is nonincreasing in $t$. Hence $c_t$ is nonincreasing, and $\Lambda_t$ is nondecreasing.
By Assumption~\ref{as:prior}, $\Lambda_t=t^{o(1)}$ and $c_t=t^{-o(1)}$.

Write $J_s:=[g_s,g_s+h)$ for the grid cell containing $v_s$ and $J'_s:=[g_s+d,\,g_s+h-d]$ for its interior
part. By Assumption~\ref{as:generic}(iii) the cells are disjoint and ordered, so $\prod_sJ'_s\subset \mathcal{V}$, and
$\mathbb{Q}_0(\zeta\in\prod_sJ'_s)=S!(h-2d)^S\le1$.

\subsection{The grid benchmark}\label{sec:grid}

\begin{lemma}[Best grid price]\label{lem:grid}
Under Assumptions~\ref{as:instance}--\ref{as:fine}:
\begin{enumerate}[label=(\roman*)]
\item $\pi^\star_h:=\max_{g\in\mathcal{G}}\pi(g)=g^\star\bar\psi_{s^\star}$, attained only at $g=g^\star$;
\item $g^\star\bar\psi_{s^\star}>(g_s+h)\bar\psi_s$ for every $s\ne s^\star$;
\item $\delta_h:=\pi^\star-\pi^\star_h=\bar\psi_{s^\star}(v_{s^\star}-g^\star)\in(0,h\bar\psi_{s^\star})$.
\end{enumerate}
\end{lemma}

\begin{proof}
First we show $\pi^\star_h=\max_s g_s\bar\psi_s$. Let $g\in\mathcal{G}$. If $g>v_S$ then $\pi(g)=0$. Otherwise put
$s=\iota(g)$. Since $g\le v_s$ and $g\in\mathcal{G}$, we have $g\le g_s$, so $\pi(g)=g\bar\psi_s\le g_s\bar\psi_s$, with
equality only if $g=g_s$. Conversely, every segment $r\ge s$ buys at $g_s$, so $\pi(g_s)\ge g_s\bar\psi_s$.

For (ii), fix $s\ne s^\star$. We have $g^\star>v_{s^\star}-h$, so $g^\star\bar\psi_{s^\star}>\pi^\star-h\bar\psi_{s^\star}$. Also
$g_s\bar\psi_s\le v_s\bar\psi_s\le\pi^\star-\Delta$. Combining these with Assumption~\ref{as:fine},
\[
g^\star\bar\psi_{s^\star}-g_s\bar\psi_s>\Delta-h\bar\psi_{s^\star}>h\max_{r\ne s^\star}\bar\psi_r\ge h\bar\psi_s .
\]

Part (ii) shows that $s^\star$ is the strict maximizer of $g_s\bar\psi_s$, which gives (i).
Part (iii) follows by subtracting $\pi^\star_h=g^\star\bar\psi_{s^\star}$ from $\pi^\star=v_{s^\star}\bar\psi_{s^\star}$.
The loss is positive because $v_{s^\star}\notin\mathcal{G}$, and it is less than $h\bar\psi_{s^\star}$ because
$v_{s^\star}-g^\star<h$.
\end{proof}

\begin{proposition}[Floor for every grid policy]\label{prop:floor}
Any policy posting on $\mathcal{G}$ satisfies $R(T)\ge\delta_hT$ almost surely, with equality if and only if $p_t=g^\star$
for all $t\le T$. Consequently
\[
R(T)=\delta_hT+R_h(T),\qquad R_h(T):=\sum_{t\le T}\big(\pi^\star_h-\pi(p_t)\big)\in\big[0,\;\#\{t\le T:p_t\ne g^\star\}\big].
\]
\end{proposition}

\begin{proof}
By Lemma~\ref{lem:grid}(i), each summand of $R(T)$ is at least $\delta_h$, with equality only at $p_t=g^\star$.
The upper bound on $R_h(T)$ holds because $0\le\pi^\star_h-\pi(p)\le\pi^\star_h<1$ for every $p\in\mathcal{G}$.
\end{proof}

\begin{remark}[Order of the floor]
The loss $\delta_h$ is first order in $h$. The optimum sits at the top of a demand cliff: just below
$v_{s^\star}$, profit is the line $p\bar\psi_{s^\star}$ with nonzero slope, and rounding up is not possible without
losing segment $s^\star$. With smooth demand and an interior optimum, $\pi'(p^\star)=0$ and the loss would be
$O(h^2)$.

If $(v,\psi)$ is drawn from a law under which $v$ has a bounded, almost-everywhere continuous density, then
$(v_{s^\star}-g^\star)/h$ becomes uniformly distributed on $[0,1)$ as $h\downarrow0$. Hence
$\mathbb{E}[\delta_h]/h\to\tfrac12\mathbb{E}[\bar\psi_{s^\star}]$, by a Lebesgue-point argument within each cell.
\end{remark}

\begin{remark}[Decision, not parameter, consistency]
Every accepted grid price from segment $s$ is at most $g_s$, and every refused one is at least $g_s+h$. Hence
no data set distinguishes valuation vectors that share the cells $J_s$: $v_s$ is not identified below
resolution $h$, and no estimator of $v_s$ is consistent at fixed $h$. For the same reason the likelihood
support depends on the parameter under \eqref{eq:dgp}, and no Bernstein--von Mises argument is available.
The result below is therefore a statement about the posted prices, not about the posterior of $v$.
\end{remark}

\subsection{Two properties of the fitted posterior}\label{sec:posterior}

\begin{lemma}[Evidence]\label{lem:evidence}
For every $t\ge0$, $L_t\ge\tfrac12$ on $\prod_sJ'_s\times(0,\bar\tau_t]$. Consequently:
\begin{enumerate}[label=(\roman*)]
\item for every measurable $B\subseteq\prod_sJ'_s$,
$\int_{B\times(0,\bar\tau_t]}L_t\,d\mathbb{Q}_0\ge\tfrac12\,F_0(\bar\tau_t)\,\mathbb{Q}_0(\zeta\in B)$;
\item $\tfrac12S!(h-2d)^SF_0(\bar\tau_t)\le Z_t\le1$.
\end{enumerate}
\end{lemma}

\begin{proof}
Consider an observation $j$ from segment $s$. If it is a purchase, then $p_j\le v_s$ and $p_j\in\mathcal{G}$, so
$p_j\le g_s$. If it is a refusal, then $p_j>v_s$, so $p_j\ge g_s+h$.

For $\zeta_s\in J'_s$, it follows that every observation from segment $s$ is satisfied on the correct side with
margin at least $d$. Its likelihood factor is therefore at least
\[
\sigma(d/\tau)\ge1-e^{-d/\tau}\ge1-\frac{1}{2t+2}\qquad\text{for }\tau\le\bar\tau_t .
\]
There are $t$ observations in total, so $L_t\ge(1-\frac1{2t+2})^t\ge1-\frac{t}{2t+2}\ge\frac12$.

Part (i) follows because $\zeta$ and $\tau$ are independent under $\mathbb{Q}_0$. The lower bound in (ii) is (i) with
$B=\prod_sJ'_s$, and the upper bound holds because $L_t\le1$.
\end{proof}

\begin{lemma}[Halving]\label{lem:halving}
For $s\in[S]$, $p\in\mathcal{G}$ and $t\ge0$, let
\[
R_s(p,t):=\#\{j\le t:z_j=s,\,p_j=p,\,y_j=0\},\qquad A_s(p,t):=\#\{j\le t:z_j=s,\,p_j=p,\,y_j=1\}
\]
count the refusals and purchases from segment $s$ at price $p$. Then
\[
\mathbb{Q}_t(\zeta_s\ge p)\le \Lambda_t\,2^{-R_s(p,t)},\qquad \mathbb{Q}_t(\zeta_s<p)\le \Lambda_t\,2^{-A_s(p,t)}.
\]
\end{lemma}

\begin{proof}
On $\{\zeta_s\ge p\}$, each refusal counted by $R_s(p,t)$ contributes the factor
$\sigma((p-\zeta_s)/\tau)\le\sigma(0)=\tfrac12$, for every $\tau>0$. Bounding all other factors of $L_t$ by one
gives $\int_{\{\zeta_s\ge p\}}L_t\,d\mathbb{Q}_0\le2^{-R_s(p,t)}$. Dividing by the lower bound on $Z_t$ from
Lemma~\ref{lem:evidence}(ii) gives the first claim.

The second claim is symmetric: on $\{\zeta_s<p\}$, each purchase at $p$ contributes
$\sigma((\zeta_s-p)/\tau)<\tfrac12$.
\end{proof}

\begin{lemma}[A floor on the probability of posting the best grid price]\label{lem:support}
For every $t\ge1$, $\mathbb{P}(p_t=g^\star\mid\mathcal{F}_{t-1})\ge c_{t-1}$.
\end{lemma}

\begin{proof}
Let $Q:=\prod_s[v_s-\rho_0,v_s+\rho_0]$.

First, $Q\subseteq\prod_sJ'_s$. Indeed, $v_s\in[g_s+4d,\,g_s+h-4d]$ by the definition of $d$, and
$\rho_0\le3d$.

Second, $p(\zeta)=g^\star$ for every $\zeta\in Q$. For $s\ne s^\star$ and $\zeta\in Q$, using $\bar\psi\le1$,
\[
\zeta_{s^\star}\bar\psi_{s^\star}\ge\pi^\star-\rho_0>\pi^\star-\Delta+\rho_0\ge \zeta_s\bar\psi_s,
\]
since $2\rho_0<\Delta$. Hence $\hat s(\zeta)=s^\star$. Moreover $\zeta_{s^\star}\in J'_{s^\star}\subset J_{s^\star}$, so
$\lfloor \zeta_{s^\star}\rfloor_h=g^\star$.

By Lemma~\ref{lem:evidence}(i) and $Z_{t-1}\le1$,
\[
\mathbb{P}(p_t=g^\star\mid\mathcal{F}_{t-1})\ge\mathbb{Q}_{t-1}(Q\times(0,\bar\tau_{t-1}])\ge\tfrac12\,F_0(\bar\tau_{t-1})\,S!\,(2\rho_0)^S=c_{t-1}.
\qedhere
\]
\end{proof}

Lemma~\ref{lem:support} is used only in Lemma~\ref{lem:undershoot}, and what matters there is the rate
$c_t=t^{-o(1)}$ established above, it guarantees that purchases at $g^\star$ accumulate almost
linearly whatever the history, which makes the halving bound on undershoots summable.

\subsection{Regret}\label{sec:regret}

\begin{lemma}[Classification of misses]\label{lem:classify}
Let $\zeta\in \mathcal{V}$ with $p(\zeta)\ne g^\star$ and write $s=\hat s(\zeta)$. Then either
\begin{enumerate}[label=(\Alph*)]
\item $p(\zeta)\ge g_s+h$ (overshoot of the selected segment), or
\item $\zeta_{s^\star}<g^\star$ (undershoot of the optimal segment).
\end{enumerate}
In case (A), a customer from segment $s$ refuses the posted price.
\end{lemma}

\begin{proof}
Suppose first that $s=s^\star$. Then $\lfloor \zeta_{s^\star}\rfloor_h\ne g^\star$ means $\zeta_{s^\star}\notin J_{s^\star}$, so either
$\zeta_{s^\star}\ge g^\star+h$, which is (A), or $\zeta_{s^\star}<g^\star$, which is (B).

Suppose next that $s\ne s^\star$ and $\zeta_{s^\star}\ge g^\star$. The definition of $\hat s$ and
Lemma~\ref{lem:grid}(ii) give
\[
\zeta_s\bar\psi_s\ge \zeta_{s^\star}\bar\psi_{s^\star}\ge g^\star\bar\psi_{s^\star}>(g_s+h)\bar\psi_s .
\]
Hence $\zeta_s>g_s+h$, and so $p(\zeta)=\lfloor \zeta_s\rfloor_h\ge g_s+h$, which is (A).

In case (A), a customer from segment $s$ refuses because $v_s<g_s+h\le p(\zeta)$.

The cases are not exclusive: in particular, if $s\ne s^\star$ is selected with $\zeta_s<g_s$, then
$\zeta_{s^\star}\bar\psi_{s^\star}\le \zeta_s\bar\psi_s<g^\star\bar\psi_{s^\star}$, so the round falls under (B).
\end{proof}

\begin{lemma}[Overshoots]\label{lem:overshoot}
For $s\in[S]$ and $p\in\mathcal{G}$ with $p\ge g_s+h$, let $N_{s,p}(T):=\#\{t\le T:\hat s_t=s,\;p_t=p\}$. Then
\[
\mathbb{E}[N_{s,p}(T)]\le\frac{1}{\psi_s}\log_2\Big(1+\psi_s\sum_{t=0}^{T-1}\Lambda_t\Big)
\le\frac{1}{\psi_s}\big(1+\log_2T+\log_2\Lambda_{T-1}\big).
\]
\end{lemma}

\begin{proof}
Let $r_t:=\#\{j\le t:\hat s_j=s,\,p_j=p,\,z_j=s\}$. Every round counted by $r_t$ is a refusal from segment
$s$ at price $p$, because $p\ge g_s+h>v_s$. Hence $r_t\le R_s(p,t)$.

The arrival $z_t$ is independent of the draw given $\mathcal{F}_{t-1}$. By Lemma~\ref{lem:halving},
\[
\mathbb{P}(r_t=r_{t-1}+1\mid\mathcal{F}_{t-1})=\psi_s\,\mathbb{Q}_{t-1}\big(\hat s(\zeta)=s,\,\lfloor \zeta_s\rfloor_h=p\big)
\le\psi_s\min\{1,\,\Lambda_{t-1}2^{-r_{t-1}}\}.
\]
Therefore
\[
\mathbb{E}\big[2^{r_t}-2^{r_{t-1}}\mid\mathcal{F}_{t-1}\big]=2^{r_{t-1}}\,\mathbb{P}(r_t=r_{t-1}+1\mid\mathcal{F}_{t-1})\le\psi_s\,\Lambda_{t-1}.
\]
Summing over $t$ gives $\mathbb{E}[2^{r_T}]\le1+\psi_s\sum_{t<T}\Lambda_t$. Jensen's inequality then gives
$\mathbb{E}[r_T]\le\log_2\mathbb{E}[2^{r_T}]$.

Finally, $\mathbb{E}[r_T]=\psi_s\,\mathbb{E}[N_{s,p}(T)]$ by the independence of $z_t$. The second inequality uses
$\Lambda_t\le \Lambda_{T-1}$ and $T\Lambda_{T-1}\ge1$.
\end{proof}

\begin{lemma}[Undershoots]\label{lem:undershoot}
Let $\eta_t:=\psi_{s^\star}\sum_{j=0}^{t-1}c_j$. Then
\[
\mathbb{E}\,\#\{t\le T:\tilde \zeta_{t,s^\star}<g^\star\}\le D_\infty:=\sum_{t\ge0}\big(\Lambda_t2^{-\eta_t/2}+e^{-\eta_t/8}\big)<\infty .
\]
\end{lemma}

\begin{proof}
Let $n_t:=A_{s^\star}(g^\star,t)$ and $X_t:=\mathbbm{1}\{p_t=g^\star,\,z_t=s^\star\}$. A customer from segment $s^\star$ always
buys at $g^\star<v_{s^\star}$, so $n_t\ge\sum_{j\le t}X_j$. By Lemma~\ref{lem:support},
$\mathbb{P}(X_j=1\mid\mathcal{F}_{j-1})\ge\psi_{s^\star} c_{j-1}$.

Fix $u>0$. Since $X_j\in\{0,1\}$ and $1-x\le e^{-x}$,
\[
\mathbb{E}\big[e^{-uX_j}\mid\mathcal{F}_{j-1}\big]=1-(1-e^{-u})\,\mathbb{P}(X_j=1\mid\mathcal{F}_{j-1})
\le\exp\big(-(1-e^{-u})\,\psi_{s^\star} c_{j-1}\big).
\]
Hence
\[
\zeta_t:=\exp\Big(-u\sum_{j\le t}X_j+(1-e^{-u})\,\eta_t\Big)
\]
satisfies $\mathbb{E}[\zeta_t\mid\mathcal{F}_{t-1}]\le \zeta_{t-1}$ and $\zeta_0=1$, so $\mathbb{E}[\zeta_t]\le1$. The quantity $\eta_t$ is deterministic.
On the event $\{\sum_{j\le t}X_j<\eta_t/2\}$ we have $\zeta_t>\exp\big((1-e^{-u}-u/2)\,\eta_t\big)$, so by Markov's
inequality
\[
\mathbb{P}(n_t<\eta_t/2)\le\mathbb{P}\Big(\sum_{j\le t}X_j<\eta_t/2\Big)\le\exp\big(-(1-e^{-u}-u/2)\,\eta_t\big).
\]
With $u=\log2$ the exponent is $-\tfrac{1-\log2}{2}\eta_t\le-\eta_t/8$.

By Lemma~\ref{lem:halving},
\[
\mathbb{P}(\tilde \zeta_{t,s^\star}<g^\star\mid\mathcal{F}_{t-1})\le\min\{1,\,\Lambda_{t-1}2^{-n_{t-1}}\}.
\]
Its expectation is at most $\Lambda_{t-1}2^{-\eta_{t-1}/2}+\mathbb{P}(n_{t-1}<\eta_{t-1}/2)$. Summing over $t$ gives the
bound.

The series converges for the following reason. Since $c_j$ is nonincreasing, $\eta_t\ge\psi_{s^\star} t\,c_t$,
and $c_t=t^{-o(1)}$ by Assumption~\ref{as:prior}. Hence $\eta_t\ge t^{1/2}$ for all large $t$, while
$\Lambda_t=t^{o(1)}$.
\end{proof}

\begin{proposition}[Logarithmic learning regret]\label{prop:main}
Under Assumptions~\ref{as:instance}--\ref{as:prior}, for every $T\ge1$,
\[
\mathbb{E}[R_h(T)]\le\frac1h\Big(\sum_{s=1}^S\frac1{\psi_s}\Big)\big(1+\log_2T+\log_2\Lambda_{T-1}\big)+D_\infty .
\]
Since $\log \Lambda_{T-1}=o(\log T)$,
\[
\mathbb{E}[R_h(T)]\le\frac{1+o(1)}{h}\Big(\sum_s\psi_s^{-1}\Big)\log_2T,\qquad
\mathbb{E}[R(T)]=\delta_hT+O(\log T),
\]
with constants depending on the instance, $h$, $S$, $\psi$ and the prior, but not on $T$.
\end{proposition}

\begin{proof}
By Proposition~\ref{prop:floor}, $R_h(T)\le\#\{t\le T:p_t\ne g^\star\}$.

By Lemma~\ref{lem:classify}, each such round is either counted by some $N_{s,p}(T)$ with $p\ge g_s+h$, or has
$\tilde \zeta_{t,s^\star}<g^\star$. For each $s$ there are at most $1/h$ grid prices $p$ with
$g_s+h\le p\le1-h$; prices above $1-h$ are never posted, because $\tilde \zeta\in \mathcal{V}$.

Now apply Lemmas~\ref{lem:overshoot} and~\ref{lem:undershoot}. Finally,
$\log \Lambda_{T-1}=O(1)+\log\big(1/F_0(d/\log(2T))\big)=o(\log T)$ by Assumption~\ref{as:prior}.
\end{proof}

Note the constants blow up as $h\to0$, through $1/h$, through $\Lambda_t$ which contains $h^{-S}$, and through $d$, which is at most $h/8$. 

\begin{corollary}[Decision consistency in the Ces\`aro sense]\label{cor:consistency}
$\frac1T\sum_{t\le T}\mathbb{P}(p_t\ne g^\star)=O(\log T/T)$ and $R(T)/T\to\delta_h$ in $L^1$. By
Proposition~\ref{prop:floor}, no policy posting on $\mathcal{G}$ has a smaller asymptotic slope.
\end{corollary}

\subsection{The batched policy}\label{sec:batch}

The implemented algorithm refreshes the posterior once per outer round. In outer round $k=0,1,\dots$ it posts
$M$ prices from i.i.d.\ draws of $\mathbb{Q}_{kM}$ to transactions $kM+1,\dots,(k+1)M$. The data, and hence all counts,
are updated transaction by transaction.

\begin{proposition}[Batching costs an additive $M$]\label{prop:batch}
For the batched policy, with $T$ measured in transactions,
\[
\mathbb{E}[R_h(T)]\le\frac1h\Big(\sum_s\frac1{\psi_s}\Big)\big(M+1+\log_2\lceil T/M\rceil+\log_2\Lambda_{T-1}\big)+D^{(M)}_\infty,
\]
where $D^{(M)}_\infty:=M\sum_{k\ge0}\big(\Lambda_{kM}2^{-\eta_{kM}/2}+e^{-\eta_{kM}/8}\big)<\infty$.
\end{proposition}

\begin{proof}
Lemmas~\ref{lem:grid}--\ref{lem:classify} are unaffected by batching. Given the information at the start of
round $k$, the $M$ draws are i.i.d.\ from $\mathbb{Q}_{kM}$, and each is independent of the arrivals.

\emph{Overshoots.} With $r$ as in Lemma~\ref{lem:overshoot}, the increments within round $k$ are
conditionally Binomial$(M,\psi_s\varpi_k)$, where $\varpi_k\le\min\{1,\Lambda_{kM}2^{-r_{kM}}\}$. Convexity of
$x\mapsto(1+x)^M$ gives $(1+x)^M\le1+(2^M-1)x$ for $x\in[0,1]$. Hence
\[
\mathbb{E}\big[2^{r_{(k+1)M}}-2^{r_{kM}}\mid\mathcal{F}_{kM}\big]\le2^{r_{kM}}(2^M-1)\psi_s\varpi_k\le(2^M-1)\psi_s\,\Lambda_{kM}.
\]
The first $T$ transactions fall in at most $\lceil T/M\rceil$ outer rounds, each starting at a time
$kM\le T-1$, so $\Lambda_{kM}\le \Lambda_{T-1}$. Summing over these rounds and applying Jensen's inequality,
\[
\mathbb{E}[r]\le\log_2\big(1+(2^M-1)\lceil T/M\rceil \Lambda_{T-1}\big)\le M+1+\log_2\lceil T/M\rceil+\log_2\Lambda_{T-1},
\]
using $1+(2^M-1)x\le2^{M+1}x$ for $x\ge1$.

\emph{Undershoots.} A transaction $j$ in round $k$ posts $g^\star$ with conditional probability at least
$c_{kM}\ge c_{j-1}$, so the lower-tail bound for $n$ in Lemma~\ref{lem:undershoot} is unchanged. Each of its
$M$ draws undershoots with conditional probability at most $\min\{1,\Lambda_{kM}2^{-n_{kM}}\}$. Summing over rounds
gives $D^{(M)}_\infty$, which is finite for the same reason as $D_\infty$.
\end{proof}

\subsection{Proof of Theorem~\ref{thm:obs}}\label{sec:proof_thm_obs}

\begin{proof}[Proof of Theorem~\ref{thm:obs}]
\emph{Assumptions B.1--B.5 hold.} Assumption~\ref{as:instance} is part of the model (Section~\ref{sec:problem_definition} and Assumption~(A1)). Assumption~\ref{as:generic}(i) and~(iii) are conditions of the theorem, and $\Delta>2h$ gives both Assumption~\ref{as:generic}(ii) and Assumption~\ref{as:fine}. Assumption~\ref{as:exact} is the theorem's condition on the posterior draws, and the prior of Section~\ref{sec:MAP} satisfies Assumption~\ref{as:prior} (Section~\ref{app:pf_setting}).

\emph{Initial design.} TS-NUTS-Obs first posts the $T_0$ initial design prices, which lie on $\mathcal{G}$. These rounds add at most $T_0$ to the regret, since $0\le\pi^\star-\pi(p)\le1$. Lemmas~\ref{lem:evidence}--\ref{lem:support} use only that the observed prices lie on $\mathcal{G}$ and follow~\eqref{eq:dgp}, so they hold with the initial design included in $\mathcal{D}_t$. The policy of Definition~\ref{def:policy} then starts at $t=T_0+1$, and the sums in Lemmas~\ref{lem:overshoot} and~\ref{lem:undershoot} start at $T_0$ instead of $0$. This leaves the bound of Lemma~\ref{lem:overshoot} unchanged and changes only the constant $D_\infty$ in Lemma~\ref{lem:undershoot}, which remains finite.

\emph{Regret.} By Proposition~\ref{prop:floor}, every policy posting on $\mathcal{G}$ has regret at least $\delta_hT$, and $\mathbb{E}[R(T)]=\delta_hT+\mathbb{E}[R_h(T)]$. By Lemma~\ref{lem:grid}(iii), $\delta_h\in(0,h\bar\psi_{s^\star})\subseteq(0,h)$, and $\delta_h=\pi^\star-g^\star q(g^\star)$ because $q(g^\star)=\bar\psi_{s^\star}$. By Proposition~\ref{prop:main}, $\mathbb{E}[R_h(T)]\le\frac{1+o(1)}{h}\big(\sum_s\psi_s^{-1}\big)\log_2T$, with constants that do not depend on $T$. Since $\mathbb{E}[R(T)]$ is the regret~\eqref{eq:regret}, this gives the first claim.

\emph{Batching.} By Proposition~\ref{prop:batch}, refreshing the posterior once every $M$ customers adds at most $\frac{M}{h}\sum_s\psi_s^{-1}$ to the bound and replaces $D_\infty$ by $D^{(M)}_\infty$. With the initial design included, the outer rounds start at $T_0+kM$ instead of $kM$, which again changes only constants.
\end{proof}

\subsection{Remarks}\label{sec:remarks}

\begin{remark}[What the rate rests on]
The logarithm comes from the halving factor $\sigma(0)=\tfrac12$ in Lemma~\ref{lem:halving}: each overshoot
at a given (segment, price) pair halves the bound on the probability of the next. The potential $2^{r_t}$ therefore grows
by at most $\Lambda_t=t^{o(1)}$ per round.

The estimated scale enters only through Assumption~\ref{as:prior}, which keeps the evidence $Z_t$ from
decaying polynomially. Concentration of $\tau$ is not needed for the bound, although it describes how the
posterior actually behaves.
\end{remark}

\begin{remark}[On Assumption~\ref{as:prior}]
The proof uses Assumption~\ref{as:prior} only through $\Lambda_T=T^{o(1)}$, in the leading constant, and through
$\sum_t\big(\Lambda_t2^{-\eta_t/2}+e^{-\eta_t/8}\big)<\infty$.

The second condition already holds if $\log(1/F_0(d/\log s))\le(1-\varepsilon)\log s$ for some
$\varepsilon>0$ and all large $s$. In that case $\log_2\Lambda_T=O(\log T)$, and the regret remains $O(\log T)$ with
a larger constant. The prior $F_0(x)=e^{-1/x}$ violates even this weaker condition, because $d<1$.
\end{remark}

\begin{remark}[Dominated segments]
Nothing is claimed about the posterior of $v_s$ for $s\ne s^\star$. The policy stops overshooting segment $s$
once refusals at the prices above $v_s$ have accumulated, not once $v_s$ has been located.
\end{remark}

\section{Within-segment spread and the logistic scale}
\label{app:spread}

Our model gives every customer in segment $s$ the same valuation $v_s$, and the logistic $\sigma\bigl((v-p)/\tau\bigr)$ smooths the resulting step demand. Here we check what the fitted curve does when the valuations inside a segment are not equal but spread over a band $[v-d,\,v+d]$, as in the within-segment heterogeneity of \citet{misra2019dynamic}.

We take one segment with $v=0.5$ and $N=2{,}500$ customers, and vary the spread over $d\in\{0,0.05,0.1,0.2\}$. For $d>0$ we draw the valuations inside the band from four shapes: uniform, hump-shaped (triangular with mode at $v$), right-skewed ($\mathrm{Beta}(2,5)$ rescaled to the band) and left-skewed ($\mathrm{Beta}(5,2)$ rescaled). Prices are drawn uniformly on $[0,1]$, each customer buys when their valuation is at least the price, and we fit $(v,\tau)$ by maximizing~\eqref{eq:log_posterior_obs} with $S=1$ and the prior hyperparameters of Section~\ref{sec:sim_setting}.

\begin{figure*}[t]
\centering
\includegraphics[width=0.85\linewidth]{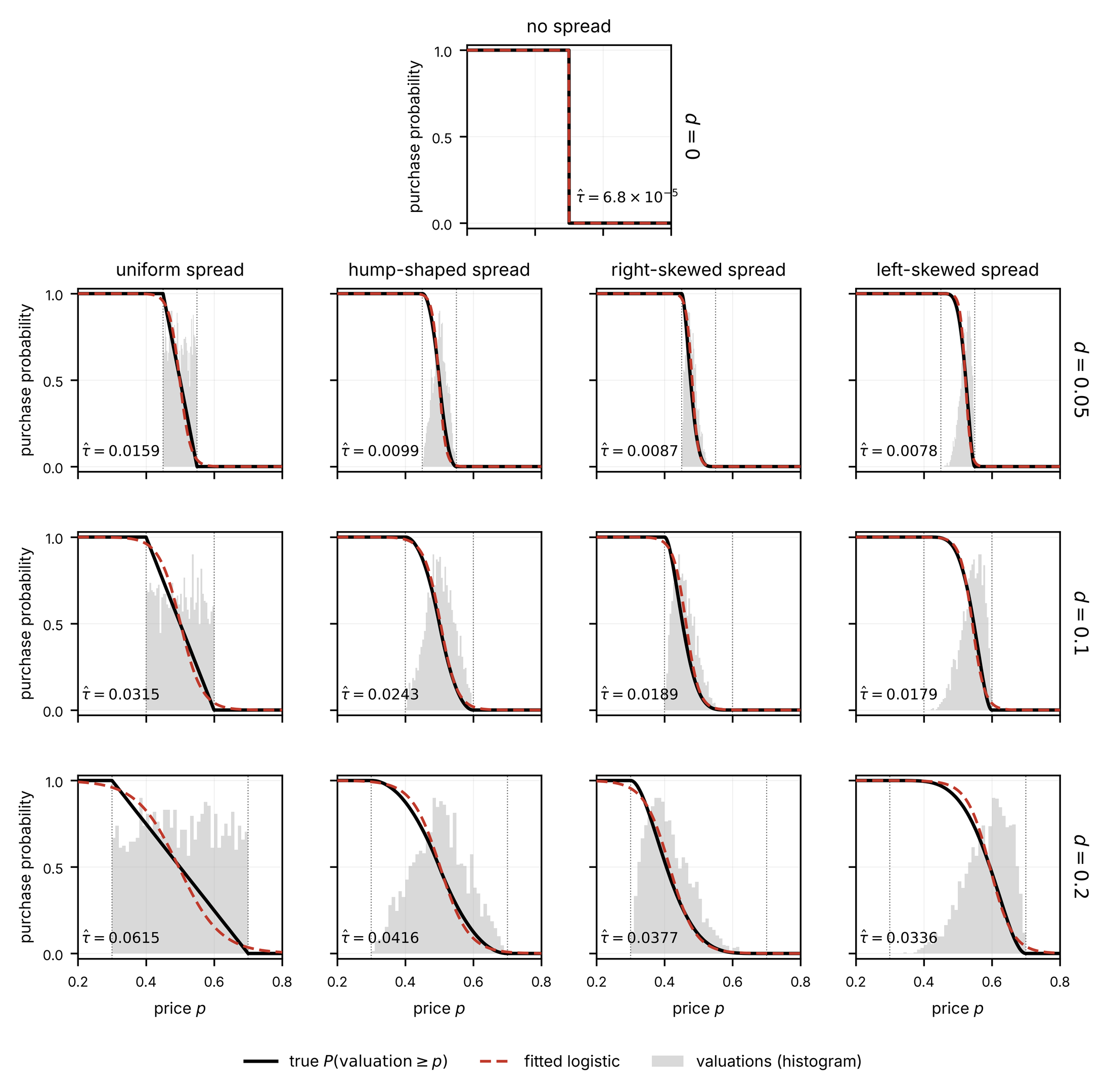}
\caption{Within-segment spread and the fitted logistic demand for one segment at $v=0.5$. Top: no spread ($d=0$). Below: rows are the spread $d$, columns the shape of the valuations inside $[v-d,\,v+d]$. Black: true purchase probability $P(\text{valuation}\ge p)$; red dashed: logistic curve fitted by MAP~\eqref{eq:log_posterior_obs}; grey: histogram of the valuations; dotted lines: band edges. Each panel reports the fitted $\hat\tau$.}
\label{fig:spread_fit}
\end{figure*}

Figure~\ref{fig:spread_fit} shows the result. With $d=0$ the fitted curve is the step itself and $\hat\tau=6.8\times10^{-5}$, small but positive because of the prior on $\beta$. With $d>0$, $\hat\tau$ grows with $d$ for every shape: from $0.008$ to $0.016$ at $d=0.05$, from $0.018$ to $0.031$ at $d=0.1$, and from $0.034$ to $0.062$ at $d=0.2$. The fitted curve follows the true purchase probability $P(\text{valuation}\ge p)$, with the largest gap between the two between $0.05$ and $0.13$, at the corners of the uniform band and in the tail of the right-skewed shape. The scale $\tau$ therefore absorbs the within-segment spread: the same model fits a single valuation and a band of valuations, with $\hat\tau$ set by the data.

This exercise only shows how the logistic curve adapts to $d>0$. It does not address the optimal price in this setting. With valuations spread over a band, the price that maximizes $p\,P(\text{valuation}\ge p)$ follows from its own calculation, which depends on the shape of the spread, and it is not of interest here.

\section{Additional numerical results}
\label{app:results}

This appendix extends the results of Section~\ref{sec:numerical} to every segment count, every arm count and every $\delta$.

\subsection{Profit at every arm count}
\label{app:profit_full}

\begin{figure*}[t]
\centering
\includegraphics[width=\linewidth]{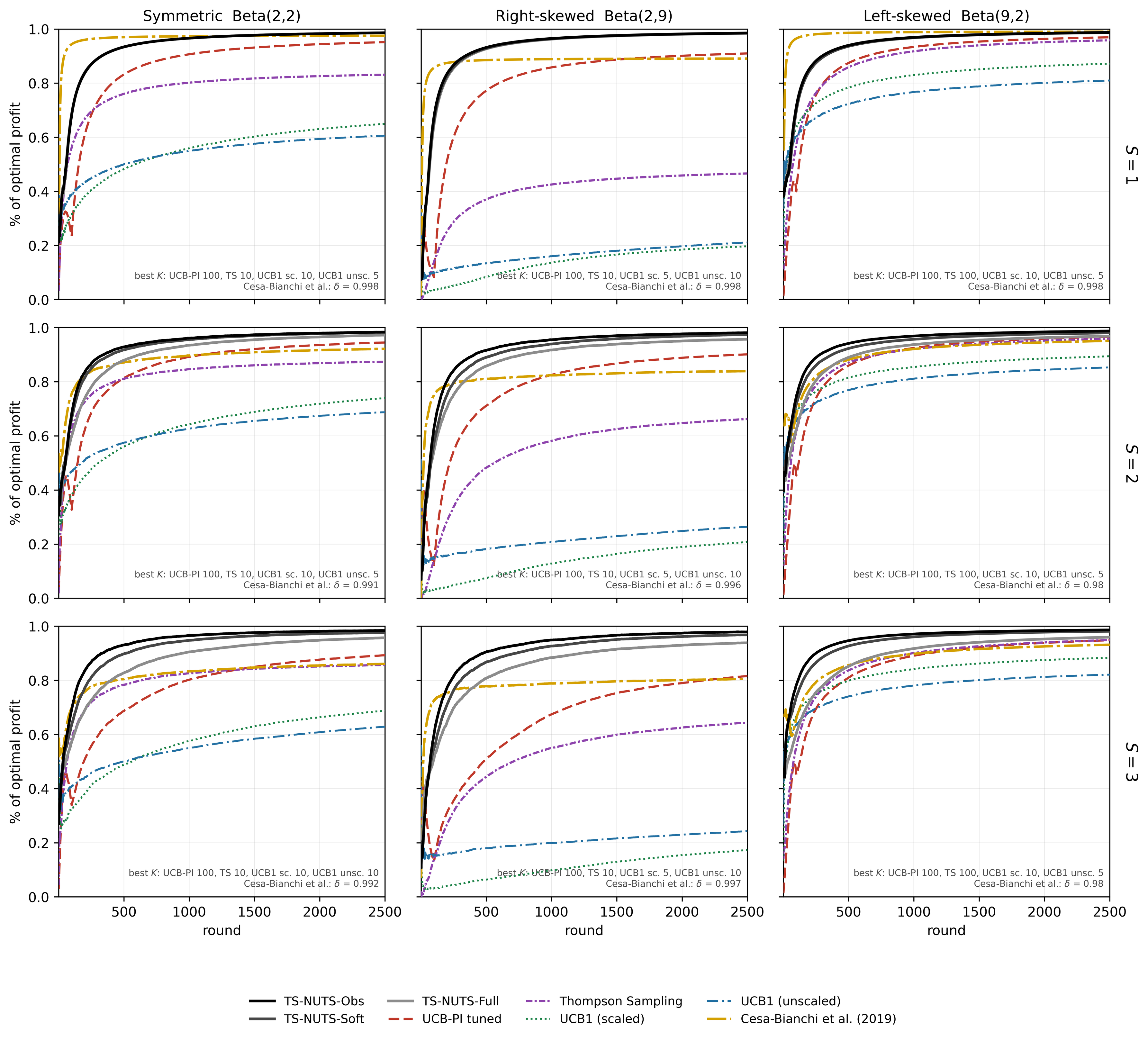}
\caption{Mean profit as a fraction of the optimal $\pi^\star$, as in Figure~\ref{fig:profit_S2}, for every segment count. Columns are the three valuation shapes, rows the segment counts $S\in\{1,2,3\}$. Each benchmark is shown at the arm count $K$, and Cesa-Bianchi et al. at the $\delta$, with the highest end-of-horizon mean profit in that environment; the chosen values are given in each panel. Our three algorithms are shown in shades of black (Obs darkest, Full lightest).}
\label{fig:profit_allS}
\end{figure*}

Figure~\ref{fig:profit_allS} extends Figure~\ref{fig:profit_S2} to every segment count, and Table~\ref{tab:all_profit} gives the end-of-horizon mean profit for every arm count and, for Cesa-Bianchi et al., every $\delta$.

\begin{table*}[t]
\centering
\caption{End-of-horizon mean profit (\% of optimal): our three algorithms, every benchmark at every arm count, and Cesa-Bianchi et al. at every value of its confidence input $\delta$, with the length of its first search block, $\lceil 8\sqrt{T}\ln\delta^{-1}\rceil$ rounds, in brackets; $\delta=0.993$, $0.994$, and $0.995$ give identical runs and share a row. Best value in each column in bold; values equal at one decimal are all marked.}
\label{tab:all_profit}
\scriptsize
\setlength{\tabcolsep}{3.5pt}
\begin{tabular}{lrrrrrrrrr}
\toprule
 & \multicolumn{3}{c}{Symmetric Beta(2,2)} & \multicolumn{3}{c}{Right-skewed Beta(2,9)} & \multicolumn{3}{c}{Left-skewed Beta(9,2)} \\
\cmidrule(lr){2-4}\cmidrule(lr){5-7}\cmidrule(lr){8-10}
Method & $S{=}1$ & $S{=}2$ & $S{=}3$ & $S{=}1$ & $S{=}2$ & $S{=}3$ & $S{=}1$ & $S{=}2$ & $S{=}3$ \\
\midrule
TS-NUTS-Obs & \textbf{98.6} & \textbf{98.4} & \textbf{98.4} & \textbf{98.5} & \textbf{98.1} & \textbf{97.9} & 98.7 & \textbf{98.8} & \textbf{98.6} \\
TS-NUTS-Soft & \textbf{98.6} & 98.2 & 97.7 & \textbf{98.5} & 97.4 & 96.8 & 98.7 & 98.0 & 98.1 \\
TS-NUTS-Full & \textbf{98.6} & 97.2 & 95.7 & 98.4 & 95.7 & 93.9 & 98.7 & 96.8 & 96.0 \\
\midrule
UCB-PI tuned ($K{=}5$) & 69.4 & 79.4 & 76.0 & 26.3 & 38.9 & 39.8 & 86.4 & 90.5 & 87.1 \\
UCB-PI tuned ($K{=}10$) & 85.5 & 87.5 & 85.9 & 50.1 & 71.8 & 66.8 & 92.1 & 93.8 & 93.2 \\
UCB-PI tuned ($K{=}100$) & 95.2 & 94.5 & 89.3 & 91.0 & 90.1 & 81.6 & 96.9 & 96.6 & 94.8 \\
\midrule
Thompson Sampling ($K{=}5$) & 68.7 & 79.5 & 75.5 & 25.6 & 37.2 & 39.3 & 86.2 & 90.4 & 87.6 \\
Thompson Sampling ($K{=}10$) & 83.1 & 87.4 & 85.7 & 46.6 & 66.2 & 64.3 & 91.8 & 93.8 & 93.4 \\
Thompson Sampling ($K{=}100$) & 73.0 & 79.6 & 73.9 & 32.1 & 35.3 & 29.4 & 95.8 & 95.9 & 94.9 \\
\midrule
UCB1 (scaled) ($K{=}5$) & 63.0 & 71.3 & 64.7 & 19.7 & 20.8 & 17.3 & 84.0 & 88.4 & 85.2 \\
UCB1 (scaled) ($K{=}10$) & 65.0 & 74.0 & 68.8 & 19.4 & 19.2 & 14.3 & 87.2 & 89.4 & 88.4 \\
UCB1 (scaled) ($K{=}100$) & 38.2 & 47.3 & 41.0 & 4.0 & 4.1 & 4.1 & 74.0 & 76.5 & 74.4 \\
\midrule
UCB1 (unscaled) ($K{=}5$) & 60.6 & 68.7 & 62.6 & 19.4 & 23.6 & 22.5 & 81.0 & 85.3 & 82.1 \\
UCB1 (unscaled) ($K{=}10$) & 60.1 & 66.7 & 62.9 & 21.1 & 26.4 & 24.3 & 80.5 & 82.8 & 81.8 \\
UCB1 (unscaled) ($K{=}100$) & 36.3 & 45.8 & 44.0 & 11.6 & 15.9 & 15.9 & 59.7 & 62.5 & 61.5 \\
\midrule
\multicolumn{10}{l}{Cesa-Bianchi et al., by $\delta$ (first search block in rounds)} \\
\quad $\delta{=}T^{-2}$ (6{,}260) & 36.1 & 58.2 & 51.9 & 1.5 & 2.0 & 4.2 & 59.9 & 63.9 & 66.8 \\
\quad $\delta{=}0.1$ (922) & 35.2 & 53.5 & 53.0 & 13.9 & 22.3 & 23.9 & 60.4 & 68.3 & 67.7 \\
\quad $\delta{=}0.223$ (601) & 40.5 & 55.0 & 56.2 & 20.1 & 32.5 & 34.1 & 56.4 & 67.3 & 68.7 \\
\quad $\delta{=}0.368$ (400) & 45.4 & 51.0 & 49.5 & 32.9 & 37.2 & 37.2 & 57.2 & 61.1 & 62.7 \\
\quad $\delta{=}0.5$ (278) & 61.3 & 57.0 & 53.5 & 50.1 & 47.4 & 44.8 & 70.0 & 66.0 & 63.0 \\
\quad $\delta{=}0.607$ (200) & 71.5 & 67.9 & 62.6 & 61.0 & 58.2 & 54.9 & 78.2 & 74.5 & 71.9 \\
\quad $\delta{=}0.7$ (143) & 79.0 & 75.8 & 71.2 & 69.1 & 66.3 & 61.4 & 84.1 & 81.7 & 79.6 \\
\quad $\delta{=}0.8$ (90) & 85.9 & 81.1 & 78.7 & 76.5 & 72.8 & 67.4 & 89.7 & 87.1 & 85.5 \\
\quad $\delta{=}0.861$ (60) & 89.8 & 86.2 & 82.7 & 80.8 & 77.1 & 72.1 & 92.8 & 90.3 & 89.5 \\
\quad $\delta{=}0.9$ (43) & 92.0 & 87.9 & 84.2 & 83.2 & 78.8 & 72.3 & 94.6 & 91.8 & 90.9 \\
\quad $\delta{=}0.928$ (30) & 93.7 & 88.6 & 84.5 & 85.0 & 80.0 & 74.6 & 96.0 & 93.1 & 91.8 \\
\quad $\delta{=}0.95$ (21) & 94.9 & 89.8 & 85.3 & 86.3 & 79.1 & 74.9 & 96.9 & 93.9 & 92.5 \\
\quad $\delta{=}0.96$ (17) & 95.4 & 89.8 & 84.9 & 86.8 & 78.8 & 75.9 & 97.3 & 93.8 & 92.4 \\
\quad $\delta{=}0.97$ (13) & 96.0 & 89.6 & 84.5 & 87.4 & 80.3 & 74.2 & 97.8 & 94.7 & 92.7 \\
\quad $\delta{=}0.98$ (9) & 96.5 & 89.8 & 84.7 & 88.0 & 80.6 & 74.4 & 98.2 & 95.1 & 93.2 \\
\quad $\delta{=}0.99$ (5) & 97.0 & 90.3 & 85.5 & 88.5 & 80.9 & 76.5 & 98.6 & 94.4 & 92.3 \\
\quad $\delta{=}0.991$ (4) & 97.1 & 92.2 & 85.6 & 88.7 & 82.1 & 77.1 & 98.7 & 94.0 & 92.8 \\
\quad $\delta{=}0.992$ (4) & 97.1 & 92.1 & 86.1 & 88.7 & 82.3 & 77.4 & 98.7 & 94.0 & 92.7 \\
\quad $\delta{=}0.993$--$0.995$ (3) & 97.2 & 88.9 & 85.2 & 88.8 & 83.5 & 77.7 & 98.8 & 93.8 & 88.0 \\
\quad $\delta{=}0.996$ (2) & 97.4 & 90.3 & 86.0 & 88.9 & 83.9 & 80.3 & 98.9 & 91.2 & 91.2 \\
\quad $\delta{=}0.997$ (2) & 97.4 & 88.6 & 79.8 & 88.9 & 81.6 & 80.6 & 98.9 & 88.2 & 85.1 \\
\quad $\delta{=}0.998$ (1) & 97.5 & 80.3 & 71.3 & 89.1 & 78.3 & 70.0 & \textbf{99.0} & 72.5 & 71.7 \\
\bottomrule
\end{tabular}
\end{table*}

\subsection{Cumulative regret}
\label{app:regret}

\begin{figure*}[t]
\centering
\includegraphics[width=\linewidth]{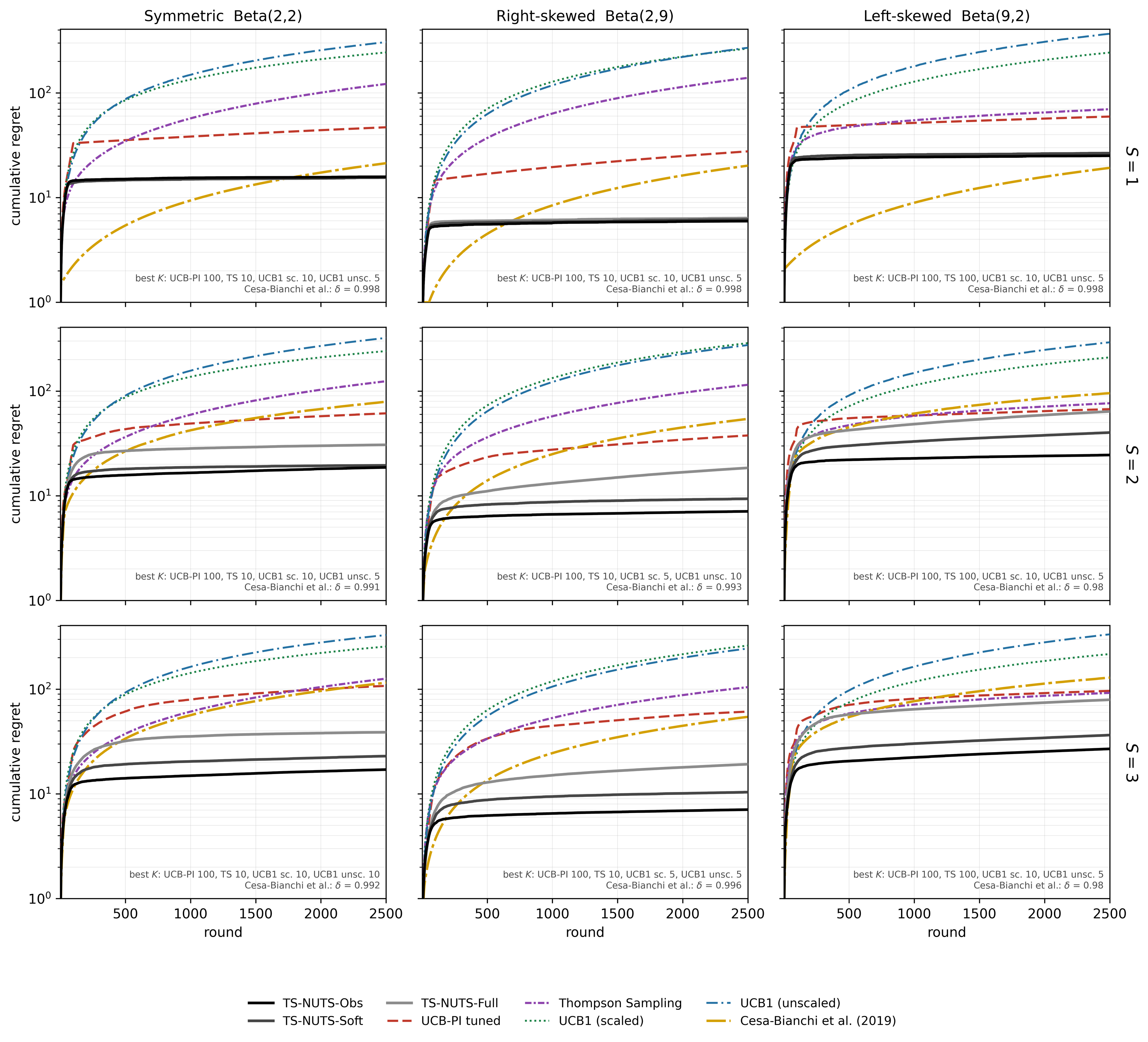}
\caption{Mean cumulative regret on a logarithmic vertical axis. Columns are the three valuation shapes, rows the segment counts $S\in\{1,2,3\}$. Each benchmark is shown at the arm count $K$, and Cesa-Bianchi et al. at the $\delta$, with the lowest end-of-horizon mean regret in that environment; the chosen values are given in each panel. Our three algorithms are shown in shades of black (Obs darkest, Full lightest).}
\label{fig:all_regret}
\end{figure*}

Figure~\ref{fig:all_regret} plots the mean cumulative regret on a logarithmic axis, each benchmark at the arm count, and Cesa-Bianchi et al. at the $\delta$, with the lowest end-of-horizon mean regret in that environment; Table~\ref{tab:all_regret} gives the end-of-horizon values for every arm count and every $\delta$.

\paragraph{Shape of the curves.} All three of our algorithms accumulate most of their regret in the first few hundred rounds; after that it keeps growing, but slowly, because once the posterior concentrates most draws agree on the optimal price and exploration becomes rare. It never stops growing altogether, and it could not: a policy that is guaranteed to find the optimal price must keep trying other prices, so exploration only becomes rarer. Over the last $500$ rounds it grows by at most $1.5$, $2.4$, and $4.8$ units for Obs, Soft, and Full, against $3$ to $10$ for the best benchmark in each environment. Full takes longer than Obs and Soft to reach this slow phase, since it must also infer the segment structure.

\paragraph{Levels.} With two or three segments all three of our algorithms end with lower regret than every benchmark in every environment, though under left-skewed demand with two segments Full's lead over UCB-PI tuned is within noise. With one segment Cesa-Bianchi et al.\ at its best $\delta$ ends below ours under left-skewed demand, $19$ against $25$, as it is ahead in profit there (Section~\ref{sec:results_profit}). The two benchmarks that match one of our settings both end well above it. The regret of TS-NUTS-Obs is $58$ to $88\%$ lower than that of UCB-PI tuned, which also sees the labels, in every environment; with two or three segments the regret of TS-NUTS-Full is $33$ to $66\%$ lower than that of Cesa-Bianchi et al., which also sees only purchases. Under left-skewed demand, where profit had saturated, the near-tie in profit is a clear gap in regret: with two or three segments Obs ends at $25$ to $27$ and Soft at $36$ to $40$, against $67$ to $92$ for the best benchmark.

\begin{table*}[t]
\centering
\caption{End-of-horizon mean cumulative regret: our three algorithms, every benchmark at every arm count, and Cesa-Bianchi et al. at every value of $\delta$, with the length of its first search block in brackets; $\delta=0.993$, $0.994$, and $0.995$ give identical runs and share a row. Lowest value in each column in bold; values equal when rounded are all marked.}
\label{tab:all_regret}
\scriptsize
\setlength{\tabcolsep}{3.5pt}
\begin{tabular}{lrrrrrrrrr}
\toprule
 & \multicolumn{3}{c}{Symmetric Beta(2,2)} & \multicolumn{3}{c}{Right-skewed Beta(2,9)} & \multicolumn{3}{c}{Left-skewed Beta(9,2)} \\
\cmidrule(lr){2-4}\cmidrule(lr){5-7}\cmidrule(lr){8-10}
Method & $S{=}1$ & $S{=}2$ & $S{=}3$ & $S{=}1$ & $S{=}2$ & $S{=}3$ & $S{=}1$ & $S{=}2$ & $S{=}3$ \\
\midrule
TS-NUTS-Obs & \textbf{16} & \textbf{19} & \textbf{17} & \textbf{6} & \textbf{7} & \textbf{7} & 25 & \textbf{25} & \textbf{27} \\
TS-NUTS-Soft & \textbf{16} & 20 & 23 & \textbf{6} & 9 & 10 & 27 & 40 & 36 \\
TS-NUTS-Full & \textbf{16} & 31 & 39 & \textbf{6} & 18 & 19 & 25 & 64 & 79 \\
\midrule
UCB-PI tuned ($K{=}5$) & 210 & 222 & 220 & 222 & 210 & 178 & 264 & 190 & 243 \\
UCB-PI tuned ($K{=}10$) & 106 & 127 & 131 & 123 & 100 & 103 & 152 & 123 & 127 \\
UCB-PI tuned ($K{=}100$) & 47 & 61 & 108 & 28 & 38 & 61 & 59 & 67 & 96 \\
\midrule
Thompson Sampling ($K{=}5$) & 217 & 213 & 222 & 227 & 216 & 180 & 268 & 192 & 233 \\
Thompson Sampling ($K{=}10$) & 122 & 124 & 126 & 139 & 115 & 105 & 156 & 124 & 123 \\
Thompson Sampling ($K{=}100$) & 169 & 185 & 211 & 207 & 227 & 215 & 70 & 76 & 92 \\
\midrule
UCB1 (scaled) ($K{=}5$) & 271 & 283 & 306 & 267 & 287 & 261 & 308 & 230 & 277 \\
UCB1 (scaled) ($K{=}10$) & 244 & 241 & 256 & 265 & 290 & 273 & 243 & 210 & 217 \\
UCB1 (scaled) ($K{=}100$) & 551 & 544 & 526 & 379 & 386 & 331 & 484 & 457 & 472 \\
\midrule
UCB1 (unscaled) ($K{=}5$) & 306 & 322 & 333 & 270 & 279 & 245 & 367 & 292 & 335 \\
UCB1 (unscaled) ($K{=}10$) & 329 & 337 & 329 & 271 & 275 & 246 & 373 & 339 & 341 \\
UCB1 (unscaled) ($K{=}100$) & 633 & 597 & 528 & 343 & 335 & 288 & 782 & 739 & 724 \\
\midrule
\multicolumn{10}{l}{Cesa-Bianchi et al., by $\delta$ (first search block in rounds)} \\
\quad $\delta{=}T^{-2}$ (6{,}260) & 578 & 410 & 405 & 397 & 403 & 328 & 802 & 737 & 647 \\
\quad $\delta{=}0.1$ (922) & 665 & 526 & 446 & 326 & 311 & 253 & 756 & 619 & 610 \\
\quad $\delta{=}0.223$ (601) & 617 & 504 & 422 & 308 & 271 & 221 & 849 & 650 & 597 \\
\quad $\delta{=}0.368$ (400) & 599 & 555 & 487 & 252 & 251 & 215 & 839 & 770 & 709 \\
\quad $\delta{=}0.5$ (278) & 422 & 477 & 449 & 181 & 207 & 190 & 588 & 668 & 694 \\
\quad $\delta{=}0.607$ (200) & 309 & 357 & 356 & 136 & 162 & 153 & 428 & 500 & 524 \\
\quad $\delta{=}0.7$ (143) & 227 & 267 & 271 & 103 & 129 & 130 & 311 & 361 & 382 \\
\quad $\delta{=}0.8$ (90) & 150 & 198 & 196 & 72 & 101 & 106 & 202 & 254 & 273 \\
\quad $\delta{=}0.861$ (60) & 107 & 144 & 157 & 54 & 84 & 89 & 140 & 192 & 198 \\
\quad $\delta{=}0.9$ (43) & 82 & 128 & 141 & 45 & 76 & 86 & 105 & 161 & 171 \\
\quad $\delta{=}0.928$ (30) & 63 & 117 & 134 & 37 & 71 & 77 & 79 & 135 & 154 \\
\quad $\delta{=}0.95$ (21) & 50 & 104 & 127 & 32 & 69 & 76 & 60 & 119 & 140 \\
\quad $\delta{=}0.96$ (17) & 44 & 104 & 132 & 30 & 76 & 73 & 52 & 124 & 144 \\
\quad $\delta{=}0.97$ (13) & 39 & 103 & 133 & 27 & 71 & 80 & 44 & 104 & 133 \\
\quad $\delta{=}0.98$ (9) & 33 & 103 & 128 & 25 & 66 & 77 & 36 & 95 & 129 \\
\quad $\delta{=}0.99$ (5) & 27 & 101 & 123 & 23 & 65 & 68 & 27 & 112 & 145 \\
\quad $\delta{=}0.991$ (4) & 26 & 79 & 120 & 22 & 57 & 65 & 25 & 120 & 136 \\
\quad $\delta{=}0.992$ (4) & 26 & 79 & 116 & 22 & 55 & 65 & 25 & 120 & 137 \\
\quad $\delta{=}0.993$--$0.995$ (3) & 24 & 118 & 130 & 21 & 54 & 67 & 23 & 123 & 226 \\
\quad $\delta{=}0.996$ (2) & 23 & 102 & 122 & 21 & 56 & 54 & 21 & 173 & 170 \\
\quad $\delta{=}0.997$ (2) & 23 & 124 & 169 & 21 & 65 & 56 & 21 & 234 & 279 \\
\quad $\delta{=}0.998$ (1) & 21 & 225 & 286 & 20 & 83 & 97 & \textbf{19} & 534 & 533 \\
\bottomrule
\end{tabular}
\end{table*}

\begin{figure*}[t]
\centering
\includegraphics[width=\linewidth]{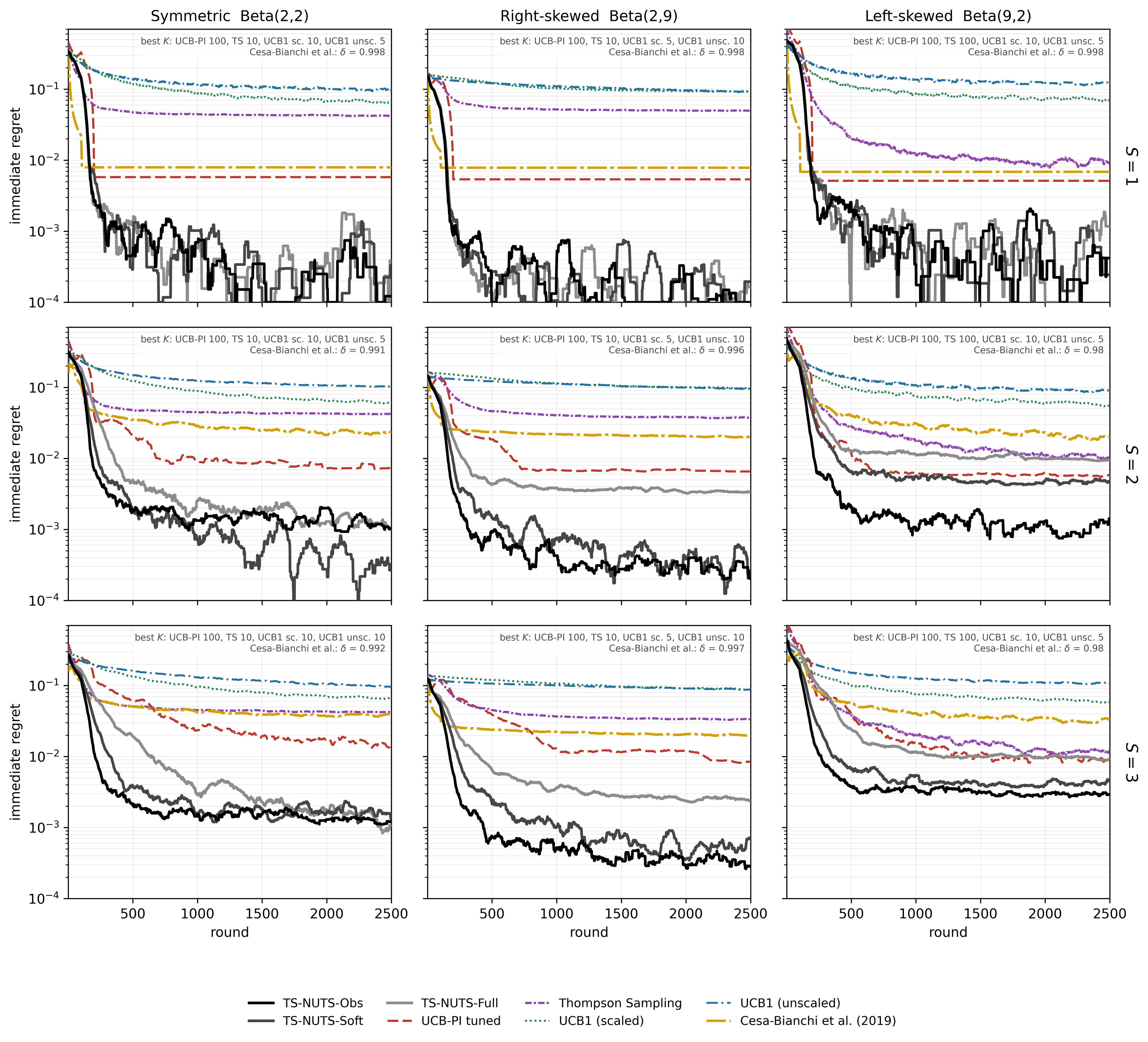}
\caption{Immediate regret, as in Figure~\ref{fig:imm_regret_S2}, for every segment count. Columns are the three valuation shapes, rows the segment counts $S\in\{1,2,3\}$. Each benchmark is shown at the arm count $K$, and Cesa-Bianchi et al. at the $\delta$, with the highest end-of-horizon mean profit in that environment; the chosen values are given in each panel.}
\label{fig:all_imm_regret}
\end{figure*}

\subsection{Posted prices}
\label{app:prices}

\begin{figure*}[t]
\centering
\includegraphics[width=\linewidth]{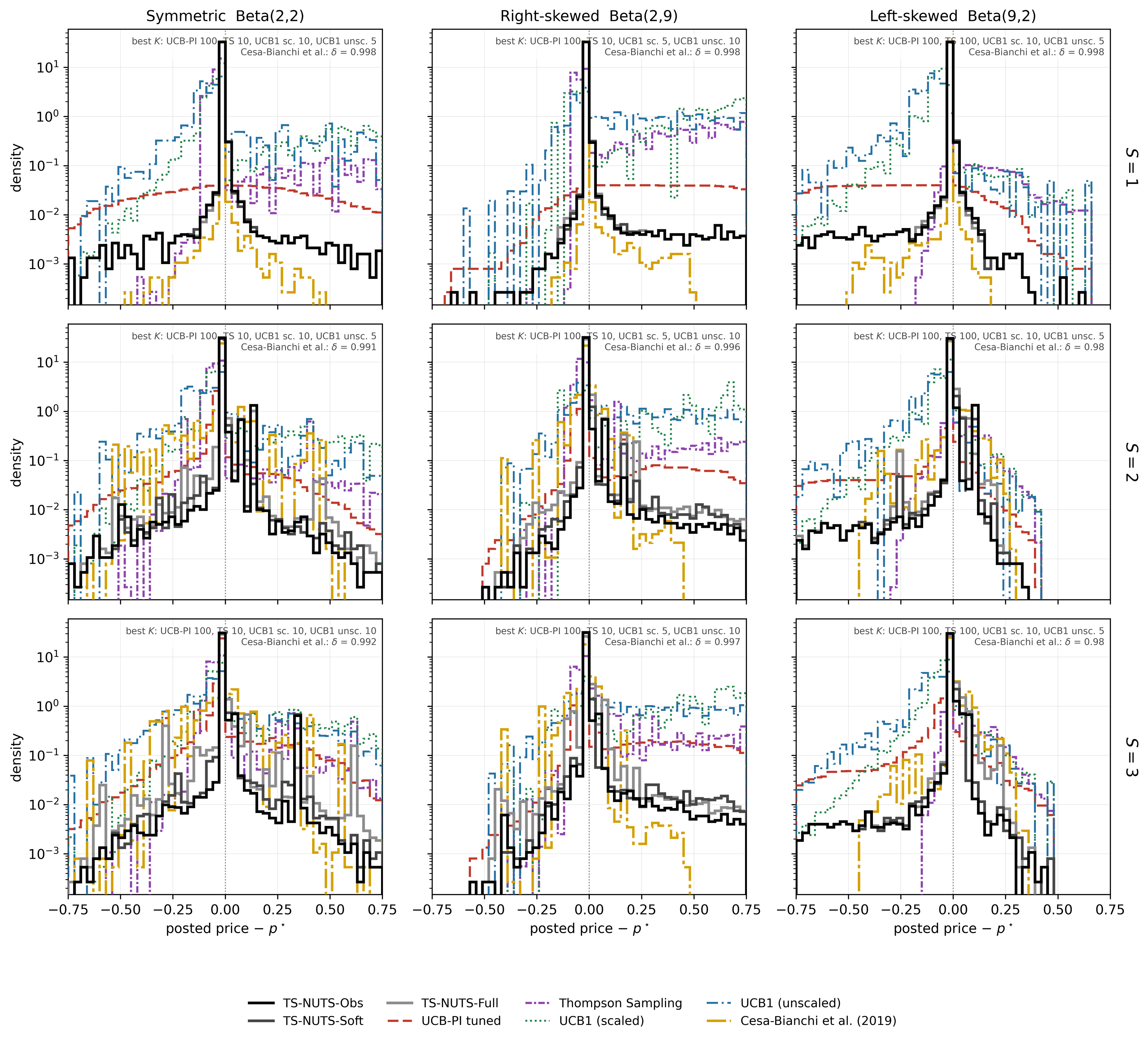}
\caption{Distribution of posted prices relative to the optimal price $p^\star$, as in Figure~\ref{fig:prices_S2}, for every segment count. Columns are the three valuation shapes, rows the segment counts $S\in\{1,2,3\}$. Each benchmark is shown at the arm count $K$, and Cesa-Bianchi et al. at the $\delta$, with the highest end-of-horizon mean profit in that environment; the chosen values are given in each panel.}
\label{fig:all_prices}
\end{figure*}

Figure~\ref{fig:all_prices} extends Figure~\ref{fig:prices_S2} to every segment count.

\subsection{Recovering the number of segments}
\label{app:shat}

\begin{figure*}[t]
\centering
\includegraphics[width=\linewidth]{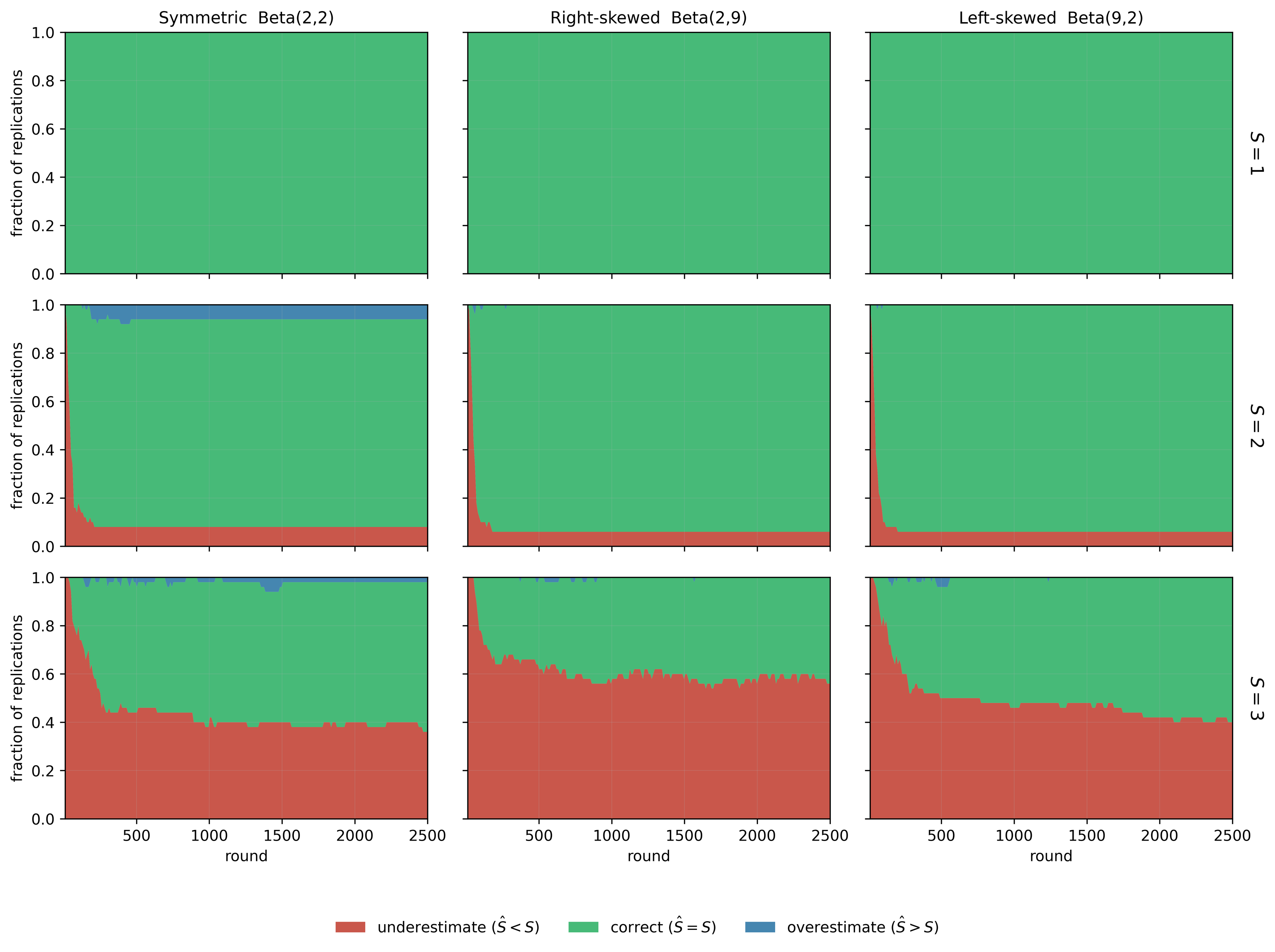}
\caption{Segment-number selection under unobserved membership. For each round, the stacked areas give the fraction of replications whose selected $\hat S$ is below (underestimate), equal to (correct), or above (overestimate) the true $S$. Columns are the three valuation shapes, rows the true segment counts $S\in\{1,2,3\}$.}
\label{fig:full_shat}
\end{figure*}

The results for TS-NUTS-Full rest on its model-selection step, so we ask how well it recovers the true segment count. Figure~\ref{fig:full_shat} shows, at each round, the fraction of replications whose selected $\hat S$ is below, equal to, or above the true $S$, and Table~\ref{tab:full_shat} gives the end-of-horizon summary. The single-segment case is settled at once: $\hat S = 1$ in every replication and every shape, so there is nothing to unlearn and the profit and regret match the observed setting almost exactly. With two segments recovery is quick and mostly complete, correct in $86$ to $94\%$ of replications and settled within the first two hundred rounds or so; the errors mostly merge the pair, and splitting it occurs only under symmetric demand, in $6\%$ of replications. Three segments are the hard case. Selection is correct in only $44$ to $62\%$ of replications, and the errors are almost entirely in one direction: the method underestimates, settling on two segments, with a mean $\hat S$ between $2.4$ and $2.6$ and overestimation rare, at most $2\%$.

Two features of this pattern are worth drawing out. First, the direction is the benign one. A criterion that penalizes complexity will keep a third segment only when the data clearly support it, so when three valuations fall close together the fit merges the nearest pair rather than inventing spurious structure. A merged two-segment model still tracks aggregate demand, and over-fitting, which would be the dangerous error, almost never occurs. Second, the difficulty tracks how separable the segments actually are, and much of the underestimation turns out to be a property of the market rather than of the method. Underestimation is worst under right-skewed demand, at $56\%$, where valuations bunch near the low end of the range, and $36$ to $40\%$ under the other two shapes. The instance-level data sharpen the point: the replications that settle on two segments are those whose true structure hides a third. Across the $S=3$ environments their smallest segment weight is about $0.05$ at the median, against $0.13$ for the replications that recover all three. A segment that holds a twentieth of the market leaves almost no trace in the purchase data. When the third segment is that faint, the data at this horizon cannot reliably distinguish it, so collapsing it is a reasonable response to weak evidence rather than a failure of the method. Recovering the count is therefore hard exactly where the market hides the structure, and even then it fails safe.

\begin{table}[!tb]
\centering
\caption{End-of-horizon segment-number selection under unobserved membership: mean selected $\hat S$ and the percentage of replications that recover, underestimate, or overestimate the true $S$. The recovery rate is in bold.}
\label{tab:full_shat}
\footnotesize
\setlength{\tabcolsep}{4pt}
\begin{tabular}{llrrrr}
\toprule
Shape & $S$ & mean $\hat S$ & correct (\%) & under (\%) & over (\%) \\
\midrule
Beta(2,2) & 1 & 1.00 & \textbf{100} & 0 & 0 \\
Beta(2,2) & 2 & 1.98 & \textbf{86} & 8 & 6 \\
Beta(2,2) & 3 & 2.64 & \textbf{62} & 36 & 2 \\
\midrule
Beta(2,9) & 1 & 1.00 & \textbf{100} & 0 & 0 \\
Beta(2,9) & 2 & 1.94 & \textbf{94} & 6 & 0 \\
Beta(2,9) & 3 & 2.42 & \textbf{44} & 56 & 0 \\
\midrule
Beta(9,2) & 1 & 1.00 & \textbf{100} & 0 & 0 \\
Beta(9,2) & 2 & 1.94 & \textbf{94} & 6 & 0 \\
Beta(9,2) & 3 & 2.60 & \textbf{60} & 40 & 0 \\
\bottomrule
\end{tabular}
\end{table}

\end{document}